\documentclass[11pt,a4paper,twoside]{article}
\usepackage[a4paper,textwidth=155mm,textheight=245mm,centering,headheight=16pt,headsep=6mm,footskip=10mm]{geometry}
\usepackage[T1]{fontenc}
\usepackage[utf8]{inputenc}
\usepackage{amsmath,amssymb,amsthm,lmodern,enumitem,fancyhdr,xcolor}
\usepackage{microtype}
\definecolor{reference}{RGB}{23,66,98}
\usepackage[unicode,colorlinks,allcolors=reference,bookmarksnumbered,hyperfootnotes=false]{hyperref}
\hypersetup{
  pdftitle={The Local\textendash Global Reflection Conjecture, I},
  pdfauthor={Kaiqiang Zhang, Yuanguo Zeng, Yuyu Wang},
  pdfsubject={Local-global reflection for Euler products along polynomial values},
  pdfkeywords={Local-global reflection, square summability, Euler products, automorphic L-functions, Bateman-Horn conjecture}}
\setlist[enumerate]{label=\textup{(\roman*)},leftmargin=2.45em,itemsep=2pt,topsep=4pt,parsep=0pt}
\setlist[itemize]{itemsep=2pt,topsep=4pt,parsep=0pt}
\numberwithin{equation}{section}
\theoremstyle{plain}
\newtheorem{theorem}{Theorem}[section]
\newtheorem{proposition}[theorem]{Proposition}
\newtheorem{corollary}[theorem]{Corollary}
\newtheorem{lemma}[theorem]{Lemma}
\newtheorem{conjecture}[theorem]{Conjecture}
\theoremstyle{definition}
\newtheorem{example}[theorem]{Example}
\theoremstyle{remark}
\newtheorem*{remark}{Remark}
\newcommand{\resultbookmark}[3][1]{%
  \leavevmode\vadjust pre{\vbox to 0pt{\vss\pdfbookmark[#1]{#2}{#3}\kern\topskip}}}
\makeatletter
\renewcommand{\section}{\@startsection{section}{1}{\z@}
 {-15pt plus -4pt minus -2pt}{8pt plus 1pt}{\centering\large\bfseries}}
\renewcommand{\subsection}{\@startsection{subsection}{2}{\z@}
 {-10pt plus -3pt minus -2pt}{4.5pt plus 1pt}{\normalsize\bfseries}}
\renewcommand{\@seccntformat}[1]{\csname the#1\endcsname\quad}
\makeatother

\hypersetup{bookmarksdepth=3,linktoc=section}
\definecolor{contentsblue}{RGB}{21,112,164}
\makeatletter
\renewcommand{\part}[1]{%
  \par\addvspace{20pt plus 4pt minus 2pt}%
  \refstepcounter{part}%
  \addcontentsline{toc}{part}{\partname\space\thepart.\space #1}%
  {\centering\normalfont\Large\scshape
    \partname~\thepart.\enspace #1\par}%
  \nobreak\vskip 10pt\relax
  \@afterindentfalse\@afterheading}

\newlength{\tocsectionindent}
\renewcommand{\l@part}[2]{%
  \par\addvspace{6pt}%
  {\noindent\bfseries #1\par}%
  \nobreak\vskip 2pt\relax}
\renewcommand{\l@section}[2]{%
  \par\noindent\hspace*{\tocsectionindent}#1\nobreak\hfill\nobreak\hbox{#2}\par}
\newcommand{\tocbackmatter}{%
  \par\addvspace{7pt}\setlength{\tocsectionindent}{0pt}}
\renewcommand{\tableofcontents}{%
  \par\addvspace{10pt}%
  \begingroup
    \normalfont\normalsize
    \setlength{\tocsectionindent}{1.35em}%
    \hypersetup{linkcolor=contentsblue}%
    \renewcommand{\numberline}[1]{\makebox[1.75em][l]{##1.}}%
    {\centering\scshape\contentsname\par}%
    \nobreak
    \setlength{\baselineskip}{12.8pt}%
    \@starttoc{toc}%
  \endgroup}
\makeatother

\allowdisplaybreaks[1]
\newcommand{\Z}{\mathbb Z}
\newcommand{\Q}{\mathbb Q}
\newcommand{\C}{\mathbb C}
\newcommand{\mean}[2]{\mathop{\mathbb E}\limits_{#1\in #2}}
\newcommand{\E}{\mathbb E}
\newcommand{\one}{\mathbf 1}
\newcommand{\HH}{\mathcal H}
\newcommand{\SSS}{\mathfrak S}
\newcommand{\eps}{\varepsilon}
\newcommand{\Res}{\operatorname{Res}}
\newcommand{\Tr}{\operatorname{Tr}}
\newcommand{\ord}{\operatorname{ord}}
\newcommand{\re}{\operatorname{Re}}
\newcommand{\im}{\operatorname{Im}}
\newcommand{\bP}{\boldsymbol P}
\newcommand{\bh}{\boldsymbol h}
\newcommand{\ve}{\varphi}
\newcommand{\lcm}{\operatorname{lcm}}
\newcommand{\LGR}{\eqref{eq:lgr}}
\newcommand{\sqlim}{\sideset{}{^{(2)}}\lim}
\newcommand{\primes}{\mathbb P}
\newcommand{\F}{\mathbb F}

\begin{document}
\setlength{\abovedisplayskip}{7pt plus 2pt minus 2pt}
\setlength{\belowdisplayskip}{7pt plus 2pt minus 2pt}
\setlength{\abovedisplayshortskip}{3pt plus 2pt}
\setlength{\belowdisplayshortskip}{5pt plus 2pt}
\thispagestyle{plain}
\begin{center}
  {\LARGE\bfseries The Local--Global Reflection Conjecture, I\par}
  \vspace{10pt}
  {\large Kaiqiang Zhang\qquad Yuanguo Zeng\qquad Yuyu Wang\par}
\end{center}
\begingroup
\renewcommand{\thefootnote}{}
\footnotetext{\emph{2020 Mathematics Subject Classification.} Primary 11N32, 11M41. Secondary 11N05, 11N37, 11M26, 11G05.\par
\emph{Key words and phrases.} Local--global reflection, square summability, Euler products, automorphic \(L\)-functions, polynomial values, the Bateman--Horn conjecture.}
\endgroup

\begin{list}{}{\setlength{\leftmargin}{1.65em}\setlength{\rightmargin}{1.65em}
 \setlength{\topsep}{6pt}\setlength{\parsep}{0pt}}
\item[]\small\textbf{Abstract.}\quad
We propose a local--global reflection conjecture for Euler products attached to cuspidal representations over number fields.
It extends an averaging identity of the Chinese remainder theorem to the zero ideal of \(\Z\).
We require square-summable errors even when the test polynomial varies with the averaging length, with bounded degree and polynomially bounded height.
We prove that no smaller summability exponent works throughout the conjectured range.
For a fixed representation \(\pi\), the conjecture for all norm twists is equivalent to a square-root cancellation estimate on adjacent intervals.
Testing these twists on linear polynomials alone suffices to deduce the Riemann hypothesis for the standard \(L\)-function of \(\pi\).
For the trivial character of \(\Q\), fix a single progression \(qn+b\) with \((q,b)=1\).
Square summability on this progression for every real \(w>1/2\) is equivalent to the Riemann hypothesis for all Dirichlet \(L\)-functions modulo \(q\).
Assuming the conjecture for the norm characters of \(\Q\), we deduce a uniform Bateman--Horn formula, asymptotics for Landau's four problems and the Elliott--Halberstam conjecture.
The corresponding assumption over \(\Q(i)\) implies Chowla's conjecture for distinct shifts and a uniform form of Sarnak's conjecture.
\end{list}

\tableofcontents

\part{Reflection and \texorpdfstring{\(L\)}{L}-Functions}

\section{The square mean and Euler products}\label{sec:first}

For \(q\ge1\) the integers \(1,\ldots,q\) represent the classes in \(\Z/q\Z\). At the zero ideal the quotient is \(\Z\) itself. We define its mean by a limit of finite averages.

\subsection{Averaging operators}\label{sec:statement}

Put \(\mathcal P=\Z[T]\setminus\{0\}\). For \(P\in\mathcal P\), \(f:\Z\to\C\) and an integer \(N\ge1\), write
\[
 \|P\|_N=\max_{\substack{x\in\mathbb R\\ |x|\le N}}|P(x)|,\qquad
 (A_N f)(P)=\frac1N\sum_{n=1}^N f(P(n)).
\]
Thus \(A_N:\C^\Z\to\C^{\mathcal P}\) is a linear averaging operator.
A family \((P_N)_{N\ge1}\) has \emph{polynomial growth} if \(\|P_N\|_N\le N^{O(1)}\) as \(N\to\infty\).

We call \(A_0 f:\mathcal P\to\C\) the \emph{square mean} of \(f\) if, for every family of polynomial growth,
\begin{equation}\label{eq:defmean}
 A_0 f=\sqlim_{N\to\infty} A_N f,\qquad
 \text{that is,}\qquad
 \bigl((A_N f-A_0 f)(P_N)\bigr)_{N\ge1}\in\ell^2 .
\end{equation}
The word \emph{square} refers to summing the squared absolute errors over the averaging lengths \(N\).
The polynomial may vary with \(N\) but is fixed within each sum.

Taking \(P_N=P\) gives uniqueness. The functions admitting a square mean form a subspace
\(\operatorname{Dom}(A_0)\) of \(\C^\Z\). The mean \(A_0 f\) is linear in \(f\) on this subspace. For fixed \(P\) and any integer \(q\ge0\), the map \(f\mapsto(A_q f)(P)\) is a linear functional on the domain of \(A_q\).

If \(f\) has period \(q\ge1\), then
\begin{equation}\label{eq:period}
 (A_0 f)(P)=(A_q f)(P)=\frac1q\sum_{x\bmod q} f(P(x)).
\end{equation}
Indeed, \(f(P(n))\) has period \(q\) in \(n\). The incomplete period contributes at most \(2q\|f\|_\infty/N\) to the difference of the means, uniformly in \(P\).

\subsection{Local--global reflection}\label{sec:euler}

Let \(K\) be a number field, \(\mathbb A_K\) its ring of adeles and \(\pi\) a unitary cuspidal automorphic representation of \(\mathrm{GL}_r(\mathbb A_K)\), \(r\ge1\). In rank one we include all unitary Hecke characters.
Use the unitary normalization, with centre \(1/2\). Group the finite factors of the standard \(L\)-function by rational prime \(p\), including the ramified places, and write
\begin{equation}\label{eq:group}
 L(w,\pi)=\prod_p L_p(w,\pi),\qquad
 L_p(w,\pi)^{-1}=\prod_{\mathfrak p\mid p} L_{\mathfrak p}(w,\pi)^{-1}
                =D_{\pi,p}(p^{-w}).
\end{equation}
Here \(D_{\pi,p}(0)=1\), \(\deg D_{\pi,p}\le d_\pi:=r[K:\Q]\), and \(L(w,\pi)\) denotes the finite part. The Euler product holds initially for \(\re w\) sufficiently large.

Fix a real \(w>1/2\). Define a symmetric function on \(\Z^2\) by \(u_0(0)=0\) and
\begin{equation}\label{eq:up}
 u_q(m)=\prod_{p\mid\gcd(q,m)}
      \left(1+\sqrt p\,\bigl(L_p(w,\pi)^{-1}-1\bigr)\right)
        \qquad ((q,m)\ne(0,0)).
\end{equation}
The product runs over distinct primes. An empty product is \(1\). In particular,
\[
 u_q(m)=u_m(q),\qquad
 u_p(m)=1+\sqrt p\,\bigl(L_p(w,\pi)^{-1}-1\bigr)\one_{p\mid m}.
\]
Here \(\one\) denotes an indicator. For \((q,m)\ne(0,0)\) we have \(u_q(m)=\prod_{p\mid q}u_p(m)\).
At \(q=0\) the product runs over all primes, but only the divisors of \(m\ne0\) can contribute.

\begin{conjecture}[Local--global reflection]\label{conj:lgr}
For every \(K,\pi\) as above and every real \(w>1/2\), the square mean of \(u_0\) exists and, for every integer \(q\ge0\),
\begin{equation*}\tag{LGR}\label{eq:lgr}
                  A_q u_q=\prod_{p\mid q} (A_p u_p).
\end{equation*}
\end{conjecture}

The products on the right are taken pointwise on \(\mathcal P\), in increasing prime order. They may vanish. For \(q\ge1\) the identity follows from the Chinese remainder theorem. Indeed, the map
\(\Z/q\Z\to\prod_{p\mid q}\F_p\) has fibres of size \(q/\prod_{p\mid q}p\), and \(u_p(P(n))\) depends only on \(n\bmod p\).
Writing \(\rho_P(d)=\#\{x\bmod d:P(x)\equiv0\bmod d\}\) for \(d\ge1\), we have
\begin{equation}\label{eq:localaverage}
 (A_p u_p)(P)=1+\frac{\rho_P(p)}{\sqrt p}\bigl(L_p(w,\pi)^{-1}-1\bigr).
\end{equation}
At \(q=0\) the assertion is that the square mean commutes with the Euler product.
The term \emph{reflection} refers to the recovery of the global mean \(A_0u_0\) at the zero ideal
from the local means \(A_pu_p\) at the nonzero prime ideals of \(\Z\).

\subsection{Continuity at the zero ideal}\label{sec:continuity}

Give the nonnegative integers the congruence topology. Thus \(q_j\to q\) if, for every \(d\ge1\), eventually \(q_j\equiv q\bmod d\). In particular \(j!\to0\). For this description of convergence to zero, see also~\cite[Example~2.7]{DL}. On \(\C^{\mathcal P}\) use pointwise convergence.

\begin{proposition}\label{prop:continuity}
For fixed \(\pi,w\) the map \(q\mapsto A_q u_q\), \(q\ge1\), has a unique continuous extension to \(q=0\). Its value there is the absolutely convergent product \(\prod_p(A_pu_p)\). For these parameters \LGR{} is equivalent to
\begin{equation}\label{eq:zeroideal}
 \sqlim_{N\to\infty} A_N u_0
    =\lim_{\substack{q\to0\\q\ge1}} A_q u_q .
\end{equation}
In particular the existence of the square limit on the left is part of the assertion.
\end{proposition}

\begin{proof}
Let \(\mu_\pi(\mathfrak a)\) be the coefficients of \(1/L(z,\pi)\) on nonzero integral ideals. Write \(\mathrm N\mathfrak a\) for the absolute norm. The Rankin--Selberg estimate gives
\[
 \sum_{\mathfrak a}\frac{|\mu_\pi(\mathfrak a)|^2}{(\mathrm N\mathfrak a)^v}
 <\infty\qquad(v>1).
\]
Indeed, away from the conductor the squared coefficients are majorized by the coefficients of \(L(z,\pi\times\widetilde\pi)\), where \(\widetilde\pi\) is the contragredient. This follows from the Cauchy identity for Schur polynomials, retaining the column partition at each prime power. The remaining reciprocal factors are polynomials. See~\cite[\S3]{HT} and~\cite[Lemma~3.1, (3.7)]{Jiang}.

In \(L_p(w,\pi)^{-1}-1\) there are at most \((r+1)^{[K:\Q]}\) ideal terms, since each local polynomial has degree at most \(r\) in \((\mathrm N\mathfrak p)^{-w}\). Their norms are at least \(p\), and no ideal occurs for two different rational primes. For \(0<\eta<w-1/2\) it follows that
\[
 \sum_p p^{2\eta}|L_p(w,\pi)^{-1}-1|^2
 \ll_{K,r}\sum_{\mathfrak a}
 \frac{|\mu_\pi(\mathfrak a)|^2}{(\mathrm N\mathfrak a)^{2(w-\eta)}}<\infty .
\]
For fixed \(P\), \(\rho_P(p)\) is bounded in \(p\). It is at most \(\deg P\) unless \(p\) divides the content, the positive greatest common divisor of the coefficients of \(P\). By~\eqref{eq:localaverage} and Cauchy--Schwarz, using \(\sum_p p^{-1-2\eta}<\infty\), we obtain
\begin{equation}\label{eq:absolute}
                  \sum_p |(A_pu_p)(P)-1|<\infty .
\end{equation}
The same majorant works locally uniformly for complex \(w\) with \(\re w>1/2\), by taking absolute values before summing the ideal terms. We allow a product satisfying~\eqref{eq:absolute} to have zero factors.

For each \(P\), the products over \(p\mid q,\ p\le y\) are locally constant in \(q\). By~\eqref{eq:absolute} they converge uniformly in \(q\ge0\) as \(y\to\infty\). The limit agrees with \((A_q u_q)(P)\) for \(q\ge1\) and at \(q=0\) includes every prime. Density gives uniqueness, and~\eqref{eq:defmean} gives the equivalence.
\end{proof}

On the left of~\eqref{eq:zeroideal} we average a fixed function over longer intervals. On the right both the function and its period vary with the modulus. Absolute convergence gives only the latter limit. Yet if the square means exist for all norm twists and all \(w>1/2\), the local factors determine their values (Corollary~\ref{cor:domain}).

For the trivial character \(\one_\Q\) put \(s=w-1/2>0\). Then \(u_0=\Phi_s\), with
\[
 \Phi_s(0)=0,\qquad
 \Phi_s(m)=\prod_{p\mid m}(1-p^{-s})\quad(m\ne0),\qquad
 (A_0\Phi_s)(P)=\prod_p(1-\rho_P(p)p^{-1-s})
\]
where the last equality is conjectural. For each fixed \(m\), \(\Phi_s(m)\) is entire in \(s\).
The identity \(\Phi'_0(m)=\Lambda(|m|)\) for \(m\ne0\) explains the occurrence of primes.
Here \(\Lambda(p^k)=\log p\) for \(k\ge1\), and \(\Lambda\) vanishes elsewhere.

Substitutions \(T\mapsto b\pm T\), \(b\in\Z\), preserve the local means. Reflection in the midpoint of \([1,2X]\) interchanges two adjacent intervals of length \(X\).
For a fixed \(\pi\), Theorem~\ref{th:criterion} characterizes \LGR{} for all norm twists
by a bound for the difference of the two sums on \(\re s=0\).
Testing \hyperlink{lgr.finiteprimes.3}{polynomials congruent to \(1\) modulo \(2\)}
suffices to recover the bound for every \(P\).
For \(P=T\), a Mellin integral of the difference recovers \(1/L\) (Section~\ref{sec:consequences}). Dyadic summation recovers the Taylor coefficients of the mean (Section~\ref{sec:analysis}).
For \(\Phi_s\), the order at zero records Galois orbits and fixed prime divisors (Section~\ref{sec:algebra}).

Why square summability? Already for \(P=T\) and \(K=\Q\), no smaller exponent works throughout \(w>1/2\).
Section~\ref{sec:power} proves this unconditionally and determines the range predicted by \LGR{} at each \(w\). Appendix~\ref{sec:meansquare} gives unconditional mean-square estimates over
polynomial coefficients and over translates of a single polynomial
(Theorem~\ref{th:meansquare} and Proposition~\ref{prop:translate-average}).

Varying the constant term lets us prescribe a short interval for one coordinate in a representation by three squares (Section~\ref{sec:sphere}). Varying the slopes yields a joint limit set for Euler--Kronecker constants and Kummer ratios (Section~\ref{sec:cyclo}).
In Section~\ref{sec:ps} we average the Euler products of Taylor polynomials on short progressions to separate the local conditions on \(n\) and \(\lfloor n^c\rfloor\).

\smallskip\noindent\emph{Related work.}\quad
For finite means of functions of \(\gcd(q,P(n))\), see T\'oth~\cite[Theorem~1]{Toth}. Klurman~\cite[Corollary~1.2]{Klurman} gives a product of local means for bounded multiplicative functions along a fixed polynomial under his hypotheses. An earlier version of this paper~\cite[Corollary~1.4 and Theorem~3.3]{ZZW} derived estimates for \(\Phi_s\) from the local--global averaging conjecture~\eqref{eq:lga} on interchanging two polynomials. Here we fix the representation and allow the test polynomial to vary with the length of the sum.
Appendix~\ref{sec:lga-comparison} shows that~\eqref{eq:lga} implies \LGR{} for all norm characters of every number field.
Proposition~\ref{prop:local-perturbation} gives a sharp stability result for changes of the local coefficients.

\subsection{Uniformity and translation}\label{sec:uniform}
We also use \(X\) for a variable averaging length. Unless otherwise indicated, sums over \(n\le X\) start at \(n=1\). For \(A>0\) put \(\mathcal P_X(A)=\{P\in\mathcal P:\|P\|_X\le X^A\}\). A supremum of nonnegative errors over an empty family is taken to be \(0\).
Polynomial growth is equivalent to bounded degree and \(H(P_X)\le X^{O(1)}\), where \(H(P)\) is the maximum of the absolute values of the coefficients of \(P\). Indeed, for \(d=\deg P\ge1\), the \(d\)th difference with step \(2X/d\) gives
\[
 2^d\|P\|_X\ge d!(2X/d)^d,\qquad \|P\|_X\ge(X/e)^d.
\]
Thus \(d\) is bounded for large \(X\), and interpolation at \(0,1,\ldots,d\) bounds the coefficients. The converse follows by summing the monomials. The same argument applies to any real interval of length \(\asymp X\) contained in \([-CX,CX]\) for a fixed \(C\), using interpolation at \(d+1\) equally spaced points of the interval. In particular the sets \(\mathcal P_X(A)\) are finite for large \(X\). If \(P\in\mathcal P_X(A)\), \(Y\ge X\) and \(b\in\Z\) with \(|b|\le Y^C\), then \(P(T+b)\in\mathcal P_Y(B)\) with \(B\) depending only on \(A,C\), for large \(X\).

\begin{lemma}\label{lem:tail}
For \(f:\Z\to\C\) and a proposed limit \(\HH:\mathcal P\to\C\), put
\(E_X(P)=(A_X f-\HH)(P)\) and
\[
 e_X(A)=\sup_{P\in\mathcal P_X(A)}|E_X(P)|,\qquad
 T_X(A)=\sup_{P\in\mathcal P_X(A)}\sum_{N\ge X}|E_N(P)|^2 .
\]
Then \(A_0 f=\HH\) if and only if \(\sum_{X\ge3}e_X(A)^2<\infty\) for every \(A>0\). In this case \(T_X(A)\to0\) for every \(A\).

If \(\HH\) is invariant under \(P(T)\mapsto P(T+b)\) for every \(b\in\Z\), then for each \(A>0\) there exists \(B>0\) such that, for all sufficiently large \(X\),
\begin{equation}\label{eq:tailcontrol}
 X e_X(A)^2\le 8T_X(B).
\end{equation}
\end{lemma}
\begin{proof}
For \(X\ge3\) the bound \(\|P\|_X\ge(X/e)^{\deg P}\) makes \(\mathcal P_X(A)\) finite. Choose a maximizing polynomial at each \(X\) and use~\eqref{eq:defmean}. The converse follows by comparison, since finitely many initial terms do not matter. For \(N\ge X\) we have \(\mathcal P_X(A)\subseteq\mathcal P_N(B)\) for large \(X\), with \(B\) independent of \(N\). Thus \(T_X(A)\le\sum_{N\ge X}e_N(B)^2\).

To prove~\eqref{eq:tailcontrol}, fix \(P\in\mathcal P_X(A)\) and set \(Q(T)=P(T+X)\). Both polynomials lie in \(\mathcal P_X(B)\) on increasing \(B\) if necessary. Translation invariance gives
\begin{equation}\label{eq:cut}
 \frac{X}{X+Y}E_X(P)=E_{X+Y}(P)-\frac{Y}{X+Y}E_Y(Q).
\end{equation}
We may assume \(T_X(B)<\infty\). Take the \(\ell^2\)-norm over all integers \(Y\ge X\). Each term on the right has norm at most \(\sqrt{T_X(B)}\), while
\[
 X^2\sum_{Y\ge X}(X+Y)^{-2}\ge X^2\int_{2X}^\infty t^{-2}\,dt=X/2.
\]
The triangle inequality gives~\eqref{eq:tailcontrol}.
\end{proof}

Only \(P(T)\) and \(P(T+X)\) occur in the tail, so the supremum in \(T_X(B)\) can stand outside the sum.

\section{A criterion on adjacent intervals}\label{sec:intervals}
\subsection{Unitary twists and adjacent sums}\label{sec:twists}

In~\eqref{eq:up} put \(w=1/2+s\), and now allow \(s=\sigma+it\) to be complex. We evaluate each reciprocal local factor by the polynomial in~\eqref{eq:group}. Writing \(W_{\pi,s}\) for \(u_0\), we put
\begin{align}
 c_{\pi,s}(p)&=\sqrt p\,\bigl(1-D_{\pi,p}(p^{-1/2-s})\bigr),&
 W_{\pi,s}(m)&=\prod_{p\mid m}(1-c_{\pi,s}(p))\quad(m\ne0),\label{eq:coeff}\\
 A_X^\pi(P;s)&=(A_XW_{\pi,s})(P)\quad(X\ge1),&
 \HH_\pi(P;s)&=\prod_p\left(1-\frac{\rho_P(p)c_{\pi,s}(p)}p\right).\label{eq:automean}
\end{align}
In particular \(W_{\pi,s}(0)=0\). The finite means \(A_X^\pi(P;s)\) are entire in \(s\). By~\eqref{eq:localaverage} and~\eqref{eq:absolute},
\(\HH_\pi(P;s)=\prod_p(A_pu_p)(P)\) converges absolutely and locally uniformly in \(\sigma>0\) for each \(P\).
For the unitary twist \(\pi_t=\pi\otimes|\det|_{\mathbb A_K}^{it}\) we have
\begin{equation}\label{eq:twist}
 D_{\pi_t,p}(p^{-w})=D_{\pi,p}(p^{-w-it}),\qquad
 W_{\pi_t,\sigma}=W_{\pi,\sigma+it}.
\end{equation}
This holds also at primes of residue degree greater than one, since the norm in the twist is the norm of the prime ideal. Consequently \LGR{} for all the twists \(\pi_t\) is equivalent to
\begin{equation}\label{eq:twistedzero}
 A_0 W_{\pi,s}=\HH_\pi(\,\cdot\,;s)\qquad(\sigma>0),
\end{equation}
with both sides defined on \(\mathcal P\). We call \(\pi_t\) a \emph{norm twist} of \(\pi\). In rank one the twists
\(|\cdot|_{\mathbb A_K}^{it}\) of the trivial character are the \emph{norm characters} of \(K\).

Set
\begin{equation}\label{eq:bisect}
 B_X^\pi(P;s)=2X\bigl(A_{2X}^\pi(P;s)-A_X^\pi(P;s)\bigr)
 =\sum_{n=1}^X\bigl(W_{\pi,s}(P(X+n))-W_{\pi,s}(P(n))\bigr).
\end{equation}
Averaging lengths \(X\) are positive integers. Uniform estimates in this section are for \(X\) sufficiently large, with \(A\) fixed. A bound \(X^{o(1)}\) means \(O_\eps(X^\eps)\) for every \(\eps>0\).

\begin{theorem}[The adjacent-interval criterion]\label{th:criterion}
\resultbookmark[3]{Theorem \thetheorem. The adjacent-interval criterion}{lgr.criterion}%
Fix \(\pi\). The following conditions are equivalent.
\begin{enumerate}
\item \LGR{} holds for every \(\pi_t\), \(t\in\mathbb R\), and every real \(w>1/2\).
\item For each fixed \(s\) with \(\sigma>0\) and every \(A>0\),
\[
 \sup_{P\in\mathcal P_X(A)}\sqrt X\,
            |A_X^\pi(P;s)-\HH_\pi(P;s)|\longrightarrow0.
\]
\item For each fixed \(t\in\mathbb R\) and every \(A,\eps>0\),
\begin{equation}\label{eq:adjacent}
 \sup_{P\in\mathcal P_X(A)}|B_X^\pi(P;it)|
             \ll_{\pi,t,A,\eps} X^{1/2+\eps}.
\end{equation}
\item For each compact \(\mathcal K\subset\{\sigma>0\}\) and every \(A>0\), there is a \(\delta>0\) such that
\begin{equation}\label{eq:meanLGR}
 \sup_{\substack{s\in\mathcal K\\P\in\mathcal P_X(A)}}
 |A_X^\pi(P;s)-\HH_\pi(P;s)|\ll_{\pi,A,\mathcal K}X^{-1/2-\delta}.
\end{equation}
\end{enumerate}
Equivalently, one may require, for each \(s\) with \(\sigma>0\) and every \(A>0\),
\begin{equation}\label{eq:uniformtail}
 \lim_{X\to\infty}\ \sup_{P\in\mathcal P_X(A)}
 \sum_{N\ge X}|A_N^\pi(P;s)-\HH_\pi(P;s)|^2=0.
\end{equation}
In \textup{(i)} it suffices to take \(w=1/2+\eta_j\) for any prescribed sequence \(\eta_j\downarrow0\) of positive numbers, and for each \(j\) to test Lebesgue almost every \(t\). In \textup{(iii)} almost every \(t\) also suffices.
The same equivalences hold if the tests in every condition, including~\eqref{eq:defmean}, are restricted to polynomials of degree one.
\end{theorem}

The gain in \textup{(iv)} may depend on the compact set. No uniformity in \(t\) is assumed in \textup{(i)} or \textup{(iii)}. We use the following interpolation lemma.

\begin{lemma}\label{lem:strip}
On a strip \(a\le\re z\le b\), let \(F_X\) range over a finite family of holomorphic functions continuous up to the edges. Suppose \(|F_X|\ll X^C\) throughout, and that for almost every \(t\) the maxima of \(|F_X|\) on the two edges at height \(t\) are at most \(X^{\alpha+o(1)}\) and \(X^{\beta+o(1)}\), respectively. Locally uniformly inside the strip,
\[
 |F_X(z)|\le X^{((b-\re z)\alpha+(\re z-a)\beta)/(b-a)+o(1)} .
\]
\end{lemma}
\begin{proof}
Let \(\ell\) be the real affine function taking values \(\alpha,\beta\) at \(a,b\), given by the same affine formula on \(\C\). Apply the Poisson inequality on the strip to the maximum over the family of
\(\log^+|F_X(z)X^{-\ell(z)}|/\log X\), where \(\log^+u=\max(0,\log u)\) for \(u>0\) and \(\log^+0=0\). This function is subharmonic, uniformly bounded, and tends to zero almost everywhere on both edges. On interior compact sets the two Poisson densities are bounded by a constant times \(e^{-\pi|t|/(b-a)}\), as follows from the map \(z\mapsto\exp(i\pi(z-a)/(b-a))\). Dominated convergence proves the assertion.
\end{proof}

\subsection{Proof of the equivalence}\label{sec:proofcriterion}

\emph{From (i) to (ii).}\quad
By~\eqref{eq:twist} and~\eqref{eq:twistedzero}, (i) identifies the square limit of \(A_XW_{\pi,s}\) with \(\HH_\pi(\,\cdot\,;s)\). Lemma~\ref{lem:tail} gives~\eqref{eq:uniformtail}. In turn,~\eqref{eq:uniformtail} implies (ii) by~\eqref{eq:tailcontrol}, since translation preserves all root counts and hence every local mean. It also preserves degree.

\smallskip\noindent\emph{From (ii) to (iii).}\quad
Fix \(A\). For \(P\in\mathcal P_X(A)\) put \(G_X(s)=X^{-1/2}B_X^\pi(P;s)\). The degree of each \(D_{\pi,p}\) is at most \(d_\pi\) and its coefficients are \(O_\pi(p^{C_\pi})\) by the standard bounds for local parameters~\cite[\S3.1]{HT}. On \(-1\le\sigma\le b\), for any fixed \(b>0\), we have \(|G_X(s)|\ll X^C\) uniformly in \(t\). Indeed \(1+|c_{\pi,s}(p)|\ll_\pi p^{C'_\pi}\), and the nonzero arguments have size \(X^{O_A(1)}\).

For each fixed \(s\) with \(\sigma>0\), (ii) gives \(G_X(s)=o(1)\) uniformly in \(P\), by cancellation of the main terms at \(X\) and \(2X\). Here we use \(\mathcal P_X(A)\subseteq\mathcal P_{2X}(B)\) for a suitable \(B=B(A)\). For \(0<\eta<1\) use Lemma~\ref{lem:strip} on \([-1,\eta]\) with exponents \(C,0\). At \(it\) it gives
\[
 |G_X(it)|\le X^{C\eta/(1+\eta)+o(1)}.
\]
The constant \(C\) is independent of \(\eta\). Letting \(\eta\) decrease to zero proves (iii). In this argument it is enough to know (ii) at \(\eta_j+it\) for almost every \(t\) on each line, as follows from the restricted form of (i) by the preceding step.

\smallskip\noindent\emph{From (iii) to (iv).}\quad
Take \(b>5/2\) to the right of \(\mathcal K\). The bound
\(|\alpha_j(\mathfrak p)|\le(\mathrm N\mathfrak p)^{1/2}\) for the local parameters~\cite[\S3.1]{HT}
gives \(c_{\pi,s}(p)\ll_\pi p^{1/2-\sigma}\) for \(\sigma\ge1\).
Thus on \(\sigma=b\), writing \(c_{\pi,s}(l)=\prod_{p\mid l}c_{\pi,s}(p)\), we have
\[
 W_{\pi,s}(m)=\sum_{l\mid m}\mu(l)c_{\pi,s}(l)\quad(m\ne0),\qquad
 \sum_{l\ge1}(l+1)|\mu(l)c_{\pi,s}(l)|\ll_{\pi,b}1.
\]
Here \(\mu\) is the M\"obius function. In each residue class modulo \(l\) the counts in the two intervals differ by at most one. For nonconstant \(P\), omitting its zeros leaves a discrepancy at most \(\rho_P(l)+2\deg P\le l+2\deg P\) in the count of \(l\mid P(n)\). Constant polynomials give zero difference. Hence \(B_X^\pi(P;s)\ll_{\pi,A,b}1\) on this line. Lemma~\ref{lem:strip} applied to \(G_X\) on \([0,b]\) with exponents \(0,-1/2\) gives
\begin{equation}\label{eq:shiftdiff}
 A_{2X}^\pi(P;s)-A_X^\pi(P;s)\ll X^{-1/2-\delta}
             \qquad(s\in\mathcal K)
\end{equation}
for some \(\delta>0\).

Hold \(P\) fixed and sum over \(X,2X,4X,\ldots\). For \(P\in\mathcal P_X(A)\), apply~\eqref{eq:shiftdiff} with the same enlarged exponent \(B=B(A)\) at every length, as in Section~\ref{sec:uniform}. The dyadic sequence converges locally uniformly in \(\sigma>0\). For \(\sigma>2\), the absolutely convergent divisor expansion and the density \(\rho_P(l)/l\) identify its limit with~\eqref{eq:automean}. The identity theorem extends the equality to \(\sigma>0\), independently of the starting length. Summation of~\eqref{eq:shiftdiff} gives~\eqref{eq:meanLGR}.

\smallskip\noindent\emph{From (iv) to (i).}\quad
Fix \(s\) with \(\sigma>0\). For a family of polynomial growth,~\eqref{eq:meanLGR} bounds the squared errors by \(O(X^{-1-2\delta})\). This proves~\eqref{eq:twistedzero}. The cases \(q\ge1\) follow from the Chinese remainder theorem. The argument also works for degree one, since translation preserves degree.\hfill\(\square\)

\smallskip\noindent\emph{Equal local root counts.}\quad
An equivalent form of \textup{(iii)} is
\[
 \sqrt X\,|A_X^\pi(P;it)-A_X^\pi(Q;it)|\ll_{\pi,A,t,\eps}X^\eps
\]
for each \(t\in\mathbb R\) and \(A,\eps>0\), uniformly in \(P,Q\in\mathcal P_X(A)\) with \(\rho_P(p)=\rho_Q(p)\) for all \(p\).
Indeed the Euler products cancel, so the strip argument from \textup{(ii)} to \textup{(iii)} applies to the difference.
Conversely \(P(T+X),P(X+1-T)\) give \(B_X^\pi(P;it)/X\) as the difference of their means, after enlarging \(A\).

For later use we extract the local coefficients from the translates of \(T\) alone. Assume the equivalent conditions for degree one. Fix \(0<\eta<1\) and, for each prime \(p\), put \(X=\lceil p^\eta\rceil\), \(P=T+p-X\). The last term of the sum is
\begin{equation}\label{eq:point}
 W_{\pi,s}(p)=X A_X^\pi(P;s)-(X-1)A_{X-1}^\pi(P;s).
\end{equation}
At both lengths \(P\) has polynomial growth and \(\HH_\pi(P;s)=\HH_\pi(T;s)\). Thus by~\eqref{eq:meanLGR} the right side is \(O_{\pi,\eta}(p^\eta)\) for \(\sigma=\eta,\ |t|\le5\). As \(t\) varies, \(p^{-s}\) describes the whole circle of radius \(p^{-\eta}\). Cauchy's estimate applied to
\[
 1-W_{\pi,s}(p)=c_{\pi,s}(p)=\sum_{j=1}^{d_\pi} b_j(p)p^{-js}
\]
gives \(b_j(p)\ll_{\pi,\eta}p^{(j+1)\eta}\). Since \(\eta\) is arbitrary, for \(\sigma\ge0\) we have
\begin{equation}\label{eq:localshift}
 |c_{\pi,s}(p)|\ll_{\pi,\eps}p^{-\sigma+\eps},\qquad
 |W_{\pi,s}(m)|\ll_{\pi,\eps}(1+|m|)^\eps .
\end{equation}
Here we used \(C^{\omega(n)}+\tau(n)\ll_{C,\eps} n^\eps\) for fixed \(C\ge1\), where \(\omega\) counts distinct prime divisors and \(\tau\) counts positive divisors.

% Tests with prescribed local exclusions. Translation preserves the test class.
\begin{remark}[Avoiding finitely many primes]
\resultbookmark[3]{Avoiding finitely many primes}{lgr.finiteprimes}%
Fix a finite set \(S\) of primes and let
\[
 \mathcal C_S=\{P\in\mathcal P:
             P\bmod\ell\in\F_\ell^\times\ \text{for every }\ell\in S\}.
\]
Here the reduction is a nonzero constant in \(\F_\ell[T]\).
In each of the four conditions of Theorem~\ref{th:criterion} it suffices
to use polynomials in \(\mathcal C_S\), with \(S\) fixed as \(X\) varies.
This also holds in the degree-one version. In particular, we may impose
\(P\equiv1\pmod 2\) coefficientwise. Every value of such a polynomial
is odd, so it has no integral zero.
\end{remark}

\begin{proof}
For \(\ell\in S\) the factors at \(\ell\) in \(W_{\pi,s}(P(n))\)
and \(\HH_\pi(P;s)\) are both one.
The class \(\mathcal C_S\) is invariant under integral translations,
so the proof of Theorem~\ref{th:criterion} gives the equivalence of
the restricted conditions.

To recover~\eqref{eq:localshift}, put \(M=\prod_{\ell\in S}\ell\).
For \(p\notin S\) and \(0<\eta<1\) take
\[
 X=\lceil p^\eta\rceil,\qquad P(T)=M(T-X)+p .
\]
Then \(P\in\mathcal C_S\), \(P(X)=p\), and
\(\HH_\pi(P;s)=\prod_{\ell\nmid M}(1-c_{\pi,s}(\ell)/\ell)\)
is independent of \(p\). Apply~\eqref{eq:meanLGR} to this same \(P\)
at lengths \(X\) and \(X-1\). As in~\eqref{eq:point} we get
\(W_{\pi,\eta+it}(p)\ll_{\pi,S,\eta}p^\eta\) for \(|t|\le5\).
The Cauchy estimate used above gives~\eqref{eq:localshift}, since
the finitely many primes in \(S\) can be absorbed into the constant.

We now remove one restriction at a time from~\eqref{eq:adjacent}.
Fix \(\ell\in S\) and a nonconstant
\(P\in\mathcal P_X(A)\cap\mathcal C_{S\setminus\{\ell\}}\)
of degree \(D\). Starting with \(j=a=0\), write on each residue class
\(n=a+\ell^j m\), \(0\le a<\ell^j\),
\[
 P(a+\ell^j T)=\ell^e Q(T),\qquad Q\in\Z[T],\qquad
 \overline Q:=Q\bmod\ell\ne0 ,
\]
taking \(e\) maximal. Stop on this class if \(\overline Q\) is
constant or \(\ell^j>\sqrt X\). Otherwise split it into the \(\ell\)
classes \(m=r+\ell u\), \(0\le r<\ell\).

For each \(r\), write \(Q(r+T)=\sum_i c_iT^i\) and let \(h_r\)
be the least \(i\) with \(\ell\nmid c_i\). Thus \(h_r\) is the
multiplicity of \(r\) as a root of \(\overline Q\), with \(h_r=0\)
at a nonroot. In \(Q(r+\ell T)\) the coefficient of \(T^{h_r}\)
has valuation exactly \(h_r\), and all higher coefficients are
divisible by \(\ell^{h_r+1}\). After division by the common power of
\(\ell\), the new reduction has degree at most \(h_r\). Since
\(\sum_r h_r\le\deg\overline Q\), the sum of these degrees at each
depth is at most \(D\). Thus at most \(D\) classes split at each
depth, giving \(O_{\ell,D}(\log X)\) terminal classes.

If \(\ell^j>\sqrt X\), at most \(O(\sqrt X)\) terms occur on the
class, contributing \(O(X^{1/2+o(1)})\) by~\eqref{eq:localshift}.
On any other terminal class \(Q\in\mathcal C_S\), since the
substitution and division by \(\ell^e\) preserve the conditions
at the other primes. Also \(\ell\nmid Q(m)\), so
\[
 W_{\pi,it}(P(a+\ell^j m))=W_{\pi,it}(\ell^e)W_{\pi,it}(Q(m)).
\]
The first factor is bounded independently of \(e\). The two intervals
in \(m\) are adjacent and their lengths differ by at most one.
Removing an outer endpoint if necessary costs \(X^{o(1)}\).
Their common length \(L\) is \(\gg\sqrt X\), so after translation
the polynomial has height \(X^{O_A(1)}=L^{O_A(1)}\).
The restricted estimate~\eqref{eq:adjacent} gives
\(O(\sqrt L\,X^{o(1)})\) on this class. Summing over the classes proves
\eqref{eq:adjacent} for \(\mathcal C_{S\setminus\{\ell\}}\).
Iteration removes all restrictions, preserving degree throughout.
\end{proof}

\begin{corollary}\label{cor:domain}
For a fixed \(\pi\), each of the following conditions is equivalent to Theorem~\ref{th:criterion}\textup{(i)}.
\begin{enumerate}
\item \(W_{\pi,s}\in\operatorname{Dom}(A_0)\) for every \(\re s>0\).
\item For every \(\re s>0\) there is a function \(H_s:\mathcal P\to\C\) such that for every family of polynomial growth
\[
 \bigl(A_X^\pi(P_X;s)-H_s(P_X)\bigr)_{X\ge1}
                 \in\bigcap_{\nu>2}\ell^\nu .
\]
\end{enumerate}
In either case the mean is necessarily \(\HH_\pi(\,\cdot\,;s)\).
\end{corollary}
\begin{proof}
Condition \textup{(i)} of Theorem~\ref{th:criterion} implies the first condition, and \(\ell^2\subset\ell^\nu\) for \(\nu>2\) gives the second. Assume the second. Fix \(s\). For the family \(P_X=P\), the value \(H_s(P)\) is the ordinary limit. Shifting the interval by a fixed positive integer \(b\) changes the sum to the sum of length \(X+b\) less the first \(b\) terms. Hence \(H_s(P(T+b))=H_s(P)\), and negative shifts follow by inversion.

Use \(E_X,e_X\) from Lemma~\ref{lem:tail} with limit \(H_s\). For any \(\nu>2\), choosing a maximizing polynomial at each length gives \(\sum_{X\ge3}e_X(B)^\nu<\infty\) for every \(B>0\).
Take absolute values to the power \(\nu\) in~\eqref{eq:cut} and sum over \(X\le Y\le2X\). For a suitable \(B=B(A)\) we obtain
\[
 X e_X(A)^\nu\ll_\nu\sum_{N\ge X}e_N(B)^\nu=o(1).
\]
Letting \(\nu\downarrow2\) gives \(e_X(A)\ll_\eps X^{-1/2+\eps}\) for every \(\eps>0\). The proof of \textup{(ii)} \(\Rightarrow\) \textup{(iii)} in Theorem~\ref{th:criterion} needs only the bound \(G_X(s)\ll X^{o(1)}\) at each fixed interior point. This follows by subtracting the estimates at \(X\) and \(2X\), since \(H_s(P)\) cancels. The theorem now gives \LGR{} for all the twists, and uniqueness identifies \(H_s\).
\end{proof}

For \(\pi=\one_\Q\), Theorem~\ref{th:criterion}\textup{(i)} is equivalent to \(\mathrm{LGA}_1\) of~\cite[Corollary~1.4]{ZZW}, which by Section~\ref{sec:uniform} reads
\[
 \sup_{P\in\mathcal P_X(A)}
 \left|(A_X\Phi_s)(P)-\prod_p(1-\rho_P(p)p^{-1-s})\right|
 \ll_{A,\mathcal K,\eps}X^{-1/2+\eps}\qquad(s\in\mathcal K)
\]
for every \(A,\eps>0\) and compact \(\mathcal K\subset\{\re s>0\}\).
This follows from \textup{(iv)}, constants having zero error. Conversely, subtract at \(X\) and \(2X\), enlarging \(A\) at \(2X\).
As above, \(G_X(s)\ll X^{o(1)}\) at each interior point suffices for \textup{(iii)}.

\subsection{An unconditional range}

\begin{proposition}\label{prop:elementary}
For every \(K,\pi\) as in Section~\ref{sec:euler}, \LGR{} holds for all real \(w>1\).
More precisely, for fixed \(A>0\) and \(\sigma>1/2\), uniformly in \(t\in\mathbb R\),
\[
 \sup_{P\in\mathcal P_X(A)}
 \bigl|A_X^\pi(P;\sigma+it)-\HH_\pi(P;\sigma+it)\bigr|
 \ll_{\pi,A,\sigma} X^{-\min(1,\sigma)+o(1)}.
\]
\end{proposition}
\begin{proof}
Put \(s=\sigma+it\), \(g(d)=\mu(d)\prod_{p\mid d}c_{\pi,s}(p)\), and fix
\(0<\lambda<\min(1/2,\sigma-1/2)\).
The Rankin--Selberg estimate in the proof of Proposition~\ref{prop:continuity},
with \(w=1/2+\sigma\) and \(\eta=1/2+\lambda\), gives
\[
 \sum_{d\ge1}d^{2\lambda}|g(d)|^2
 =\prod_p\bigl(1+p^{2\lambda}|c_{\pi,s}(p)|^2\bigr)
 \ll_{\pi,\sigma,\lambda}1 .
\]
Indeed, taking absolute values of the individual ideal terms before summing at each \(p\) removes the dependence on \(t\).

Constant polynomials have zero error. Write a nonconstant \(P\in\mathcal P_X(A)\)
as \(hR\), with \(h>0\) and \(R\) primitive of degree \(D\ll_A1\).
Put \(\rho(d)=\rho_R(d)\) and
\(N_d=\#\{1\le n\le X:R(n)\ne0,\ d\mid R(n)\}\).
Factoring out the primes dividing \(h\) and expanding both products gives
\[
 X\bigl(A_X^\pi(P;s)-\HH_\pi(P;s)\bigr)
 =W_{\pi,s}(h)\sum_{(d,h)=1}g(d)\left(N_d-\frac{X\rho(d)}d\right).
\]
Here \(|W_{\pi,s}(h)|\le X^{o(1)}\), since \(h\le X^A\) and the preceding square sum gives \(c_{\pi,s}(p)\ll_{\pi,\sigma,\lambda}1\).

For squarefree \(d\) we have \(\rho(d)\le D^{\omega(d)}\).
If \(d\le X\), the discrepancy is at most \(\rho(d)+D\).
If \(d>X\), each root class contributes at most once, so \(N_d\le\rho(d)\).
Moreover \(N_d=0\) for \(d>X^A\). Hence the divisor bound gives
\[
 \sum_{d>X}\mu^2(d)N_d^2
 \le X^{o(1)}\sum_{\substack{n\le X\\R(n)\ne0}}\tau(|R(n)|)
 \le X^{1+o(1)} .
\]
It follows that
\[
 \begin{aligned}
 \sum_{d\ge1}\frac{\mu^2(d)}{d^{2\lambda}}
       \left|N_d-\frac{X\rho(d)}d\right|^2
 &\ll \sum_{d\le X}\frac{\mu^2(d)(\rho(d)+D)^2}{d^{2\lambda}}
       +X^{1-2\lambda+o(1)}\\
 &\quad +X^2\sum_{d>X}\frac{\mu^2(d)\rho(d)^2}{d^{2+2\lambda}}
 \ll X^{1-2\lambda+o(1)} .
 \end{aligned}
\]
Cauchy--Schwarz now bounds the error in the mean by \(X^{-1/2-\lambda+o(1)}\).
Taking \(\lambda\) arbitrarily close to its upper limit proves the stated estimate.
Since \(\min(1,\sigma)>1/2\), the errors are square summable for every family of polynomial growth.
\end{proof}

\section{Dilation and the critical line}\label{sec:consequences}
\subsection{Recovering the reciprocal Euler product}\label{sec:two}
By Theorem~\ref{th:criterion} we may take \(P=T\). A norm twist gives the central character normalization of~\cite{HT}. We call the zeros of the completed function (with poles retained) nontrivial.

\begin{theorem}[Mellin representation of the reciprocal \(L\)-function]\label{th:twoL}
\resultbookmark[3]{Theorem \thetheorem. Mellin representation of the reciprocal L-function}{lgr.twoL}%
Assume \LGR{} for degree-one polynomials and for every fixed twist \(\pi_t\). Then all nontrivial zeros of \(L(w,\pi)\) have real part \(1/2\).
More precisely, put
\[
 S_s(x)=\sum_{1\le n\le x}W_{\pi,s}(n),\qquad
 J=\int_0^\infty\bigl(\lfloor2x\rfloor-2\lfloor x\rfloor\bigr)\frac{dx}{x^{3/2}}.
\]
Then \(0<J<\infty\), and locally uniformly for \(\sigma>0\),
\begin{equation}\label{eq:recipL}
 \frac{1}{L(1/2+s,\pi)}
 =\frac1J\int_0^\infty\bigl(S_s(2x)-2S_s(x)\bigr)\frac{dx}{x^{3/2}}.
\end{equation}
\end{theorem}
\begin{proof}
The integrand defining \(J\) vanishes below \(1/2\), and the difference of the integer parts takes both values \(0,1\).
For \(x\ge2\) and \(N=\lfloor x\rfloor\), the numerator on the right of~\eqref{eq:recipL} is
\(B_N^\pi(T;s)\), up to at most one term \(W_{\pi,s}(2N+1)\).
This term is \(O_{\pi,\eps}(N^\eps)\) by~\eqref{eq:localshift}. By~\eqref{eq:shiftdiff} the numerator is \(O_{\mathcal K}(x^{1/2-\delta})\) for \(x\ge2\), with some \(\delta>0\) on each compact \(\mathcal K\subset\{\sigma>0\}\).
Thus the integral is holomorphic there.

For large \(\sigma\) the divisor expansion gives
\[
 S_s(2x)-2S_s(x)
 =\sum_{d\ge1}\mu(d)\prod_{p\mid d}c_{\pi,s}(p)
   \bigl(\lfloor2x/d\rfloor-2\lfloor x/d\rfloor\bigr).
\]
The integral of the last factor against \(x^{-3/2}dx\) is \(J/\sqrt d\). Absolute convergence permits integration term by term. After division by \(J\) the result is
\[
 \prod_p\left(1-\frac{c_{\pi,s}(p)}{\sqrt p}\right)
   =\prod_p D_{\pi,p}(p^{-1/2-s}).
\]
This proves~\eqref{eq:recipL} by continuation. The reciprocal of the completed \(L\)-function is also holomorphic to the right of \(1/2\), since reciprocal gamma factors are entire. Since \(\pi\) is unitary, the completed function of its contragredient is the complex conjugate of that of \(\pi\) at the conjugate argument. The functional equation~\cite[\S3.1]{HT} thus pairs every zero \(\rho\) with \(1-\bar\rho\).
\end{proof}

\begin{corollary}\label{cor:aurh}
Under \LGR{}, the nontrivial zeros of all standard unitary cuspidal \(L\)-functions over number fields lie on the critical line. This includes the \(L\)-functions of unitary Hecke characters and all Dedekind zeta functions. In the open critical strip an Artin \(L\)-function has neither zeros nor poles off this line.
\end{corollary}
\begin{proof}
For the last assertion, Brauer induction and Artin formalism~\cite{Serre,Neukirch} express the function as a product of integral powers of finite-order Hecke \(L\)-functions over intermediate fields. Each factor is holomorphic and nonzero off the line in the open strip. The argument leaves open the possibility of poles on the line.
\end{proof}

\subsection{The endpoint of square summability}\label{sec:gaussian}

The restriction \(w>1/2\) in Conjecture~\ref{conj:lgr} is necessary. This is already visible for two fixed progressions.
Let \(\pi_i=\one_{\Q(i)}\), and let \(\chi=\chi_{-4}\) be the nonprincipal character modulo \(4\). The factorization of the Dedekind zeta function of \(\Q(i)\) gives
\[
 D_{\pi_i,p}(u)=(1-u)(1-\chi(p)u),\qquad
 W_{\pi_i,0}(p)=-\chi(p)(1-p^{-1/2}).
\]

\begin{proposition}\label{prop:gauss}
Unconditionally, for \(W=W_{\pi_i,0}\),
\[
 \sum_{X\ge2}\left|(A_XW)(4T-3)-(A_XW)(4T-1)\right|^2=\infty .
\]
In particular, the assertion of \LGR{} at \(q=0\) fails for \(\pi_i\) if we admit \(w=1/2\).
\end{proposition}
\begin{proof}
Put \(a(n)=\chi(n)W(n)\) and \(S(x)=\sum_{n\le x}a(n)\).
The difference of the two means is \(S(4X)/X\). Write \(\zeta^{(2)}(w)=(1-2^{-w})\zeta(w)\).
For \(\re w>1\), setting \(u=p^{-w}\) in each factor, we find
\[
 \sum_{n\ge1}\frac{a(n)}{n^w}
 =\prod_{p>2}\frac{1-(1+\chi(p))u+u/\sqrt p}{1-\chi(p)u}
 =\frac{\zeta^{(2)}(w+1/2)}{\zeta^{(2)}(w)L(2w,\chi)}\,B(w).
\]
The factor of \(B\) at \(p>2\) is
\[
 \frac{(1-(1+\chi(p))u+u/\sqrt p)(1-u/\sqrt p)}
 {(1-u)(1-\chi(p)u)(1-\chi(p)u^2)}
 =1+O\bigl(|u|^3+p^{-1/2}|u|^2\bigr)
\]
locally uniformly for \(\re w>1/3\). At \(w=1/2\) substitution of \(u=p^{-1/2}\) gives one at every prime. Thus \(B(1/2)=1\), and the series has a simple pole there since \(\zeta(1/2)\ne0\) and \(L(1,\chi)=\pi/4\).

If the series of squared differences converged, then \(\int_1^\infty |S(x)|^2x^{-2}\,dx<\infty\), since \(|a(n)|\le1\). Partial summation and Cauchy--Schwarz would continue the series by \(w\int_1^\infty S(x)x^{-w-1}\,dx\) to \(\re w>1/2\), with growth \(O((w-1/2)^{-1/2})\) as \(w\downarrow1/2\) on the real axis. This contradicts the pole.
The two progressions have identical root counts at every prime. If~\eqref{eq:zeroideal} held at this endpoint, their values under \(A_0W\) would agree. Applying~\eqref{eq:defmean} to the two constant families and subtracting would contradict the divergence just proved.
\end{proof}

\section{Galois orbits and arithmetic equivalence}\label{sec:algebra}
\subsection{The order of vanishing}\label{sec:onemean}

For the trivial character of \(\Q\) we write
\[
 \HH_P(s)=\HH_{\one_\Q}(P;s)=\prod_p(1-\rho_P(p)p^{-1-s}).
\]
The results in this section concern this product alone and are unconditional. Let \(P\) be nonconstant and \(P^\flat\) the product of its distinct primitive irreducible factors, each with positive leading coefficient. Put
\[
 \mathcal A_P=\Q[T]/(P^\flat)\simeq\prod_{\nu=1}^r K_\nu,\qquad
 \zeta_{\mathcal A_P}=\prod_{\nu=1}^r\zeta_{K_\nu}.
\]
Isomorphic fields are counted separately. Let \(U\) be the set of distinct roots of \(P\) in a finite Galois splitting field \(L\) with group \(G\). The \(r\) orbits of \(G\) on \(U\) are the sets of embeddings of the fields \(K_\nu\). At all but finitely many primes,
\begin{equation}\label{eq:frob}
 a_p:=\rho_P(p)=\#U^{\operatorname{Frob}_p}
 =\sum_\nu\#\{\mathfrak p\subset\mathcal O_{K_\nu}:\mathrm N\mathfrak p=p\}.
\end{equation}
Indeed, outside the primes dividing the content of \(P\), the leading coefficient of \(P^\flat\) or its discriminant, reduction identifies the geometric roots with a Frobenius set whose cycles give the residue degrees~\cite{Neukirch,Sutherland}. We use \(a_p=\rho_P(p)\) also at the excluded primes.

\begin{theorem}\label{th:tensor}
Let \(S_P=\{p:\rho_P(p)=p\}\). Then
\begin{align}
 Z_P(w):=\HH_P(w-1)
   &=\prod_p(1-a_p p^{-w})=\frac{E_P(w)}{\zeta_{\mathcal A_P}(w)}
                  \qquad(\re w>1),\label{eq:root}\\
 \ord_{s=0}\HH_P(s)&=\#(G\backslash U)+|S_P|.\label{eq:order}
\end{align}
The Euler product for \(E_P\) converges normally in \(\re w>1/2\), and is bounded in each half-plane \(\re w\ge1/2+\delta\), \(\delta>0\). Its zeros there come precisely from the factors \(1-a_pp^{-w}\).
\end{theorem}
\begin{proof}
At almost every \(p\) the coefficient of \(p^{-w}\) in the local factor of \(\zeta_{\mathcal A_P}\) is \(a_p\), by~\eqref{eq:frob}. Multiplication by \(1-a_pp^{-w}\) leaves \(1+O_P(p^{-2\re w})\). The local zeta factors are regular and nonzero throughout this half-plane. At \(w=1\) the denominator in~\eqref{eq:root} has a pole of order \(r\), and the numerator a simple zero from each \(p\in S_P\).
\end{proof}

For example, \(T(T-1)\) and \(T(T-2)\) both have two rational roots. Their orders in~\eqref{eq:order} are \(3\) and \(2\), respectively, because the first polynomial vanishes on all of \(\F_2\).

More generally, the proof applies to a nonempty finite \(G\)-set \(U\) and any sequence \(a_p\) of nonnegative integers agreeing with its Frobenius fixed-point counts outside a finite set. Use the finite \'etale algebra \(\mathcal A=\prod_{\mathcal O\in G\backslash U} L^{H_{\mathcal O}}\), where \(H_{\mathcal O}\) is a point stabilizer in the orbit \(\mathcal O\). For instance, a Cartesian product of two root sets gives the tensor product of the two algebras. Its number of orbits is the dimension of the space of \(G\)-maps between the two complex permutation modules, since a matrix is equivariant precisely when its entries are constant on orbits of pairs~\cite{Serre}.

By~\eqref{eq:frob} and the prime ideal theorem for each fixed field~\cite{LO},
\(\sum_{p\le y}a_p\log p=ry+O_P(y/\log^2 y)\). Indeed prime ideals of higher residue degree and higher powers contribute \(O_P(\sqrt y\log^2 y)\). Subtracting \(r\) times the analogous formula for rational primes and summing by parts gives
\begin{equation}\label{eq:mertens}
 \sum_p\frac{\rho_P(p)-r}{p}\quad\text{converges in order of increasing primes.}
\end{equation}

\subsection{The zero set and the natural boundary}\label{sec:natural}
How much of \(\mathcal A_P\) can be recovered from \(\HH_P\)? Its zeta function is already determined by the set of zeros of \(\HH_P\) in an arbitrarily small right half-disc about \(s=-1\). For this we need a factorization valid beyond the half-plane of Theorem~\ref{th:tensor}.
Choose a finite set of primes \(\Sigma\) outside which \(L\) is unramified and~\eqref{eq:frob} holds. A superscript \(\Sigma\) indicates omission of the corresponding Euler factors.

\begin{lemma}\label{lem:fullfactor}
For every integer \(N\ge1\) we have a factorization
\begin{equation}\label{eq:fullfactor}
 Z_P(w)=E_N(w)\prod_{n=1}^N\prod_{J}
                   \zeta_{L^J}^{\Sigma}(nw)^{-b_{n,J}},
 \qquad b_{n,J}\in\Z ,
\end{equation}
where \(J\) runs through representatives of the conjugacy classes of subgroups of \(G\).
In \(\re w>1/(N+1)\) the function \(E_N\) is holomorphic, and its zeros, with multiplicities, are precisely those of the factors \(1-a_pp^{-w}\).
In particular, \(Z_P\) has a single-valued meromorphic continuation to \(\re w>0\).
\end{lemma}
\begin{proof}
We first factor a formal power series, independently of the prime. In the Burnside ring of \(G\), the sum and product of finite \(G\)-sets are given by disjoint union and Cartesian product. To a \(G\)-set \(V\) attach the series
\[
 S_t(V)=\sum_{j\ge0}[\operatorname{Sym}^j V]t^j ,
\]
where \(\operatorname{Sym}^j V\) consists of the multisets of \(j\) elements of \(V\).
Since \(S_t(V\sqcup W)=S_t(V)S_t(W)\), this definition extends to virtual \(G\)-sets.
The coefficient of \(t\) in \(S_t(B)\) is \(B\). We can therefore determine, one after another, unique elements \(B_n=\sum_J b_{n,J}[G/J]\) satisfying
\[
 1-[U]t=\prod_{n\ge1} S_{t^n}(B_n)^{-1}.
\]
In fact, \(B_n\) is minus the coefficient of \(t^n\) in \((1-[U]t)\prod_{j<n}S_{t^j}(B_j)\).

For \(\gamma\in G\), counting fixed points defines a ring homomorphism. A multiset is fixed precisely when its multiplicity function is constant on each cycle \(C\) of \(\gamma\).
Thus \(S_t(V)\) maps to \(\prod_C(1-t^{|C|})^{-1}\).
With \(V=G/J,\ \gamma=\operatorname{Frob}_p,\ t=p^{-w}\), this is the Euler factor of \(\zeta_{L^J}\) at \(p\notin\Sigma\).

On stopping the formal identity at \(n=N\), the two sides agree through degree \(N\). Their local quotient is consequently \(1+O_{L,U,N}(p^{-(N+1)\re w})\) as \(p\to\infty\), uniformly on compact subsets of \(\re w>1/(N+1)\).
These quotients, together with the factors \(1-a_pp^{-w}\) at \(p\in\Sigma\), give a normally convergent product for \(E_N\). None of the local zeta factors has a zero or pole there.
\end{proof}

The assertions below for a single product also follow from Moroz~\cite[Propositions~1 and~2]{Moroz}. For \(1-\chi t\), with \(\chi\) the permutation character of \(U\), his product is \(1/Z_P(w)\) up to finitely many Euler factors. We use~\eqref{eq:fullfactor} to compare two products. The fields occurring there belong to a fixed finite list, independent of \(N\). The following comparison is the case of the pairs \((P,T)\) and \((Q,T)\) in~\cite[Theorem~2.3]{ZZW}.

\par\penalty-350\relax
\begin{theorem}\label{th:rigidity}
For two nonconstant polynomials \(P,Q\) put \(\mathcal A=\mathcal A_P,\ \mathcal A'=\mathcal A_Q\).
The following conditions are equivalent.
\begin{enumerate}
\item \(\zeta_{\mathcal A}=\zeta_{\mathcal A'}\).
\item For some \(\eta>0\) the functions \(\HH_P(s)\) and \(\HH_Q(s)\) have the same zeros in
\(\re s>-1,\ |s+1|<\eta\), without regard to multiplicity.
\item Their quotient admits meromorphic continuation across some point of the line \(\re s=-1\).
\end{enumerate}
If these conditions hold, the quotient is meromorphic in the whole plane. For a single function \(\HH_P(s)\) the line \(\re s=-1\) is a natural boundary if \(\deg P^\flat\ge2\). Otherwise the function is meromorphic in the whole plane.
\end{theorem}

\begin{proof}
Take \(L\) to be a common splitting field and let \(\chi,\chi'\) denote the permutation characters of \(G\) on the two sets of roots.
We first translate (i) into the equality \(\chi=\chi'\).
In one direction compare the coefficients at primes in the two Dirichlet series and use~\eqref{eq:frob} and Chebotarev's theorem.

In the other direction, the two permutation modules are isomorphic. This accounts even for the ramified primes. Indeed, if \(I_p\) denotes inertia and \(\phi_p\) a lift of arithmetic Frobenius, the Euler factor of \(\zeta_{\mathcal A}\) is
\[
 \det(1-p^{-w}\phi_p\mid\C[U]^{I_p})^{-1}.
\]
The sums over the \(I_p\)-orbits form a basis of \(\C[U]^{I_p}\). The lengths of the cycles of \(\phi_p\) on this basis are the residue degrees~\cite{Neukirch,Sutherland}.

It follows from (i) that only finitely many Euler factors of the two products can differ. Their quotient is meromorphic in the plane and has neither zeros nor poles in a sufficiently small punctured disc about \(w=0\), where \(w=1+s\). This proves (ii) and (iii).

Suppose \(\chi\ne\chi'\). There is a conjugacy class \(\mathcal C\) on which the characters differ and the larger value is \(j\ge2\).
Otherwise, since both sets are nonempty, the characters agree at the identity and differ everywhere by at most \(1\). Thus
\[
 0<\langle\chi-\chi',\chi-\chi'\rangle_G\le1-|G|^{-1}<1 ,
\]
contrary to integrality. We may suppose \(\chi(\mathcal C)=j\).

Let \(a<b\) be real. For each sufficiently large prime \(p\) with Frobenius in \(\mathcal C\) choose a nonzero integer \(l\) such that
\[
 w_p=\frac{\log j+2\pi i l}{\log p},\qquad a<\im w_p<b .
\]
Only the first of the two factors at \(p\) vanishes at \(w_p\), and the zero is simple.
The choice \(l\ne0\) rules out a zero at any other prime \(p'\), since comparison of imaginary parts would give \(\log p'/\log p\in\Q\).

For \(p\le j^N\) we have \(\re w_p\ge1/N\), so we may use~\eqref{eq:fullfactor} for both products with this \(N\), taking a common exceptional set. There are \(\gg j^N/N\) such points by Chebotarev~\cite{LO}. Since \(w_p\) is nonreal, its order can change only if \(nw_p\) is a zero of one of the finitely many \(\zeta_{L^J}\), for some \(n\le N\). The height of this zero is \(O_{a,b}(N)\). Moreover, it determines \(p\), since the equality \(nw_p=n'w_{p'}\) again forces \(\log p'/\log p\in\Q\). The zero count~\cite{HSW} thus gives only \(O_{L,a,b}(N\log(2N))\) exceptions.

Thus infinitely many of the \(w_p\) are zeros of the first function and regular nonzero points of the second. They approach the imaginary axis in every strip \(a<\im w<b\). A strip sufficiently close to zero rules out (ii). Choosing the closed segment \([ia,ib]\) inside a disc of continuation in (iii) would give an accumulation of zeros or poles of a nonzero meromorphic function.

The same argument applies to the finite \(G\)-sets of the preceding subsection whenever the two sequences arise from a common Galois extension. For a single product with \(|U|\ge2\), take the identity class and \(j=|U|\) in the same argument. This gives the natural boundary. If \(|U|=1\), the function \(Z_P\) differs from \(1/\zeta(w)\) by only finitely many Euler factors.
\end{proof}

\setlength{\abovedisplayskip}{6pt plus 2pt minus 2pt}
\setlength{\belowdisplayskip}{6pt plus 2pt minus 2pt}
\section{Boundary estimates and sharpness}\label{sec:analysis}

\subsection{Crossing the imaginary axis}\label{sec:boundary}

We return to the finite means and recall the boundary criterion of~\cite[Theorem~3.1]{ZZW}. The difficulty at \(s=0\) is that the constant in an estimate on a compact subset of the open half-plane may depend on its distance from the axis.
For a sequence of entire functions, consider \(F_X-F_{2X}\). The unknown limit cancels, and the difference is entire. Once we have estimated it on the axis, a telescoping sum will give the continuation of the limit itself.

Let \((F_X)_{X\ge2}\) be a sequence of entire functions tending locally uniformly to \(\HH\) in \(\sigma>0\), and write \(M_X=U(2X)^d\), with \(1\le d\le D,\ U\ge1\).
We allow auxiliary parameters in the functions and in \(U,d\), held fixed in taking the limit. The estimates are uniform in these parameters. In a region depending on \(d\), local uniformity presupposes a fixed positive distance from the boundary.
Suppose that throughout the plane, for every \(\eta>0\),
\begin{equation}\label{eq:trivial}
 |F_X(s)|\ll_\eta M_X^{\max(0,-\sigma)+\eta}.
\end{equation}
Write \([s^j]\) for the \(j\)th Taylor coefficient at zero. All estimates on compact sets allow dependence on the compact set.

\begin{theorem}[The boundary criterion]\label{thm:boundary}
\resultbookmark[3]{Theorem \thetheorem. The boundary criterion}{lgr.boundary}%
Under these assumptions the following two estimates are equivalent, each being required for every \(\eps>0\).
\begin{align}
 |F_X(s)-\HH(s)|&\ll_\eps X^{-1/2}M_X^\eps
&&(\text{locally uniformly in }\sigma>0),\label{eq:height}\\
 \sup_{|t|\le T}|F_X(it)-F_{2X}(it)|&\ll_{T,\eps}X^{-1/2}M_X^\eps
       &&(T>0).\label{eq:edge}
\end{align}
In this case \(\HH\) extends holomorphically to \(\sigma>-1/(2d)\), where, locally uniformly,
\begin{equation}\label{eq:extended}
 |F_X(s)-\HH(s)|\ll_\eps X^{-1/2}M_X^{\max(0,-\sigma)+\eps}.
\end{equation}
In particular, for every \(j\ge0\),
\begin{equation}\label{eq:transfer}
 [s^j]F_X(s)=[s^j]\HH(s)+O_{j,\eps}(X^{-1/2}M_X^\eps).
\end{equation}
\end{theorem}
\begin{proof}
We first record a consequence of the maximum principle. Suppose \(G=G_M\), \(M\ge2\), is holomorphic in the right half-plane and continuous up to its boundary, with \(|G(z)|\ll_R M^C\) on each closed right half-disc of radius \(R\), where \(C\) is independent of \(R\). If \(G(it)\ll M^{o(1)}\) uniformly on each bounded interval of \(t\), then \(G(z)\ll M^{o(1)}\) locally uniformly on the closed half-plane.

Indeed, for \(\eta>0\) apply the maximum principle to \(G(z)M^{-\eta\sqrt z}\), taking the principal square root. On the semicircle \(|z|=R\) we have \(\re\sqrt z\ge\sqrt{R/2}\), so for \(R\) sufficiently large the product is \(O_R(1)\) there. It is \(O_{R,\eta}(M^\eta)\) on the diameter. Thus on each fixed compact set we have \(|G(z)|\ll_{R,\eta} M^{\eta(1+\re\sqrt z)}\), as required.

Put \(R_X=F_X-F_{2X}\) and \(M=M_{2X}\asymp_D M_X\). For bounded \(t\),
\[
 \sqrt X\,R_X(\delta+it)\ll M^{o(1)}
\]
with any fixed \(\delta>0\) under~\eqref{eq:height}, by cancellation of the main terms, or with \(\delta=0\) under~\eqref{eq:edge}. By~\eqref{eq:trivial} the observation applies to both
\[
 \sqrt X\,R_X(\delta+z),\qquad
 \sqrt X\,M^{-z}R_X(\delta-z).
\]
We obtain \(\sqrt X\,|R_X(s)|\ll M^{\max(0,\delta-\sigma)+o(1)}\).
Taking \(0<\delta<\eta/2\) in the first case and \(\delta=0\) in the second gives, locally uniformly in \(s\),
\[
 R_X(s)\ll_\eta X^{-1/2}M_X^{\max(0,-\sigma)+\eta}\qquad(\eta>0).
\]
This includes~\eqref{eq:edge}. On compact subsets of \(\sigma>-1/(2d)\), choose \(0<\eta<\eps\) so that \(d(\max(0,-\sigma)+\eta)<1/2\) throughout. Then \(F_X-\sum_{\ell\ge0}R_{2^\ell X}\) converges normally to a continuation of \(\HH\), independent of \(X\) by uniqueness. Summing the geometric majorant gives~\eqref{eq:extended}, hence~\eqref{eq:height}. On a circle of radius less than \(\min(1/(4D),\eps/2)\) about zero, apply~\eqref{eq:extended} with \(\eps/2\) and use Cauchy's formula to obtain~\eqref{eq:transfer}.
\end{proof}

\begin{remark}
Suppose the parameters have height \(H\ge1\), with \(H\le U\le(2H)^{C_D}\), and that the limit satisfies \(|\HH(s)|\ll_\eta H^\eta\) locally uniformly in \(\sigma>0\). Then~\eqref{eq:height} is equivalent to requiring, for every fixed \(B\ge1\) and \(\eps>0\), an error \(O_{B,\eps}(X^{-1/2+\eps})\) whenever \(H\le X^B\).
One implication follows on decreasing \(\eps\). We may assume \(0<\eps<1\). For the converse, in the range \(H>X^{1/\eps}\) the bound \(O(M_X^{\eps/2})\) from~\eqref{eq:trivial} and the assumed bound on the limit already suffice.
\end{remark}

\begin{corollary}\label{cor:autotransfer}
Assume \LGR{} for every fixed norm twist of \(\pi\), and put \(d_\pi=r[K:\Q]\). For \(P\in\Z[T]\) of degree \(1\le e\le D\), the local product \(\HH_\pi(P;s)\) continues holomorphically to \(\sigma>-1/(2ed_\pi)\). For every \(X\ge2\) and arbitrary \(H=H(P)\), locally uniformly in this region,
\begin{equation}\label{eq:autotransfer}
 A_X^\pi(P;s)-\HH_\pi(P;s)
 \ll_{\pi,D,\eps}X^{-1/2}(XH)^\eps
                 \bigl(HX^e\bigr)^{d_\pi\max(0,-\sigma)} .
\end{equation}
The Taylor coefficients at zero of any fixed order differ by \(O_{\pi,D,j,\eps}(X^{-1/2}(XH)^\eps)\).
\end{corollary}
\begin{proof}
The coefficient bounds following~\eqref{eq:point} give, throughout the plane,
\[
 |c_{\pi,s}(p)|\ll_{\pi,\eta}p^{d_\pi\max(0,-\sigma)+\eta}.
\]
For \(m\ne0\) take the product over \(p\mid m\) in \(W_{\pi,s}(m)\), using the divisor bound. Since \(|P(n)|\le (D+1)HX^e\) for \(1\le n\le X\), this gives~\eqref{eq:trivial} for \(F_X(s)=A_X^\pi(P;s)\) with \(d=ed_\pi\le Dd_\pi\) and \(U=((D+1)H)^{d_\pi}\). On compact subsets of \(\sigma>0\) the product~\eqref{eq:automean} is \(O_{\pi,D,\eta}(H^\eta)\) for each \(\eta>0\). Indeed the primes dividing the content contribute at most \(C_{\pi,\mathcal K}^{\omega(\operatorname{cont} P)}\) on such a compact set, and at the remaining primes \(\rho_P(p)\le D\). For \(H\le X^B\) the polynomial lies in \(\mathcal P_X(B+D+1)\) for large \(X\). Thus Theorem~\ref{th:criterion}(iv) and the preceding remark give~\eqref{eq:height}. Apply Theorem~\ref{thm:boundary}, decreasing its \(\eps\) to absorb the fixed powers of \(XH\) in \(M_X\). For bounded \(X\) the interior estimate follows directly from the bounds on the two means, so the argument also covers these lengths.
\end{proof}

On \(\sigma=0\) we use \(\HH_\pi(P;s)\) only in the sense of analytic continuation. For constant \(P\) the product is finite and the two means coincide identically. Even when the finite means converge there, their errors need not be square summable, as Proposition~\ref{prop:gauss} shows.

\subsection{The optimal exponent in the uniform estimate}\label{sec:sharp}

\begin{theorem}[The optimal decay exponent]\label{th:sharp}
\resultbookmark[3]{Theorem \thetheorem. The optimal decay exponent}{lgr.sharp}%
Put \(\kappa(\sigma)=\min(1,1/2+\sigma)\). Assume \LGR{} for all norm twists of \(\pi\). For each \(A>0\), locally uniformly on \(\sigma\ge0\),
\begin{equation}\label{eq:sharpR}
 \sup_{P\in\mathcal P_X(A)}
 |A_X^\pi(P;s)-\HH_\pi(P;s)|\ll_{\pi,A,\eps}X^{-\kappa(\sigma)+\eps},
\end{equation}
where \(\HH_\pi(P;s)\) on the axis is given by continuation.
For each fixed \(s\) with \(\sigma>0\), put
\[
 R_s(x)=\sum_{n\le x}\Phi_s(n)-\frac{x}{\zeta(1+s)} .
\]
Then unconditionally, for \(Y\) sufficiently large,
\begin{equation}\label{eq:omega}
 \sum_{X\le Y}\frac{X^{\kappa(\sigma)}}{X}
       \left|\frac{R_s(X)}{X}\right|\gg_s\log Y .
\end{equation}
In particular \(\limsup_{X\to\infty}X^{\kappa(\sigma)-1}|R_s(X)|>0\).
For real \(0<s<1/2\), the signed quantity \(X^{\kappa(s)-1}R_s(X)\) has positive limsup and negative liminf.
\end{theorem}

\begin{proof}
Constant polynomials give equality of the two means. For a nonconstant polynomial put
\(a_n(s)=W_{\pi,s}(P(n+X))-W_{\pi,s}(P(n))\).
On any interval \(I\subset[1,X]\) of \(L\) consecutive integers we have
\[
 \sum_{n\in I} a_n(it)\ll\sqrt L\,X^{o(1)}
\]
uniformly for bounded \(t\). Indeed, translate each polynomial to the interval \([1,L]\). Their coefficient heights are \(X^{O_A(1)}\). Their local means coincide by translation, including on the axis by continuation. Apply Corollary~\ref{cor:autotransfer} at length \(L\), using~\eqref{eq:localshift} when \(L=1\).

Omit the at most \(2D\) integers in \([1,X]\) at which \(P(n)P(n+X)=0\), at cost \(X^{o(1)}\), taking \(D\) to bound all the degrees. Adjoin \(0,X+1\) to these points. Between consecutive endpoints \(a,b\) write the indicator of the interior integers as
\[
 \sum_{N=1,2,4,\ldots}(w_N-w_{2N}),\qquad
 w_N(x)=\phi((x-a)/N)\phi((b-x)/N),
\]
where \(\phi\) is smooth, zero on \((-\infty,1/2]\) and one on \([1,\infty)\).
Each difference \(w\) is supported in at most two intervals of length \(O(N)\) inside \((a,b)\), with \(\|w^{(j)}\|_\infty\ll_j N^{-j}\). Only \(N\le X\) occur.

Put \(S_w(s)=\sum_{n=1}^X w(n)a_n(s)\). We claim that
\[
 S_w(s)\ll N^{1/2-\sigma}X^{o(1)}
 \qquad(\sigma\ge0,\ \text{locally uniformly}).
\]

On the axis the claim follows by partial summation. For the other bound expand both products over squarefree \(d\) with coefficients \(\mu(d)c_{\pi,s}(d)\). By~\eqref{eq:localshift}, for \(d\le X^{O_A(1)}\) their moduli are at most \(d^{-\sigma}X^{o(1)}\). The terms with \(d\ge N\) thus cost \(O(N^{1-\sigma}X^{o(1)})\) by the divisor bound. The support excludes integral zeros, so that the expansion is finite.
For \(d<N\), Poisson summation, using \(\|w^{(j)}\|_1\ll_j N^{1-j}\), gives for every \(B'>0\)
\[
 \sum_{n\equiv v\bmod d}w(n)=\frac1d\int_{\mathbb R}w(x)\,dx+O_{B'}((d/N)^{B'}).
\]

The integrals cancel because translation permutes the roots modulo \(d\). There are at most \(d\) classes, even when the polynomial has content. Taking \(B'>R\) gives
\(N^\sigma|S_w(s)|\ll_R N^2 X^{o(1)}\) on \(0\le\sigma\le R\).
Apply the observation in the proof of Theorem~\ref{thm:boundary} to \(N^{s-1/2}S_w(s)\) with \(M=X\). Indeed \(N^{\sigma-1/2}|S_w(s)|\ll_R N^{3/2}X^{o(1)}\ll_R X^2\), with exponent independent of \(R\). This proves the claim.

Restoring the omitted terms at cost \(X^{o(1)}\) by~\eqref{eq:localshift} and summing over the dyadic lengths bounds \(B_X^\pi(P;s)\) by \(X^{\max(0,1/2-\sigma)+o(1)}\). Divide by \(2X\) and telescope~\eqref{eq:bisect}. At each length \(Y\ge X\) the height is at most \(Y^{O_A(1)}\). The limits on the axis follow from~\eqref{eq:autotransfer}, and the tails are geometric since \(\kappa(\sigma)\ge1/2\). This proves~\eqref{eq:sharpR}.

\smallskip\noindent\emph{The lower bound.}\quad
Write \(C_s=1/\zeta(1+s)\). For \(\sigma\ge1/2\), averaging the divisor expansion of \(\Phi_s(2m)\) gives
\[
 \lim_{Y\to\infty}\frac1Y\sum_{m\le Y}\bigl(R_s(2m)-R_s(2m-1)\bigr)
 = C_s\left(\frac{1-2^{-s}}{1-2^{-1-s}}-1\right)\ne0 .
\]
Indeed the factor at \(2\) is constant and the odd divisors give an absolutely convergent mean. Hence \(\sum_{n\le Y}|R_s(n)|\gg_s Y\), which gives~\eqref{eq:omega} by partial summation.

Let \(0<\sigma<1/2\). For \(\re z>1\) we have
\begin{equation}\label{eq:mellin}
 M_s(z):=\int_1^\infty R_s(x)x^{-z-1}\,dx
 =\frac{\zeta(z)}{z\zeta(z+s)}-\frac{C_s}{z-1}.
\end{equation}
Choose a zero \(\rho\) of \(\zeta\) with \(1/2\le\re\rho<1/2+\sigma/2\) such that \(z_0=\rho-s\) is nonreal and \(\zeta(z_0)\ne0\).
Indeed, the Riemann--von Mangoldt formula gives \(\gg T\log T\) zeros at heights in \([T,2T]\), each of multiplicity \(O(\log T)\). By Ingham's density estimate only \(o_\sigma(T)\) zeros at heights in \([T/2,3T]\) have real part greater than \(1/2+\sigma/4\)~\cite[Theorems~9.4 and~9.19(B)]{Titchmarsh}. By reflection there are \(\gg T\) distinct candidates for \(\rho\), and only \(o_s(T)\) of their translates can be zeros.

Put \(\eta(z)=(1-2^{1-z})\zeta(z)\). The alternating sum
\[
 U_s(x)=\sum_{n\le x}(-1)^{n-1}n^{-s}R_s(x/n)
 =\lfloor x\rfloor-2^{1-s}\lfloor x/2\rfloor
      -C_s x\sum_{n\le x}(-1)^{n-1}n^{-1-s}
\]
is bounded. Indeed the divisor identity \(\sum_{d\mid m}d^{-s}\Phi_s(m/d)=1\) gives the two integer parts, and the last sum is \(\eta(1+s)+O_s(x^{-1-\sigma})\) by partial summation. The linear terms cancel since \(C_s\eta(1+s)=1-2^{-s}\). The Mellin transform of \(U_s\) is therefore holomorphic in \(\re z>0\) and equals \(\eta(z+s)M_s(z)\) by continuation. Its value at \(z_0\) is
\((1-2^{1-\rho})\zeta(z_0)/z_0\ne0\).
On the other hand \(\eta(\rho)=0\), so that \(A_\rho(v):=\sum_{n\le v}(-1)^{n-1}n^{-\rho}\ll_\rho v^{-\re\rho}\) for \(v\ge1\). Thus, for large \(Y\),
\[
 1\ll_s\left|\int_1^Y U_s(x)x^{-z_0-1}\,dx\right|
 =\left|\int_1^Y R_s(u)u^{-z_0-1}
     A_\rho(Y/u)\,du\right|
 \ll_s Y^{-\re\rho}\int_1^Y |R_s(u)|u^{\sigma-1}\,du .
\]
The last integral is at least a constant times \(\sqrt Y\). Integrating this lower bound against \(Y^{-3/2}\,dY\) up to \(Z\) and interchanging the integrations gives
\(\log Z\ll_s\int_1^Z |R_s(u)|u^{\sigma-3/2}\,du\).
Since \(R_s(u)=R_s(\lfloor u\rfloor)+O_s(1)\) and \(\sigma<1/2\), this is~\eqref{eq:omega}.

\smallskip\noindent\emph{Both signs.}\quad For real \(0<s<1/2\), put \(\alpha=1/2-s\) and write \(z_0=a+ib\). Then \(a\ge\alpha\) and \(M_s\) has a pole at \(z_0\). It has no pole on the positive real axis, the singularity at \(1\) being removable. If one of the two sign assertions failed, then for every \(\eta>0\) and one fixed choice of sign, \(\eta x^\alpha\pm R_s(x)\) would be eventually nonnegative.
Its Mellin integral over \([1,\infty)\) converges for \(\re z>\alpha\) by Landau's theorem, since the continuation is regular at every real \(z>\alpha\). Indeed, after discarding the initial interval, the Taylor series about a real point just to the right of the abscissa of convergence has nonnegative terms to the left, so by monotone convergence it cannot extend past that abscissa.
For the nonnegative tail the modulus at \(z_0+t\) is at most its value at \(a+t\). Since \(b\ne0\), this gives
\[
 |M_s(z_0+t)|\le\frac{\eta}{a+t-\alpha}+O_\eta(1)
      \le\frac{\eta}{t}+O_\eta(1).
\]
As \(\eta\) is arbitrary, this contradicts the pole. The passage to integral \(X\) costs \(O_s(1)\) in \(R_s\).

\end{proof}

The exponent is optimal for the class as a whole. In \(\sigma>0\) this follows already from~\eqref{eq:omega} with \(P=T\). At any \(s=it\), take the twist \((\pi_i)_{-t}\) in~\eqref{eq:twist}. An improvement by any fixed positive power would contradict Proposition~\ref{prop:gauss}, since its two progressions have the same continued mean. Individual cases can behave differently. For example, \(\Phi_0(n)=\one_{n=1}\) on the positive integers, so at \(P=T\) the error for the trivial character of \(\Q\) is exactly \(1/X\).

\subsection{Why square summability?}\label{sec:power}

We first compute a second moment on the finite quotients. The exponent of summability it suggests can be tested on \(\Z\) with the single polynomial \(T\).

Take \(\pi=\one_\Q\), \(s=w-1/2>0\) real, and \(q\ge1\). Write \(\langle\,\cdot\,\rangle_q\) for the average over \(h\bmod q\). Put
\[
 M_{q,s}=\prod_{p\mid q}(1-p^{-1-s}),\qquad
 D_q(X,h)=(A_Xu_q)(T+h)-M_{q,s}.
\]
Here \(X\) need not be a period. Denote the fractional part of \(y\) by \(\{y\}\).

\begin{proposition}\label{prop:finitevariance}
For all \(q,X\ge1\),
\begin{equation}\label{eq:finitevariance}
 \big\langle |D_q(X,h)|^2\big\rangle_q
 =\frac1{X^2}\sum_{d\mid q}\frac{c_{q,s}(d)}{d^{2s}}
               \{X/d\}\bigl(1-\{X/d\}\bigr),
 \quad
 c_{q,s}(d)=\mu^2(d)\prod_{\substack{p\mid q\\p\nmid d}}\!(1-2p^{-1-s}).
\end{equation}
Put \(\mathcal V_s(X)=\sup_{q\ge1}\langle |D_q(X,h)|^2\rangle_q^{1/2}\).
For \(\nu>0\) we have, unconditionally,
\begin{equation}\label{eq:finiterange}
       \bigl(\mathcal V_s(X)\bigr)_{X\ge1}\in\ell^\nu
       \quad\Longleftrightarrow\quad \nu\min(1,w)>1.
\end{equation}
\end{proposition}

\begin{proof}
The mean of \(u_q(h+i)\) is \(M_{q,s}\) for every \(i\). For two shifts the Chinese remainder theorem gives
\begin{align*}
 \langle u_q(h+i)u_q(h+j)\rangle_q
 &=\prod_{p\mid q}\bigl(1-2p^{-1-s}+\one_{p\mid i-j}p^{-1-2s}\bigr)\\
 &=\sum_{\substack{d\mid q\\d\mid i-j}}\frac{c_{q,s}(d)}{d^{1+2s}} .
\end{align*}
Also \(M_{q,s}^2=\sum_{d\mid q}c_{q,s}(d)d^{-2-2s}\).
Writing \(X=ad+b\), \(0\le b<d\), the number of pairs \(1\le i,j\le X\) with \(i\equiv j\bmod d\) is
\[
 (d-b)a^2+b(a+1)^2=X^2/d+d\{X/d\}(1-\{X/d\}).
\] Subtraction gives~\eqref{eq:finitevariance}.
Since \(0\le c_{q,s}(d)\le1\), the right side is at most
\[
 \frac1{X^2}\sum_{d\le X}d^{-2s}+\frac1X\sum_{d>X}d^{-1-2s}
 \ll_s X^{-2\min(1,w)}\bigl(1+\one_{w=1}\log X\bigr).
\]
This proves sufficiency in~\eqref{eq:finiterange}.

If \(1/2<w<1\), take \(q=(3X)!\) and keep only the squarefree \(d\) in \((2X,3X]\). For these \(d\) the fractional part lies in \([1/3,1/2]\) and
\[
 c_{q,s}(d)\ge\prod_p(1-2p^{-1-s})>0.
\]
There are \(X/\zeta(2)+O(\sqrt X)\) such \(d\), by summing \(\mu^2(d)=\sum_{j^2\mid d}\mu(j)\). Thus \(\mathcal V_s(X)\gg_s X^{-1/2-s}=X^{-w}\). If \(w\ge1\), the term \(d=2\) for \(q=2\) gives \(\mathcal V_s(X)\ge 2^{-1-s}/X\) for odd \(X\). This proves necessity.
\end{proof}

Proposition~\ref{prop:translate-average} gives an unconditional mean-square bound
over translations at the zero ideal, with the local means held fixed.
Neither average gives square summability for every prescribed sequence
of translates. Requiring summability for all families leads to the same
threshold as in~\eqref{eq:finiterange}, with one direction conditional.

\begin{corollary}\label{th:criticalpower}
Let \(w>1/2\) be real and set \(\kappa=\min(1,w)\). If \(\nu\kappa>1\), then \LGR{} implies
\begin{equation}\label{eq:power}
 \sum_{X\ge1}\left|(A_Xu_0)(P_X)-\prod_p(A_pu_p)(P_X)\right|^\nu<\infty
\end{equation}
for every \(K,\pi\) and every family \((P_X)\) of polynomial growth.
If \(0<\nu\kappa\le1\), the series diverges unconditionally for the trivial character of \(\Q\) and \(P_X=T\). At \(\nu=1/\kappa\) its partial sums are \(\gg_w\log Y\) up to \(X=Y\).
\end{corollary}
\begin{proof}
Put \(s=w-1/2\). For convergence choose \(\eps>0\) with \(\nu(\kappa-\eps)>1\) and apply~\eqref{eq:sharpR}.
In the example the error is \(R_s(X)/X\). At \(\nu=1/\kappa\), H\"older's inequality with weight \(1/X\) gives, by~\eqref{eq:omega},
\[
 \sum_{X\le Y}|R_s(X)/X|^\nu
 =\sum_{X\le Y}\frac{|X^{\kappa-1}R_s(X)|^\nu}{X}\gg_s\log Y .
\]
For \(0<a<\nu\) use \(\ell^a\subset\ell^\nu\).
\end{proof}

Intersecting the ranges in Proposition~\ref{prop:finitevariance} and Corollary~\ref{th:criticalpower} over all \(w\) gives the same interval in each case,
\[
             \bigcap_{w>1/2}\bigl(1/\min(1,w),\infty\bigr)=[2,\infty).
\]
This explains the exponent in~\eqref{eq:defmean}. Corollary~\ref{cor:domain} also shows that requiring all the exponents \(\nu>2\) already recovers \(2\) when all twists are available. The restriction \(w>1/2\) remains essential by Proposition~\ref{prop:gauss}.

\section{Dirichlet \texorpdfstring{\(L\)}{L}-functions and Dedekind zeta functions}\label{sec:applications}
\subsection{Square summability on one progression}\label{sec:grh}

The equivalences in this subsection are unconditional.
In the criterion of~\cite[Theorem~4.1]{ZZW}, we can replace a locally uniform bound
by square summability in \(X\) at each point of any prescribed sequence \(s_j\downarrow0\) of positive reals.
Here \(q\) denotes a progression modulus, independent of the averaging length \(X\). Fix \(q\ge1\), \(1\le b\le q\), \((q,b)=1\), and write \(\ell(T)=qT+b\). For a nonconstant \(G\in\Z[T]\) put
\[
 \Phi_{G,s}(m)=\prod_{p\mid m}(1-\rho_G(p)p^{-s})\quad(m\ne0),\qquad
 \HH_{G}^{(q)}(s)=\prod_{p\nmid q}(1-\rho_G(p)p^{-1-s}).
\]
Set \(\Phi_{G,s}(0)=0\). Thus \(\Phi_{T,s}=\Phi_s\) on \(\Z\). The superscript \((q)\) means omission of the factors at primes dividing \(q\). For \(\sigma>0\) the product converges absolutely. Write
\[
 R_X(G;s)=(A_X\Phi_{G,s})(\ell)-\HH_{G}^{(q)}(s).
\]
For \(G=T\) and real \(s>0\), \(\HH_{T}^{(q)}(s)\) is the right side of~\eqref{eq:zeroideal} at \(\ell\) for the trivial character of \(\Q\). We test the summability in~\eqref{eq:defmean} only on the constant family \(P_X=\ell\). Allowing \(G\) to vary will let us prescribe the number field in the denominator of a Dirichlet series.

\begin{theorem}[A single-progression criterion for GRH]\label{th:fields}
\resultbookmark[3]{Theorem \thetheorem. A single-progression criterion for GRH}{lgr.fields}%
For the single progression \(\ell\) the following equivalences hold.
\begin{enumerate}
\item All Dirichlet \(L\)-functions modulo \(q\) satisfy the Riemann hypothesis if and only if
\begin{equation}\label{eq:fixedsquare}
 \sum_{X\ge2}|R_X(T;s)|^2<\infty\qquad\text{for each real }s>0 .
\end{equation}
\item All Dedekind zeta functions satisfy the Riemann hypothesis if and only if~\eqref{eq:fixedsquare} holds with \(T\) replaced by each fixed nonconstant primitive polynomial \(G\).
\end{enumerate}
In both assertions it suffices to test \(s\) on any prescribed sequence of positive real numbers decreasing to zero. Equivalently, one may require \(R_X(G;s)\ll_{\ell,G,\eps} X^{-1/2+\eps}\) locally uniformly in \(\sigma>0\), with \(G=T\) in \textup{(i)}. In fact, under the respective hypotheses,
\begin{equation}\label{eq:progressgain}
 |R_X(G;s)|\ll_{q,D,\eps}
 X^{-(1+\min(\sigma,1))/2}\bigl(XH(G)(2+|t|)\bigr)^\eps
 \qquad(\sigma>0).
\end{equation}
Here \(G=T\) in \textup{(i)}, and in \textup{(ii)} the bound is uniform over primitive \(G\) with \(1\le\deg G\le D\). For imprimitive characters we refer to zeros in the open critical strip.
\end{theorem}

In proving the converse we shall need estimates in which the field varies. We spell out the dependence on the discriminant.
\begin{lemma}\label{lem:vertical}
Fix \(1/2\le\beta<1\). Let \(L\) be the primitive \(L\)-function of a finite-order Hecke character over a field \(K\) of degree at most \(D\), with finite conductor dividing \(q\mathcal O_K\), possibly with Euler factors above \(q\) omitted. If \(L\) has no zeros in \(\re w>\beta\), then, uniformly for \(\re w\ge\beta+\delta\),
\[
 |L_0(w)|+|L_0(w)^{-1}|\ll_{D,q,\beta,\delta,\eta}
 (|d_K|(2+|\im w|))^\eta\qquad(\delta,\eta>0),
\]
where \(d_K\) is the discriminant of the field. If there is a pole at \(1\), put \(L_0(w)=(w-1)L(w)/(w+1)\). Otherwise put \(L_0=L\).
\end{lemma}
\begin{proof}
We may take \(0<\delta<1/4\). Write \(t=\im w\) and put \(Q=|d_K|(2+|t|)\). The conductor parameter of the primitive function is at most \(|d_K|q^D\), and there are boundedly many gamma factors. By the functional equation, Stirling's formula and the Phragm\'en--Lindel\"of principle, \(L_0\) is bounded in the disc of centre \(2+it\) and radius \(2-\beta-\delta/4\) by \(O(Q^{C_D})\). See~\cite{Davenport,Neukirch,IK}. The omitted factors and their reciprocals are uniformly bounded there.
Choose the branch of \(\log L_0\) determined on the right by the Euler product and the rational factor. The Borel--Carath\'eodory theorem gives \(\log L_0\ll_\delta\log Q\) in the concentric disc of radius \(2-\beta-\delta/2\). In the disc of radius \(1/2\) the logarithm is uniformly bounded. The three-circles theorem therefore gives, in the disc of radius \(2-\beta-\delta\), the bound \(O_\delta((\log Q)^\theta)\) with \(\theta<1\). Exponentiation proves the assertion, the region to the right of the centres being immediate from the Euler product.
\end{proof}

\begin{lemma}\label{lem:perron}
Let \(D(w)=\sum_{m\ge1}c_m m^{-w}\), \(1/2\le\beta<1\) and \(U\ge1\). Suppose \(D(w)-C/(w-1)\) extends holomorphically to \(\re w>\beta\). If for every \(\eta>0\), \(0<\delta<(1-\beta)/2\), \(m\ge1\) and \(\re w\ge\beta+\delta,\ |w-1|\ge\delta\) we have
\[
 |c_m|\ll_\eta m^{1/2}(Um)^\eta,\quad |C|\ll_\eta U^\eta,\quad
 |D(w)|\ll_{\delta,\eta}(U(2+|\im w|))^\eta,
\]
then \(\sum_{m\le x}c_m=Cx+O_\eps(x^\beta(Ux)^\eps)\) for \(x\ge2\).
\end{lemma}
\begin{proof}
Let \(y=\lfloor x\rfloor+1/2,\ T=y^3\), and take \(0<\eta<1/4\).
On the line \(\re w=2\) the error in truncated Perron inversion~\cite[\S3.12]{Titchmarsh} is
\[
 \ll\frac{y^2}{T}\sum_{m\ge1}\frac{|c_m|}{m^2|\log(y/m)|}
 \ll_\eta U^\eta ,
\]
since \(|\log(y/m)|\gg y^{-1}\). Move the line to \(\beta+\delta\), picking up \(Cy\).
The horizontal sides and the new vertical segment contribute in all
\[
 \ll_{\delta,\eta}(UT)^\eta\bigl(y^2/T+y^{\beta+\delta}\log(2T)\bigr).
\]
Take \(\delta,\eta\) small in terms of \(\eps\) and use \(C(y-x)=O_\eta(U^\eta)\).
\end{proof}

\begin{proof}[Proof of Theorem~\ref{th:fields}]
\emph{The Dirichlet series.}\quad Write \(\ve(q)=|(\Z/q\Z)^\times|\). For a character \(\chi\) modulo \(q\) put \(Z_G(z,\chi)=\prod_p(1-\rho_G(p)\chi(p)p^{-z})\). For \(\re w>1,\ \sigma\ge0\), absolute convergence and orthogonality of characters give
\begin{equation}\label{eq:dirichlet}
 D_b(w,s):=\sum_{\substack{m\ge1\\m\equiv b\bmod q}}\frac{\Phi_{G,s}(m)}{m^w}
 =\frac1{\ve(q)}\sum_{\chi\bmod q}\overline{\chi(b)}L(w,\chi)Z_G(w+s,\chi).
\end{equation}
Let \(K_\nu\) run through the field factors of \(\mathcal A_G\). Put \(\chi_\nu(\mathfrak a)=\chi(\mathrm N\mathfrak a)\) for ideals \(\mathfrak a\) prime to \(q\). As in~\eqref{eq:root} we obtain
\begin{equation}\label{eq:twisted}
 Z_G(z,\chi)=E_G(z,\chi)\prod_\nu L^{(q)}_{K_\nu}(z,\chi_\nu)^{-1}.
\end{equation}
Here \((q)\) omits the factors at all prime ideals above \(q\). In the next bounds we also allow \(G\) to have content bounded by a fixed constant, on which the implied constants may depend. If \(H=H(G),\ \deg G\le D\), then
\begin{equation}\label{eq:uniformE}
 |d_{K_\nu}|\ll (2H)^{O_D(1)},\qquad
 E_G(z,\chi)\ll_{\delta,\eta} H^\eta\quad(\re z\ge1/2+\delta).
\end{equation}
To see the first bound, note that by Gauss's lemma and the root bound, every primitive irreducible factor of \(G\) has height at most \((2H)^{O_D(1)}\). Multiplication of a root by the leading coefficient of its factor gives an integral generator. The field discriminant divides the discriminant of the resulting power basis.

For the second bound exclude the primes dividing the content of \(G\), the leading coefficient of \(G^\flat\) or its discriminant. At every remaining \(p\nmid q\) the algebra \(\Z_p[T]/(G^\flat)\) is finite \'etale, hence the product of the local integer rings. Its degree-one residue fields are counted by \(\rho_G(p)\). The terms in \(\chi(p)p^{-z}\) therefore cancel, leaving \(1+O_D(p^{-1-2\delta})\). At \(p\mid q\) the local factor is \(1\).
The exceptional primes have product at most \((2H)^{O_D(1)}\). Each corresponding factor is bounded since the content is bounded, so their product is \(O_{\delta,\eta}(H^\eta)\). Any zero of \(E_G\) in this region comes from a factor \(1-\rho_G(p)\chi(p)p^{-z}\).

\smallskip\noindent\emph{Necessity.}\quad
Fix \(G\) and suppose that the square sum is finite for \(s=s_j>0\), with \(s_j\downarrow0\). For any such \(s\) set \(Q_n=qn+b\), \(C=\HH_G^{(q)}(s)\). Partial summation gives, initially in \(\re w>1\),
\[
 D_b(w,s)-C\sum_{n\ge0}Q_n^{-w}
 =(\Phi_{G,s}(b)-C)b^{-w}
   +\sum_{n\ge1} n R_n(G;s)(Q_n^{-w}-Q_{n+1}^{-w}).
\]
On each compact set \(\mathcal K\subset\{\re w>1/2\}\) the summands on the right are \(O_{q,\mathcal K}(|R_n(G;s)|n^{-\re w})\). Thus the series converges normally in \(\re w>1/2\), by Cauchy--Schwarz or by the alternative bound \(R_n(G;s)\ll_\eps n^{-1/2+\eps}\). The progression series on the left is a linear combination of Dirichlet \(L\)-functions by orthogonality. Hence \(D_b(w,s)\) has at most a simple pole at \(1\) in this half-plane.

Suppose one of the \(Z_G(z,\chi)\) has a pole at \(z_0\) with \(\re z_0>1/2\). Let \(m\) be the largest pole order at \(z_0\) among the characters modulo \(q\) and let \(a_\chi\) be the coefficient of \((z-z_0)^{-m}\) in \(Z_G(z,\chi)\). For all large \(j\), \(D_b(z-s_j,s_j)\) is regular at \(z_0\). Comparing principal parts in~\eqref{eq:dirichlet} gives
\[
 \sum_{\chi\bmod q}a_\chi\overline{\chi(b)}L(z_0-s_j,\chi)=0 .
\]
The meromorphic function \(\sum_\chi a_\chi\overline{\chi(b)}L(w,\chi)\) therefore vanishes identically, by the identity theorem applied after multiplication by \(w-1\). Uniqueness of Dirichlet series and orthogonality force all \(a_\chi=0\), since \((b,q)=1\). This contradiction proves holomorphy of every \(Z_G(z,\chi)\) in \(\re z>1/2\).

For \(G=T\), \(Z_T(z,\chi)=1/L(z,\chi)\). The functional equations for the inducing primitive characters now give the necessity in (i).
In (ii) we must rule out a second kind of cancellation, this time by a local factor. Given a number field \(K=\Q(\alpha)\) of degree \(e\), choose the generator \(\alpha\) integral and nonzero, with monic minimal polynomial \(h\), and put
\begin{equation}\label{eq:model}
 M=\prod_{p\le e^2}p,\qquad G(T)=(MT)^e h(1/(MT)).
\end{equation}
The constant term of \(G\) is \(1\), and \((M\alpha)^{-1}\) generates \(K\). Thus \(G\) is primitive and \(\mathcal A_G\simeq K\).
The point of the dilation by \(M\) is that \(\rho_G(p)<\sqrt p\) for every prime. Indeed, \(\rho_G(p)=0\) for \(p\mid M\), and \(\rho_G(p)\le e<\sqrt p\) otherwise.
For the principal character the numerator in~\eqref{eq:twisted} is therefore zero-free in \(\re z>1/2\), as are the omitted local factors. A zero of \(\zeta_K\) there would give a pole, which we have just excluded. The functional equation completes this direction of the proof.

\smallskip\noindent\emph{Sufficiency.}\quad Assume first the Riemann hypotheses in (ii). To \(K=K_\nu\) or \(\Q\) adjoin the \(q\)th roots of unity. This gives an abelian extension \(L/K\). By abelian Artin factorization and reciprocity~\cite{Neukirch},
\[
 \zeta_L^{(q)}(w)=\prod_{\xi\in\widehat{\operatorname{Gal}(L/K)}}L_K^{(q)}(w,\xi).
\]
By Hecke's theorem the factors for nontrivial characters are entire. The factor for the trivial character and the left-hand side both have a simple pole at \(1\). Hence every factor on the right is zero-free in \(\re w>1/2\). Frobenius acts on the roots of unity by raising them to the power given by the norm. Hence \(\chi\circ\mathrm N\) corresponds to the restriction of \(\chi\) to \(\operatorname{Gal}(L/K)\subset(\Z/q\Z)^\times\). Its finite conductor divides \(q\mathcal O_K\), since it is trivial on principal ideals generated by totally positive elements congruent to \(1\) modulo \(q\mathcal O_K\). In (i) we need only the Dirichlet \(L\)-functions modulo \(q\).

For \(\sigma\ge0\) write \(\HH_G^{(q)}(s)=Z_G(1+s,\chi_0)\), using continuation on the axis, where \(\chi_0\) is the principal character. By~\eqref{eq:twisted},~\eqref{eq:uniformE} and Lemma~\ref{lem:vertical}, for \(\re w\ge1/2+\delta\),
\[
 |Z_G(w+s,\chi)|\ll_{\delta,\eta,q,D}
       \bigl(H(2+|t|)(2+|\im w|)\bigr)^\eta .
\]
A pole of a denominator at \(1\) gives a zero of its reciprocal. Hence \(D_b(w,s)\) is holomorphic in \(\re w>1/2\) apart from a possible simple pole at \(1\), with residue \(\HH_G^{(q)}(s)/q\) by~\eqref{eq:dirichlet}. Since \(|\Phi_{G,s}(m)|\le(1+D)^{\omega(m)}\), Lemma~\ref{lem:perron} with \(U=H(2+|t|)\), \(\beta=1/2\), up to \(qX+b\) and with the term \(m=b\) removed, gives
\[
 |R_X(G;s)|\ll_{q,D,\eta} X^{-1/2}\bigl(XH(2+|t|)\bigr)^\eta\qquad(\sigma\ge0).
\]
For \(\sigma\ge1\), expand over squarefree divisors \(d\) prime to \(q\). Each specifies one class of \(n\bmod d\) in \(d\mid qn+b\). With \(Y=qX+b\) we get
\[
 |R_X(G;s)|\le X^{-1}\sum_{d\le Y}\frac{D^{\omega(d)}}{d}
                +\sum_{d>Y}\frac{D^{\omega(d)}}{d^2}
 \ll_{q,D,\eta} X^{-1+\eta}.
\]
The three-lines theorem on \(0\le\sigma\le1\), applied to
\(X^{(1+s)/2}R_X(G;s)/(2+s)^\eta\), now gives~\eqref{eq:progressgain}. The Perron bound makes this function bounded on the strip for each \(X,G\). On any compact subset of \(\sigma>0\), taking \(\eps\) sufficiently small gives square summability even for \(H(G)\le X^B\) with any fixed \(B>0\), since one may take \(2(1+B)\eps<\min(1,\inf\sigma)\) on the compact set.
\end{proof}

For \(G=T\) and \(b=1\), the condition in Theorem~\ref{th:fields}\textup{(i)} is precisely the fixed-polynomial test at the zero ideal for the trivial character of \(\Q\) along \(qT+1\). Thus the collection of these fixed tests, one for each \(q\), is equivalent to the Riemann hypothesis for all Dirichlet \(L\)-functions. No uniformity in \(q\) is needed. In particular, when \(q=1\), replacing \(T+1\) by \(T\) changes the mean by \(O(1/X)\) for real \(s>0\). Thus even for \(P=T\) the square summability in~\eqref{eq:power} for \(\pi=\one_\Q\) and every \(w>1/2\) is equivalent to the Riemann hypothesis for \(\zeta\).

\subsection{Zero-free regions and sums of root counts}

\begin{corollary}\label{thm:two}
Assume \LGR{} for the norm characters of \(\Q\). For a field \(K\) of degree \(e\), \(\zeta_K(w)\) has no zeros in \(\re w>1-1/(2e)\). For a fixed nonconstant polynomial \(P\), put \(m=\deg P^\flat\). Locally uniformly in \(\sigma>-1/(2m)\),
\begin{equation}\label{eq:two}
 \lim_{X\to\infty}\frac1X\sum_{n=1}^X\Phi_s(P(n))
 =\HH_P(s)=\lim_{X\to\infty}\frac1X\sum_{n=1}^X \Phi_{P,s}(n).
\end{equation}
\end{corollary}
\begin{proof}
Let \(c\) be the content of \(P\). Replacing \(P\) by \(cP^\flat\) preserves all prime divisibility conditions and zeros. The first equality follows from Corollary~\ref{cor:autotransfer} with \(d_\pi=1\). Taking \(G\) as in~\eqref{eq:model}, we obtain a holomorphic continuation of \(\HH_G(w-1)=E_G(w)/\zeta_K(w)\) to \(\re w>1-1/(2e)\), with zero-free numerator. This gives the zero-free region.
Put \(\beta=1-1/(2m)\). The first limit gives a holomorphic continuation of \(Z_P(w)=\HH_P(w-1)\) to \(\re w>\beta\). The summands of the second mean have Dirichlet series \(\zeta(w)Z_P(w+s)\), initially in \(\re w>\max(1,1-\sigma)\). Since \(\sigma>-1/2\) the coefficients satisfy \(|\Phi_{P,s}(n)|\ll_{P,\eta}n^{1/2+\eta}\). On a given compact set choose \(\max(1/2,\beta-\inf\sigma)<\beta'<1\). For \(\re w\ge\beta'\), \(\re(w+s)\) stays a positive distance to the right of \(\beta\). Each field factor has degree at most \(m\), so the first assertion gives the required zero-free region for its zeta function. The case \(e=1\) of the first assertion gives the Riemann hypothesis for \(\zeta\). Thus Lemmas~\ref{lem:vertical} and~\ref{lem:perron} give \(\HH_P(s)+O_{P,\eps}(X^{\beta'-1+\eps})\) for the second mean.
\end{proof}

The same argument bounds partial sums of the coefficients of \(Z_G\), uniformly in \(G\), when prescribed Euler factors are omitted.

\begin{corollary}\label{cor:uniform}
Let \(G\in\Z[T]\) have degree between \(1\) and \(D\), and put \(H=H(G)\).
Let \(a\ge1\) be an integer such that the part of the content of \(G\) prime to \(a\) is at most \(C\).
If the Dedekind zeta functions of the field factors of \(\mathcal A_G\) are zero-free in
\(\re w>1-\delta\), where \(0<\delta\le1/2\), then
\begin{equation}\label{eq:mobroot}
 \sum_{\substack{d\le Y\\(d,a)=1}}\mu(d)\rho_G(d)
 \ll_{D,C,\delta,\eps}Y^{1-\delta}(aYH)^\eps .
\end{equation}
\end{corollary}
\begin{proof}
Remove from \(G\) the part of its content supported on primes dividing \(a\).
The Dirichlet series is \(Z_G(w)\) for the resulting polynomial, with the factors at \(p\mid a\) omitted.
In the factorization~\eqref{eq:root} we may keep \(\zeta_{\mathcal A_G}\) intact by taking the local factor of the numerator at each such \(p\) to be \(\zeta_{\mathcal A_G,p}(w)\).
These factors together are \(O_{D,\eta}(a^\eta)\) in \(\re w\ge1/2\).
Now use~\eqref{eq:uniformE} and Lemmas~\ref{lem:vertical} and~\ref{lem:perron} with \(q=1,\ \beta=1-\delta,\ U=aH\).
The coefficients are bounded by \((D+C)^{\omega(d)}\).
\end{proof}

\subsection{A criterion over a fixed number field}\label{sec:onefield}

In Theorem~\ref{th:fields} we varied \(s\) to separate the characters. For a single number field \(K\) we can dispense with the characters and fix \(s=0\).
A factor \(\zeta(w)\) will then occur in the numerator of the Dirichlet series. To cancel it, we multiply the polynomial in~\eqref{eq:model} by one linear factor, enlarging \(M\) slightly.

Let \([K:\Q]=e\). Choose an algebraic integer \(\alpha\ne0,-1\) with \(K=\Q(\alpha)\), and let \(h\) be its monic minimal polynomial. Put
\begin{equation}\label{eq:padded}
 M=\prod_{p\le(e+1)^2}p,\qquad
 G_K(T)=(1+MT)(MT)^e h(1/(MT)).
\end{equation}
We have \(G_K(0)=1\). In particular \(G_K\) is primitive. Since \(\alpha\ne-1\), the two factors are coprime and \(\mathcal A_{G_K}\simeq\Q\times K\).
For \(p\mid M\) we have \(\rho_{G_K}(p)=0\), and for \(p\nmid M\) we have \(\rho_{G_K}(p)\le e+1<\sqrt p\).

Put \(f_K(n)=\prod_{p\mid n}(1-\rho_{G_K}(p))\) for \(n\ge1\), and \(S_K(X)=\sum_{n\le X}f_K(n)\).

\begin{theorem}\label{th:single}
Let \(1/2\le\beta<1\). Then \(\zeta_K\) has no zeros in \(\re w>\beta\) if and only if for every \(\eps>0\) we have
\begin{equation}\label{eq:single}
 |S_K(X)|\ll_{G_K,\beta,\eps}X^{\beta+\eps}.
\end{equation}
In particular, \(\beta=1/2\) gives a criterion for the Riemann hypothesis for \(\zeta_K\).
Put \(\Theta_K=\sup\{\re\rho:\zeta_K(\rho)=0,\ 0<\re\rho<1\}\). Unconditionally,
\begin{equation}\label{eq:singleomega}
 \limsup_{X\to\infty}\frac{\log(1+|S_K(X)|)}{\log X}=\Theta_K,\qquad
 \limsup_{X\to\infty}X^{-1/2}|S_K(X)|>0 .
\end{equation}
\end{theorem}
\begin{proof}
In \(\re w>1\) the local series for \(f_K\) is \((1-\rho_{G_K}(p)p^{-w})/(1-p^{-w})\). Hence by~\eqref{eq:root},
\begin{equation}\label{eq:singleD}
 D_K(w):=\sum_{n\ge1}\frac{f_K(n)}{n^w}
       =\zeta(w)Z_{G_K}(w)=\frac{E_{G_K}(w)}{\zeta_K(w)} .
\end{equation}
The numerator has no zeros in \(\re w>1/2\). If~\eqref{eq:single} holds, partial summation shows that \(D_K\) is holomorphic in \(\re w>\beta\). Thus \(\zeta_K\) is zero-free there.
Conversely, if \(\zeta_K\) has no zero there, use \(|f_K(n)|\le(e+2)^{\omega(n)}\) and apply Lemmas~\ref{lem:vertical} and~\ref{lem:perron} with \(C=0,\ U=1\) to obtain~\eqref{eq:single}.

In fact \(E_{G_K}\) is regular and nonzero on \(\re w\ge1/2\) except possibly at \(w=1/2\). Indeed, by Lemma~\ref{lem:fullfactor} with \(N=2\), since \(B_1=[U]\),
\[
 E_{G_K}(w)=E_2(w)\prod_{p\in\Sigma}\zeta_{\mathcal A,p}(w)
                   \prod_J\zeta_{L^J}^{\Sigma}(2w)^{-b_{2,J}},
 \qquad \mathcal A=\Q\times K.
\]
The first factor is nonzero there by \(\rho_{G_K}(p)<\sqrt p\). The omitted Euler factors are regular and nonzero, and the zeta functions at \(2w\) have no zeros for \(\re(2w)\ge1\). Their only possible pole is at \(2w=1\).

Thus each zero \(\rho\ne1/2\) of \(\zeta_K\) with \(\re\rho\ge1/2\) gives a pole of \(D_K\). If \(S_K(x)=o(x^{\re\rho})\), partial summation gives
\(D_K(w)=w\int_1^\infty S_K(x)x^{-w-1}\,dx\) by continuation to \(\re w>\re\rho\).
For any \(\eta>0\), choose \(A\) so that \(|S_K(x)|\le\eta x^{\re\rho}\) for \(x\ge A\).
At \(w=\rho+t\), \(t>0\), the integral is bounded in modulus by \(O_A(1)+\eta A^{-t}/t\).
Hence \(D_K(\rho+t)=o(1/t)\) as \(t\downarrow0\), contradicting the pole.
Such zeros exist by the zero-counting formula~\cite{HSW} and the functional equation. This gives the second assertion of~\eqref{eq:singleomega} and the lower bound \(\Theta_K\) in the first. For the upper bound use~\eqref{eq:single} with \(\beta=\Theta_K\) if \(\Theta_K<1\), and the divisor bound otherwise.
\end{proof}

For example, take \(K=\Q(i)\) and \(\alpha=i\). Then \(G_K=(1+210T)(1+210^2T^2)\).
For \(p>7\) the two factors have no common root, so \(\rho_{G_K}(p)=2+(\frac{-1}{p})\). Thus
\[
 f_K(n)=
 \begin{cases}
0,&\text{if some }p\mid n,\ p>7,\ p\equiv3\bmod4,\\
(-2)^{\#\{p\mid n:p>7,\ p\equiv1\bmod4\}},&\text{otherwise}.
 \end{cases}
\]

\clearpage
\part{Arithmetic Applications}

\section{A uniform Bateman--Horn formula}\label{sec:primevalues}

In Sections~\ref{sec:primevalues}--\ref{sec:ps} we need \LGR{} only at \(q=0\), for the norm characters \(|\cdot|_{\mathbb A_\Q}^{it}\) of \(\Q\) and all real \(w>1/2\). No uniformity in \(t\) is assumed. A single Taylor coefficient for the product \(F=\prod_i P_i\) detects simultaneous prime powers. For an earlier formulation of uniformity in the coefficients, see Martin~\cite[Hypothesis~UH]{Martin}.

\subsection{Correlations of the von Mangoldt function}\label{sec:coeff}

For \(|m|>1\) the order of \(\Phi_s(m)\) at zero is \(\omega(|m|)\), and its first nonzero coefficient is \(\prod_{p\mid m}\log p\). In particular \(\Phi'_0(m)=\Lambda(|m|)\). See Golomb~\cite{Golomb} and Hindry and Rivoal~\cite{HR}. For a related criterion in terms of interchanging \(X\to\infty\) and \(s\downarrow0\) in normalized exponential sums, see Ji~\cite[Theorem~4.2]{Ji}.

Let \(\bP=(P_1,\ldots,P_r)\) be a tuple of nonconstant polynomials with integer coefficients. We use the notation
\begin{equation}\label{eq:family}
 F=\prod_{i=1}^r P_i,\quad d=\deg F\le D,\quad H=\max_i H(P_i),\quad
 M_X=((D+1)H)^r(2X)^d .
\end{equation}
Throughout this section \(r\ge1\), and coprimality is taken in \(\Q[T]\). A prime on a sum omits the zeros of \(F\).

\begin{theorem}\label{thm:primes}
Assume \LGR{}. Suppose that the \(P_i\) are irreducible in \(\Q[T]\) and pairwise coprime. For every integer \(X\ge2\) and arbitrary height \(H\),
\begin{equation}\label{eq:main}
 \sum_{n\le X}'\prod_{i=1}^r\Lambda(|P_i(n)|)
 =\SSS(\bP)X+O_{D,\eps}\bigl(\sqrt X\,(XH)^\eps\bigr),
 \qquad \SSS(\bP)=\prod_p\frac{1-\rho_F(p)/p}{(1-1/p)^r}.
\end{equation}
The product is taken in order of increasing primes. It is positive precisely when \(\bP\) is admissible, i.e. when for every prime \(p\) one has \(\rho_F(p)<p\).
If we drop irreducibility but retain pairwise coprimality, the main term is \(X[s^r]\HH_F(s)\), with the same error. It vanishes if \(F\) has more than \(r\) distinct irreducible factors over \(\Q\).
\end{theorem}
\begin{proof}
Assume only pairwise coprimality. We first prove the unconditional estimate
\begin{equation}\label{eq:prod}
 \sum_{n\le X}'\left|[s^r]\Phi_s(F(n))-
             \prod_{i=1}^r\Lambda(|P_i(n)|)\right|
\ll_D (1+\log M_X)^{3r} .
\end{equation}
Put \(Q=\prod_{i<j}|\Res(P_i,P_j)|\), with empty product \(1\). Then \(1\le Q\le(2H)^{O_D(1)}\).
If \(\omega(|F(n)|)>r\), both terms in~\eqref{eq:prod} vanish. Otherwise, if each \(P_i(n)\) has a prime divisor not dividing \(Q\), these primes are distinct by the resultant identity. They exhaust the prime divisors of \(F(n)\), so each \(|P_i(n)|\) is a power of its own prime and the two terms agree.

Thus a nonzero difference requires \(\omega(|F(n)|)\le r\) and some \(|P_i(n)|\) supported on primes dividing \(Q\).
Put \(L=1+\log M_X\). There are \(O_D(L^{2r})\) possible values of this factor, including \(1\), since each of at most \(r\) primes can be chosen in \(O_D(L)\) ways and its exponent is \(O(L)\).
Each value occurs at most \(2\deg P_i\) times. The divisor expansion of \(\Phi_s(F(n))\) then has at most \(2^r\) terms, so the summand is \(O_D(L^r)\). This proves~\eqref{eq:prod}.

Since \(H(F)\le ((D+1)H)^r\), Corollary~\ref{cor:autotransfer} applied to the trivial character over \(\Q\) gives, after decreasing the exponent in the error term,
\[
 \sum_{n\le X}'[s^r]\Phi_s(F(n))
 =X[s^r]\HH_F(s)+O_{D,\eps}\bigl(\sqrt X\,(XH)^\eps\bigr).
\]
Combining this with~\eqref{eq:prod} gives the formula with main term \(X[s^r]\HH_F(s)\).

It remains to identify the coefficient. Fix \(F\), and let \(l\ge r\) be the number of its distinct irreducible factors over \(\Q\). By~\eqref{eq:order}, \(\HH_F\) vanishes to order at least \(l\) at zero, so the coefficient is zero if \(l>r\). For large \(p\) the local factor of \(\zeta(1+s)^l\HH_F(s)\) is \(1+(l-\rho_F(p))p^{-1-s}+O_D(p^{-2})\) for real \(s>0\). Taking logarithms of the tail and using~\eqref{eq:mertens} and Abel's theorem for the linear terms gives
\begin{equation}\label{eq:leading}
 \lim_{s\downarrow0}s^{-l}\HH_F(s)
 =\prod_p\frac{1-\rho_F(p)/p}{(1-1/p)^l}.
\end{equation}
The higher terms converge absolutely and uniformly down to zero. The product is positive unless a local factor vanishes~\cite{Conrad,AFG}. When \(l=r\), in particular when all the \(P_i\) are irreducible, the limit is \([s^r]\HH_F=\SSS(\bP)\).
\end{proof}

\subsection{Prime values in a moving interval}\label{sec:window}

Write \(\primes\) for the positive primes. To pass from von Mangoldt weights to primes we need a bound for higher powers that is uniform in the coefficients.

\begin{lemma}\label{lem:powers}
Let \(G\in\Z[T]\) have degree \(e\ge1\) and be squarefree over \(\Q\).
For \(X,M\ge2\),
\[
 \#\{t\in\Z:|t|\le X,\ |G(t)|=p^j\le M,\ p\in\primes,\ j\ge2\}
       \ll_{e,\eps} X^{1/2}(XM)^\eps .
\]
\end{lemma}
\begin{proof}
We may take \(0<\eps<1\). For \(j>2/\eps\) there are at most \(M^{\eps/2}\) possible bases and \(O(\log M)\) exponents.
Each pair accounts for at most \(2e\) integers.
For each remaining \(j\ge2\), the curves \(z^j=\pm G(t)\) are absolutely irreducible by Eisenstein's criterion at a simple root of \(G\) in \(\C[t]\).
Put \(B=M^{1/j}\), \(U=\max(X^e,B^j)\).
By the rectangular version~\cite[Theorem~2.2]{CD} of the Bombieri--Pila estimate~\cite{BP}, the number of integral points on either curve in \(|t|\le X,\ |z|\le B\) satisfies
\[
 N_j^\pm(X,B)\ll_{e,j,\eta} U^\eta
     \exp\left(\frac{\log X\log B}{\log U}\right)
 \le U^\eta X^{1/j}.
\]
Take \(\eta\) sufficiently small in terms of \(e,\eps\).
\end{proof}

\begin{corollary}\label{cor:window}
Assume \LGR{}. Let \(P_1,\ldots,P_r\) be irreducible over \(\Q\) and pairwise coprime, with notation as in~\eqref{eq:family}.
For a nonempty bounded interval \(I\subset\mathbb R\), put
\[
 I^+=\{t\in I:P_i(t)\ge2\ \text{for all }i\},\qquad
 L=1+|I|,\qquad M=2+H+\sup_{t\in I}|t|,
\]
where \(|I|\) denotes length. For \(\kappa=0,1\), uniformly in \(I\) and \(\bP\),
\begin{equation}\label{eq:window}
 \sum_{\substack{m\in I\cap\Z\\ P_i(m)\in\primes\ \forall i}}
       \prod_i(\log P_i(m))^{1-\kappa}
 =\SSS(\bP)\int_{I^+}\frac{dt}{\prod_i(\log P_i(t))^\kappa}
       +O_{D,\eps}\bigl(\sqrt L\,M^\eps\bigr).
\end{equation}
The same holds with absolute values on the \(P_i\) throughout.
\end{corollary}
\begin{proof}
For a subinterval \(J\subseteq I\) with \(l\ge2\) integers, translate them to \(1,\ldots,l\).
The translated polynomials have heights \(O_D(M^{D+1})\) and the same root counts.
Thus~\eqref{eq:main} gives
\begin{equation}\label{eq:windowLambda}
 \sum_{m\in J\cap\Z}'\prod_i\Lambda(|P_i(m)|)
    =|J|\SSS(\bP)+O_{D,\eps}(\sqrt L\,M^\eps).
\end{equation}
Indeed, \(\SSS(\bP)\ll_{D,\eta}H^\eta\) for every \(\eta>0\) by~\eqref{eq:main} at \(X=2\), where the two summands are \(O_D((1+\log H)^r)\).
This accounts for \(\big|l-|J|\big|\le1\) and also handles \(l\le1\).

For \(u\ge2\) let \(B_\kappa(u)=(\log u)^{-\kappa}\), and set it equal to zero otherwise.
Subdividing at the critical points of the \(P_i\) and the roots of \(P_i-2\) shows that \(\prod_i B_\kappa(P_i(t))\) has supremum and total variation bounded in terms of \(D\) alone.
We may therefore use partial summation in~\eqref{eq:windowLambda}. More explicitly, if a finite signed measure \(\nu\) satisfies \(|\nu(J)|\le R\) on every subinterval of \(I\), including singletons, then
\[
 \left|\int_I w\,d\nu\right|\le R\bigl(\|w\|_\infty+\operatorname{Var}_I(w)\bigr)
\]
for real \(w\) of bounded variation. This follows first for step functions by telescoping and then by uniform approximation by step functions with no greater variation. The same bound up to an absolute factor applies to complex measures and weights by taking real and imaginary parts. This form also covers the endpoints of \(I^+\).
On translating the integers of \(I\) as above, the values of each polynomial are \(O_D(M^{D+1})\).
Lemma~\ref{lem:powers} bounds the contribution of higher powers by \(O_{D,\eps}(\sqrt L\,M^\eps)\), after absorbing logarithms.
This proves~\eqref{eq:window}. For absolute values use \(B_\kappa(|P_i(t)|)\).
\end{proof}

For a fixed admissible tuple of pairwise coprime irreducible polynomials with positive leading coefficients, take \(I=[t_0,X]\), where \(t_0\ge1\) is fixed and \(P_i(t)\ge2\) for \(t\ge t_0\).
Writing \(d_i=\deg P_i\), we obtain
\begin{equation}\label{eq:bhfixed}
 \#\{m\in[1,X]\cap\Z:P_i(m)\in\primes\ \forall i\}
 \sim \frac{\SSS(\bP)}{d_1\cdots d_r}\frac{X}{(\log X)^r}.
\end{equation}
Indeed, \(\log P_i(t)=d_i\log t+O_{\bP}(1)\) at infinity.
This is the Bateman--Horn prediction~\cite{BH}. It implies Schinzel's hypothesis H~\cite{SS}, with the conjectures of Bunyakovsky and Dickson as special cases.

For a fixed admissible tuple \(\bP=(T+h_i)_{i=1}^r\), \(0=h_1<\cdots<h_r\), formula~\eqref{eq:bhfixed} still holds for consecutive primes. Each extra shift \(h\in(0,h_r)\cap\Z\) distinct from the \(h_i\) accounts for \(O_{\bP}(X/(\log X)^{r+1})\) starts by~\eqref{eq:window}. For \(r=2\), admissibility means that \(h_2\) is even, giving de Polignac's conjecture~\cite[p.~400]{Polignac}.

\subsection{Several variables}\label{sec:bh}

Let \(P_1,\ldots,P_r\in\Z[x_1,\ldots,x_n]\) be nonconstant, irreducible over \(\Q\) and pairwise nonassociate over \(\Q\).
Write \(F=\prod_i P_i,\ D=\deg F\), and let \(H\) be the largest absolute coefficient of the \(P_i\).
Put
\[
 \nu(d)=\#\{\boldsymbol x\bmod d:F(\boldsymbol x)\equiv0\bmod d\},
 \qquad \SSS(\bP)=\prod_p\frac{1-\nu(p)/p^n}{(1-1/p)^r}.
\]
For each fixed tuple, \(\sum_p(\nu(p)/p^n-r/p)\) converges in increasing prime order. For \(n=1\) this is~\eqref{eq:mertens}. For \(n>1\) it follows by partial summation from the prime number theorem for the hypersurface \(F=0\)~\cite[Remark~A.4]{DS}.
Outside the primes dividing the content, \(\nu(p)\le Dp^{n-1}\). The product is therefore positive precisely for \emph{admissible} tuples, those for which \(\nu(p)<p^n\) for every \(p\).

\begin{theorem}[Bateman--Horn]\label{thm:bh}
Assume \LGR{}. For \(X\ge2\) let \(\mathcal R\subset[-X,X]^n\) be any convex Borel set.
Put \(\mathcal R^+=\{\boldsymbol x\in\mathcal R:P_i(\boldsymbol x)\ge2\ \forall i\}\).
Uniformly in \(\bP\) and \(\mathcal R\),
\begin{equation}\label{eq:bh}
 \#\{\boldsymbol x\in\mathcal R\cap\Z^n:P_i(\boldsymbol x)\in\primes\ \forall i\}
 =\SSS(\bP)\int_{\mathcal R^+}
       \frac{d\boldsymbol x}{\prod_i\log P_i(\boldsymbol x)}
+O_{n,D,\eps}\bigl(X^{n-1/2}(XH)^\eps\bigr).
\end{equation}
The same formula holds with absolute values on the \(P_i\) throughout.

More generally, for a Borel weight \(w\) supported in \([-CX,CX]^n\), bounded in supremum and in total variation on each line, we have
\begin{equation}\label{eq:bhweighted}
 \sum_{\boldsymbol x\in\Z^n}'w(\boldsymbol x)\prod_i\Lambda(|P_i(\boldsymbol x)|)
 =\SSS(\bP)\int_{\mathbb R^n}w(\boldsymbol x)\,d\boldsymbol x
+O_\eps\bigl(X^{n-1/2}(XH)^\eps\bigr)
\end{equation}
with constants depending also on \(n,D,C\) and the uniform bounds for the supremum and the variation.
\end{theorem}

\begin{proof}
For \(n=1\) use~\eqref{eq:window} and partial summation in~\eqref{eq:windowLambda}.
Suppose \(n\ge2\) and take \(X\) integral, rounding up if necessary. Write
\[
 V_s(\boldsymbol x)=\Phi_s(F(\boldsymbol x)),\qquad
 S_X(w;s)=X^{-n}\sum_{\boldsymbol x\in\Z^n} w(\boldsymbol x)V_s(\boldsymbol x),
 \qquad m_X(w)=X^{-n}\sum_{\boldsymbol x\in\Z^n}w(\boldsymbol x).
\]
Fix \(0<\eps<1/2\). For any two weights \(w,v\) as in the theorem we claim that, locally uniformly in \(\sigma>-\delta\) for some \(\delta=\delta(n,D,\eps)>0\),
\begin{equation}\label{eq:bhtranslate}
 m_X(v)S_X(w;s)-m_X(w)S_X(v;s)
      \ll_\eps X^{-1/2}(XH)^\eps .
\end{equation}
Indeed, the left side equals
\[
 X^{-2n}\sum_{\boldsymbol h,\boldsymbol x\in\Z^n}
 w(\boldsymbol x)v(\boldsymbol x+\boldsymbol h)
 \bigl(V_s(\boldsymbol x)-V_s(\boldsymbol x+\boldsymbol h)\bigr).
\]
There are \(O(X^n)\) shifts. For each shift, translate one coordinate at a time. The product weight has uniformly bounded variation on each of the \(O(X^{n-1})\) relevant coordinate lines. On each line the two restrictions of \(F\) in a single step are translates of the same polynomial \(G\). If \(G\) is constant the difference vanishes.

Otherwise, on any interval of \(l\ll X\) consecutive integers in the support box, the two unweighted sums have the same main term \(l\HH_G(s)\) by translation invariance and continuation. For \(l\ge2\), translate the interval to \([1,l]\). All resulting heights are \(\ll (XH)^{O_{n,D}(1)}\). Thus~\eqref{eq:autotransfer} bounds the difference by
\(O_\eps(\sqrt X\,(XH)^\eps)\), on first decreasing the exponent there and then taking \(\delta\) sufficiently small to absorb the factor from \(\sigma<0\). For \(l=1\) the divisor bound gives the same estimate directly. Partial summation on each line proves~\eqref{eq:bhtranslate}.

Put \(B_X=(0,X]^n\) and \(C_X(s)=S_X(\one_{B_X};s)\). Taking \(v=\one_{B_X}\) in~\eqref{eq:bhtranslate} gives
\[
 S_X(w;s)=m_X(w)C_X(s)+O_\eps(X^{-1/2}(XH)^\eps).
\]
In particular \(w=\one_{B_{2X}}\) gives the same error for \(C_{2X}-C_X\).
For fixed \(F\), the dyadic sequence \(C_{2^jX}\) therefore converges locally uniformly in \(\sigma>-\delta\). In \(\sigma>1\) the absolutely convergent divisor expansion gives its limit as
\[
 \HH_{F,n}(s)=\sum_{d\ge1}\frac{\mu(d)\nu(d)}{d^{n+s}}
              =\prod_p(1-\nu(p)p^{-n-s}),
\]
since each congruence has density \(\nu(d)/d^n\) and the zeros of \(F\) have density zero. The product converges normally in \(\sigma>0\). By uniqueness all the dyadic limits give the same continuation. Summing the differences and applying Cauchy's formula on \(|s|=\delta/2\) yields
\[
 X^{-n}\sum_{\boldsymbol x\in\Z^n}w(\boldsymbol x)[s^r]V_s(\boldsymbol x)
 =m_X(w)\SSS(\bP)+O_\eps\bigl(X^{-1/2}(XH)^\eps\bigr).
\]
Here \([s^r]\HH_{F,n}=\SSS(\bP)\) by the argument of~\eqref{eq:leading},
using the prime sum preceding the theorem. Taking \(X=2\) and \(w=\one_{B_2}\) gives \(\SSS(\bP)\ll_\eps H^\eps\), since \(m_2(\one_{B_2})=1\) and the divisor expansion bounds each Taylor coefficient on the left by \(O_\eps(H^\eps)\). Successive one-dimensional summation
of functions of bounded variation gives \(X^n m_X(w)=\int w+O(X^{n-1})\). Indeed, replacing a sum by an integral in one coordinate costs \(O(1)\) on each line and hence \(O(X^{n-1})\) after summation or integration in the remaining coordinates.

\smallskip\noindent\emph{Passage to primes.}\quad
Choose
\(\boldsymbol v=(1,v_2,\ldots,v_n)\), \(0\le v_i\le D\), on which the leading
form of \(F\) is nonzero, by interpolation. In the unimodular coordinates
\(\boldsymbol x=t\boldsymbol v+(0,\boldsymbol y)\) every \(P_i\) retains its degree in \(t\).
Since \(F\) is squarefree, its discriminant in \(t\) is a nonzero polynomial
in \(\boldsymbol y\) of degree bounded in terms of \(D\). By the elementary polynomial zero bound on a grid it vanishes on \(O(X^{n-2})\) relevant lines, containing
\(O(X^{n-1})\) points in all, each costing \(O_\eps((XH)^\eps)\).
On the other \(O(X^{n-1})\) lines the restrictions are squarefree and pairwise coprime, with heights \(O_{n,D,C}(HX^D)\).
Thus~\eqref{eq:prod}, after translating the interval of \(t\) to start at \(1\), replaces \([s^r]V_s\) by the product
of von Mangoldt functions at cost \(O_\eps((XH)^\eps)\) per line, proving~\eqref{eq:bhweighted}.
For~\eqref{eq:bh} take \(w=\one_{\mathcal R}\prod_i B_1(P_i)\) as in Corollary~\ref{cor:window}.
This weight has bounded variation on each line. Lemma~\ref{lem:powers} removes
higher powers at cost \(O_\eps(X^{1/2}(XH)^\eps)\) per nonexceptional line.
Use \(B_1(|P_i|)\) for absolute values.
\end{proof}

Let \(\bP\) be fixed and admissible. If the leading forms are positive on the closure of a bounded convex Borel set \(\mathcal B\) of positive volume, then \(\log P_i(X\boldsymbol x)=(\deg P_i)\log X+O(1)\) uniformly for \(\boldsymbol x\in\mathcal B\). Thus the count in~\eqref{eq:bh} on \(X\mathcal B\) is asymptotic to
\[
 \frac{\operatorname{vol}(\mathcal B)\SSS(\bP)}{\prod_i\deg P_i}
 \frac{X^n}{(\log X)^r}.
\]
This includes the admissible box case of~\cite[Conjecture~A.3]{DS}.

\subsection{Small arguments giving simultaneous prime values}\label{sec:small}

When the polynomials vary, positivity of the singular series alone gives no uniform threshold. A lower bound follows from the same Dedekind zeta functions that occur in~\eqref{eq:root}.

\begin{theorem}\label{th:small}
Let \(P_1,\ldots,P_r\) be pairwise coprime, irreducible over \(\Q\), with notation as in~\eqref{eq:family}. Suppose \(\rho_F(p)<p\) for every prime \(p\). For every \(\eta>0\) we have unconditionally
\[
 \SSS(\bP)\gg_{D,\eta}H^{-\eta}.
\]
Assuming \LGR{}, we also have
\begin{equation}\label{eq:least}
 \min\{n\ge1:|P_i(n)|\in\primes\ \text{for all }i\}
       \ll_{D,\eta}H^\eta .
\end{equation}
\end{theorem}
\begin{proof}
Admissibility implies that each \(P_i\) is primitive. For \(K_i=\Q[T]/(P_i)\), formulas~\eqref{eq:root} and~\eqref{eq:leading} give
\[
 \SSS(\bP)=E_F(1)\prod_{i=1}^r
       \bigl(\Res_{w=1}\zeta_{K_i}(w)\bigr)^{-1}.
\]
For a field \(K\) of degree at most \(D\), apply the three-lines theorem to
\((w-1)\zeta_K(w)\exp((w-1)^2)\) on \(-\tau\le\re w\le1+\tau\), with \(0<\tau<1/2\).
On the right its modulus is \(O_{D,\tau}(1)\) by absolute convergence, and on the left it is \(O_{D,\tau}(|d_K|^{1/2+\tau})\) by the functional equation and Stirling's formula. The usual polynomial growth in vertical strips suffices here~\cite{Neukirch,IK}.
At \(w=1\) we get \(\Res_{w=1}\zeta_K(w)\ll_{D,\tau}|d_K|^{\tau/2}\).
If \(a_i\) is the leading coefficient of \(P_i\) and \(\alpha_i\) a root, then \(a_i\alpha_i\) is an algebraic integer generating \(K_i\). The discriminant of its power basis bounds \(|d_{K_i}|\) by \((2H)^{O_D(1)}\). Hence the product of the residues is \(O_{D,\delta}(H^\delta)\) for every \(\delta>0\).

Outside the primes dividing the leading coefficient or the discriminant of \(F\), the factors of \(E_F(1)\) are \(1+O_D(p^{-2})\) by~\eqref{eq:frob}.
Every factor is at least \(1-\rho_F(p)/p\), hence at least \(1/(2D)\) for \(p\le2D\) and \(1/2\) otherwise.
The nonexceptional factors have product \(\gg_D1\), by absolute convergence after removing a bounded initial segment. The exceptional primes have product at most \((2H)^{O_D(1)}\), so their factors have product \(\gg_{D,\delta}H^{-\delta}\) by the divisor bound. Taking \(\delta=\eta/2\) proves the first assertion.

Now assume \LGR{}. The set of real \(t\) with some \(|P_i(t)|<2\) has length \(O_D(1)\), since \(t\) must be within \(2\) of the real part of a root.
By~\eqref{eq:window} with absolute values and \(\kappa=0\), the weighted count on \([1,X]\) is
\[
 \SSS(\bP)(X+O_D(1))+O_{D,\delta}\bigl(\sqrt X\,(X+H)^\delta\bigr).
\]
Take \(X=H^\eta\) and apply the first assertion with exponent \(\eta/4\).
For \(\delta<\eta/(4\max(1,\eta))\) this count is positive for large \(H\).
The finitely many remaining tuples are covered by the same estimate as \(X\to\infty\).
\end{proof}

\begin{corollary}[A prime and a power]\label{cor:powersum}
Assume \LGR{}. Fix \(k\ge2\) and let \(N\) tend to infinity through positive integers for which \(P_N(T)=N-T^k\) is irreducible over \(\Q\). Then
\begin{equation}\label{eq:pluspower}
 \#\{m\ge1:N-m^k\in\primes\}
 \sim \SSS(P_N)\frac{N^{1/k}}{\log N}.
\end{equation}
If in addition \(N\not\equiv1\bmod\ell\) for every prime \(\ell\) with \(\ell-1\mid k\), then
\begin{equation}\label{eq:plusprimepower}
 \#\{q\in\primes:N-q^k\in\primes\}
 \sim k\SSS(T,P_N)\frac{N^{1/k}}{(\log N)^2}.
\end{equation}
In each case, for any fixed \(\eta>0\) and all sufficiently large such \(N\), one may take the base of the power at most \(N^\eta\).
\end{corollary}
\begin{proof}
The values \(P_N(0),P_N(1)\) are consecutive. For the pair \(T,P_N\) the only obstruction at \(\ell\) occurs when \(t^k=N\) on \(\F_\ell^\times\).
By cyclicity this is precisely \(\ell-1\mid k\) and \(N\equiv1\bmod\ell\).
Apply~\eqref{eq:least} with an exponent smaller than \(\min(\eta,1/k)\), so that \(P_N\) is positive at the resulting argument.

Put \(Y=N^{1/k}\). In~\eqref{eq:window} on \([1,Y]\) with \(\kappa=1\), the error \(O_{k,\eps}(Y^{1/2}N^\eps)\) is negligible in both cases by the lower bound in Theorem~\ref{th:small}.
Remove intervals of length \(Y/(\log N)^3\) at the two ends. Their contribution to either integral is \(O(Y/(\log N)^3)\).
Elsewhere \(\log t\sim(\log N)/k\) and \(\log(N-t^k)\sim\log N\) uniformly, which gives the two formulas.
\end{proof}

For \(k=2,3\), irreducibility excludes exactly the squares and the cubes, respectively. Thus~\eqref{eq:pluspower} gives conjectures H and L of Hardy and Littlewood~\cite{HL}.
In~\eqref{eq:plusprimepower} with \(k=2\) the local condition reads \(N\equiv0,2\bmod6\).
In particular, for every fixed \(\eta>0\), every sufficiently large nonsquare in these two classes has the form \(p+q^2\) with \(p,q\) prime and \(q\le N^\eta\).

\subsection{Three squares and the minimum spacing on the sphere}\label{sec:sphere}

Linnik asked how small one of the three squares can be. See
Wooley~\cite[Conjecture~1.1]{Wooley} for odd squarefree integers and
Bourgain, Rudnick and Sarnak~\cite[\S1.4]{BRS} for the residue classes below.
We can prescribe an interval for the corresponding coordinate.
Taking \(I=[0,N^\delta]\) gives Linnik's conjecture.

\begin{corollary}\label{cor:microsquare}
Assume \LGR{}. Fix \(0<\delta<1/2\) and \(\eta>0\). For every sufficiently
large positive integer \(N\not\equiv0,4,7\pmod8\) and every interval
\(I\subset[0,\sqrt N]\) of length \(H\ge N^\delta\),
\[
 \#\{z\in I\cap\Z_{>0}: N-z^2=x^2+y^2\ \text{for some }
 x,y\in\Z_{>0},\ (x,y)=1\}\gg_{\delta,\eta} HN^{-\eta}.
\]
\end{corollary}
\begin{proof}
Suppose first that \(N\) is not a square. Choose \(z=z(T)\) and \(u\) by
\[
 \begin{array}{c|ccc}
 N\bmod 8&1,5&2,6&3\\ \hline
 z&2T&2T+1&2T+1\\
 u&1&1&2
 \end{array}
\]
Then \((N-z^2)/u\) is an irreducible polynomial in \(\Z[T]\) whose
values are \(1\bmod4\). It has at most two roots modulo each odd prime.
We ask that it be prime.

If \(m=\sqrt N\) is an integer, it is odd. Put \(z=4T+r\), with
\(r\in\{0,2\}\) and \(r\equiv m-1\pmod4\). We now ask that both
\(m-z\) and \(m+z\) be prime. These linear polynomials are coprime,
their values are \(1\bmod4\), and their product again has at most two
roots modulo each odd prime.

In either case restrict \(z\) to the middle half of \(I\). The interval
for \(T\) has length \(\asymp H\) and all the values in question exceed
\(2\). By~\eqref{eq:window} with \(\kappa=0\) and Theorem~\ref{th:small},
the main term is \(\gg_\eps HN^{-\eps}\) and the error is
\(O_\eps(\sqrt H\,N^\eps)\). Take \(\eps<\min(\delta/4,\eta/2)\)
and remove at most two logarithmic weights. In each representation
obtained, \(N-z^2\) is squarefree, exceeds one and has no prime divisor
congruent to \(3\bmod4\). The two-square theorem gives the assertion.
\end{proof}

Put \(\widehat E_N=\{N^{-1/2}\boldsymbol x:\boldsymbol x\in\Z^3,\ |\boldsymbol x|^2=N\}\) and \(M_N=\#\widehat E_N\).
In Corollary~\ref{cor:microsquare} take \(I=[0,\sqrt N]\). We get \(M_N=N^{1/2+o(1)}\), since each \(m=N-z^2>0\) has at most \(4\tau(m)\) representations by two squares with signs, and \(m=0\) has one.
For \(I=[0,N^\delta]\) the points \(N^{-1/2}(x,y,\pm z)\) are distinct. Combining this reflection with the lower bound from integrality gives
\[
 N^{-1/2}\le\min_{\substack{P,Q\in\widehat E_N\\P\ne Q}}|P-Q|
             \le 2N^{-1/2+\delta}.
\]
Letting \(\delta\downarrow0\) gives the minimum spacing \(M_N^{-1+o(1)}\) conjectured by Bourgain, Sarnak and Rudnick~\cite[Conjecture~1.6 and discussion following Corollary~1.7]{BSR}.

\section{Landau's four problems}\label{sec:landau}

Assume \LGR{} for the norm characters of \(\Q\). Of Landau's four problems~\cite{Landau}, twin primes and primes \(m^2+1\) need only~\eqref{eq:bhfixed}. Goldbach and Legendre use uniformity in the coefficients of \(N-T\) and \(T+m^2\), respectively.

\subsection{Binary linear equations}\label{sec:linear}

Let \(a,b\ge1\) be coprime integers, \(N\in\Z\setminus\{0\}\), \(\tau\in\{1,-1\}\), and let \(I\subset[2,X]\) be an interval.
Put
\[
 Q(t)=\tau(N-at)/b,\qquad J=\{t\in I:Q(t)\ge2\},\qquad M=2+X+a+b+|N|.
\]
Define
\begin{equation}\label{eq:binaryconstant}
 C_2=\prod_{\ell>2}\left(1-\frac1{(\ell-1)^2}\right),\qquad
 \SSS_{a,b}(N)=
 \begin{cases}
 2C_2\displaystyle\prod_{\substack{\ell\mid abN\\\ell>2}}\frac{\ell-1}{\ell-2},
       &(N,ab)=1,\ 2\mid abN,\\[4pt]
 0,&\text{otherwise}.
 \end{cases}
\end{equation}

\begin{corollary}[Sums and differences of two primes]\label{cor:binary}
For \(\kappa=0,1\), uniformly in the above parameters,
\begin{equation}\label{eq:binary}
 \sum_{\substack{p,q\in\primes,\ p\in I\\ap+\tau bq=N}}
     (\log p\log q)^{1-\kappa}
 =\frac{\SSS_{a,b}(N)}{b}\int_J\frac{dt}{(\log t\log Q(t))^\kappa}
    +O_\eps\left(\sqrt{1+|J|/b}\,M^\eps\right).
\end{equation}
\end{corollary}
\begin{proof}
Choose \(0\le u<b\) with \(au\equiv N\bmod b\).
All integral solutions are given once by
\[
 p=u+bm,\qquad q=\tau((N-au)/b-am),\qquad m\in\Z .
\]
The determinant is \(\pm N\), so these forms are coprime over \(\Q\).
If \(\ell\mid(N,ab)\), one vanishes identically modulo \(\ell\).
Otherwise their product has one root when \(\ell\mid abN\) and two when \(\ell\nmid abN\).
This gives~\eqref{eq:binaryconstant}, including the obstruction at \(2\).
Both heights are \(O(M)\). For nonempty \(J\) apply~\eqref{eq:window} on \((J-u)/b\) with \(t=u+bm\).
\end{proof}

\subsection{Short intervals in arithmetic progressions}\label{sec:short}

\begin{corollary}\label{cor:gaps}
For \(y\ge0,\ h\ge1,\ q\ge1,\ (b,q)=1\), with \(b,q\) integers, we have
\begin{equation}\label{eq:shortap}
 \sum_{\substack{y<p\le y+h\\p\equiv b\bmod q}}\log p
 =\frac h{\ve(q)}
    +O_\eps\left(\sqrt{1+h/q}\,(2+y+h+q)^\eps\right).
\end{equation}
The same estimate holds for \(\sum_{y<m\le y+h,\ m\equiv b\bmod q}\Lambda(m)\).
\end{corollary}
\begin{proof}
Take \(1\le b\le q\). The polynomial \(qT+b\) has one root modulo each prime \(\ell\nmid q\) and none for \(\ell\mid q\).
Its singular series is \(q/\ve(q)\).
Use~\eqref{eq:window} with \(\kappa=0\), or~\eqref{eq:windowLambda}, on
\(((y-b)/q,(y+h-b)/q]\).
The restriction \(qt+b\ge2\) costs at most \(2/\ve(q)\) in the main term.
\end{proof}

With \(\kappa=1\),~\eqref{eq:window} gives the unweighted count with main term
\(\ve(q)^{-1}\int_{\max(2,y)}^{y+h}dt/\log t\) and the same error, provided \(y+h\ge2\).
For fixed \(\alpha>0\) this is an asymptotic whenever \(h/q\ge(y+h)^\alpha\) and \(y+h\to\infty\), by taking \(\eps<\alpha/2\).

Let \(p_j\) be the \(j\)th prime and \(\beta=\min(1,\alpha)\) for \(\alpha>0\). Taking \(q=1,\ y=p_j,\ h=y^\beta\) and \(\eps<\beta/2\) in~\eqref{eq:shortap} gives \(p_{j+1}-p_j\ll_\alpha p_j^\alpha\).
For \(1\le b\le q\), \((b,q)=1\), applying~\eqref{eq:least} to \(qT+b\) gives a prime \(p\equiv b\bmod q\) with \(p\ll_\eta q^{1+\eta}\) for every \(\eta>0\), as conjectured by Chowla~\cite{Revesz}.

Take \(y=0,\ h=t\) in the von Mangoldt version of~\eqref{eq:shortap}. For \(1\le q\le x\) and \(1\le t\le x\), we have \(1+t/q\le2x/q\), whence
\begin{equation}\label{eq:ap}
 \max_{(b,q)=1}\sup_{1\le t\le x}
 \left|\sum_{\substack{m\le t\\m\equiv b\bmod q}}\Lambda(m)-\frac t{\ve(q)}\right|
 \ll_\eps (x/q)^{1/2}x^\eps .
\end{equation}
Summing over \(q\le x^{1-\delta}\), \(0<\delta<1\), gives \(O_\eps(x^{1-\delta/2+\eps})\), hence \(O_{\delta,A}(x/(\log x)^A)\) for every \(A>0\) on taking \(\eps<\delta/2\). This is the Elliott--Halberstam conjecture~\cite{EH}.

\subsection{The four special cases}\label{sec:four}

\noindent\textbf{I. Goldbach.}\enspace
Let \(N\) tend to infinity through even integers. Take \(a=b=\tau=1\) and \(X=N\).
For either weight the left side of~\eqref{eq:binary} is asymptotic to its main term uniformly for intervals \(I\subset[2,N-2]\) of length at least \(N^\eta\), with \(0<\eta<1\) fixed.
Indeed \(J=I\) and \(\SSS_{1,1}(N)\ge2C_2\), so \(\eps=\eta/4\) gives a relative error \(O_\eta(N^{-\eta/4}(\log N)^2)\).
On the full interval, writing \(R(N)\) for the number of ordered pairs of primes of sum \(N\), we have
\begin{gather}
 \sum_{p+q=N}\log p\log q
   =\SSS_{1,1}(N)N+O_\eps(N^{1/2+\eps}),\label{eq:goldbach}\\
 R(N)=\SSS_{1,1}(N)\int_2^{N-2}\frac{dt}{\log t\log(N-t)}
       +O_\eps(N^{1/2+\eps})
   \sim \SSS_{1,1}(N)\frac{N}{(\log N)^2}.\label{eq:goldcount}
\end{gather}
Here \(2C_2\le\SSS_{1,1}(N)\ll_\eps N^\eps\), so \(N-4\) may be replaced by \(N\) in~\eqref{eq:goldbach}.
Off the two end intervals of length \(N/(\log N)^3\), both logarithms are asymptotic to \(\log N\). The end intervals contribute \(O(N/(\log N)^3)\) to the integral.

Apply the interval estimate with exponent \(\eta/2\) to \([2,N^\eta]\) and \([(N-N^\eta)/2,N/2)\).
For every sufficiently large even \(N\), the first interval gives a representation with \(p\le N^\eta\) and the second a representation with \(0<q-p\le N^\eta\).

\smallskip\noindent\textbf{II. Twin primes.}\enspace
With \(a=b=1,\ \tau=-1,\ N=-2,\ I=[2,X]\) and \(\kappa=1\), formula~\eqref{eq:binary} gives
\[
 \#\{p\le X:p,p+2\in\primes\}
 =2C_2\int_2^X\frac{dt}{\log t\log(t+2)}+O_\eps(X^{1/2+\eps})
 \sim\frac{2C_2X}{(\log X)^2}.
\]

\smallskip\noindent\textbf{III. Legendre.}\enspace
In~\eqref{eq:shortap} take \(q=1,\ y=m^2,\ h=2m+1\) and replace \(\eps\) by \(\eps/2\). The sum of \(\log p\) between \(m^2\) and \((m+1)^2\) is \(2m+1+O_\eps(m^{1/2+\eps})\). Since \(\log p\sim2\log m\) uniformly there, the interval contains \(\sim m/\log m\) primes. Splitting at \(m(m+1)\) gives main terms \(m\) and \(m+1\) with the same error, proving Oppermann's assertion for all sufficiently large \(m\).

\smallskip\noindent\textbf{IV. Primes of the form \(\boldsymbol{m^2+1}\).}\enspace
Let \(\chi_{-4}\) be the nonprincipal character modulo \(4\).
The irreducible polynomial \(T^2+1\) has \(1+\chi_{-4}(\ell)\) roots modulo every prime \(\ell\).
Thus \(\SSS_E=\prod_{\ell>2}(1-\chi_{-4}(\ell)/(\ell-1))>0\) in prime order.
For \(I=[1,X]\),~\eqref{eq:window} gives
\begin{equation}\label{eq:landaufour}
 \#\{m\in[1,X]\cap\Z:m^2+1\in\primes\}
 =\SSS_E\int_1^X\frac{dt}{\log(t^2+1)}
       +O_\eps(X^{1/2+\eps})
 \sim \frac{\SSS_E X}{2\log X}.
\end{equation}

Thus \textup{II} and \textup{IV} give infinitude under \LGR{}. In \textup{I} and \textup{III} the existence assertions follow for all sufficiently large parameters. To cover every case one would still need, for example, explicit thresholds and verification below them.

\section{Elliptic curves with complex multiplication}\label{sec:cm}

Let \(E/\Q\) have complex multiplication by an order in the imaginary quadratic field \(K\).
For a prime of good reduction put \(a_p=p+1-\#E(\F_p)\). On torsion points we use arithmetic Frobenius.
At split primes, prescribing \(a_p\) restricts a norm form to a line. Prescribing primality of \(\#E(\F_p)\) introduces a second norm form on the plane.
The two counts use~\eqref{eq:window} and~\eqref{eq:bh} for polynomials of degree at most two.

\subsection{Frobenius and residue classes}\label{sec:cmclasses}

Write \(\mathcal O=\mathcal O_K\) for the maximal order, \(\Delta=|\operatorname{disc}K|\),
\(N(z)=z\bar z\) and \(\Tr(z)=z+\bar z\).
The lattice \(\mathcal O\subset\C\) has covolume \(\sqrt\Delta/2\).
Let \(\psi\) be the Hecke character of \(E/K\) of infinity type \((1,0)\).
For each good prime ideal \(\mathfrak p\), the element \(\psi(\mathfrak p)\) generates \(\mathfrak p\). For \(p=\mathfrak p\bar{\mathfrak p}\) split we have
\begin{equation}\label{eq:cmnorms}
 z=\psi(\mathfrak p),\qquad N(z)=p,\qquad \Tr(z)=a_p,\qquad
 N(1-z)=\#E(\F_p).
\end{equation}
See Rubin and Silverberg~\cite[Prop.~4.1]{RS}.
The two generators are conjugate, since they have the same trace and norm and generate distinct ideals.
At an inert good prime \(p\ge5\), the generator of \((p)\) has trace \(a_p^2-2p\), by the formula for \(\#E(\F_{p^2})\).
Thus \(p\mid a_p\), whence \(a_p=0\) by Hasse's bound.

Fix a multiple \(M\) of \(6\Delta\) divisible by all primes of bad reduction and such that \(M\mathcal O\) is contained in the conductor of \(\psi\).
For \((\alpha,M)=1\) the unit \(\chi(\alpha)=\psi((\alpha))/\alpha\) depends only on \(\alpha\bmod M\mathcal O\), by the defining property of \(\psi\).
For positive multiples \(q\) of \(M\), view \(\chi\) as a character modulo \(q\mathcal O\) and put
\[
 B_q=\{z\in(\mathcal O/q\mathcal O)^\times:\chi(z)=1\}.
\]
For \(p\nmid M\) the elements of norm \(p\) reducing into \(B_M\) are precisely the two generators in~\eqref{eq:cmnorms} if \(p\) splits, and there are none otherwise.
Indeed, \(\chi(z)=1\) says exactly that \(z=\psi((z))\).

\begin{lemma}\label{lem:mass}
Fix \(q\) divisible by \(M\). As \(p\) runs through split primes \(p\nmid q\), the generators in~\eqref{eq:cmnorms} are equidistributed in \(B_q\), each of the two prime ideals above \(p\) being counted once. Moreover
\begin{equation}\label{eq:mass}
 \lim_{j\to\infty}\frac{|B_{q_j}|}{q_j\ve(q_j)}=\frac{\sqrt\Delta}{2\pi},
 \qquad q_j=j!\quad(j\ge M).
\end{equation}
\end{lemma}
\begin{proof}
Every ideal prime to \(M\) is generated by its Hecke character value, by multiplicativity. Since each ideal class has such a representative, \(K\) has class number one.
On \(\mathcal O^\times\) the map \(\chi\) is inversion. Thus \(z\mapsto z\chi(z)\) on \((\mathcal O/q\mathcal O)^\times\) is a retraction onto \(B_q\) with kernel the image of \(\mathcal O^\times\).
It identifies the ray class group modulo \(q\mathcal O\) with \(B_q\), sending the class of \((z)\) to \(\psi((z))\bmod q\mathcal O\).
Equidistribution follows by Chebotarev for the ray class field~\cite{Neukirch,LO}, since prime ideals of degree two have density zero.

Write \(w_K=|\mathcal O^\times|\) and let \(\chi_K\) be the quadratic character of \(K\).
The units inject modulo \(q\) since \(6\mid q\). Counting local units gives
\[
 \frac{|B_q|}{q\ve(q)}
 =\frac1{w_K}\prod_{\ell\mid q}\left(1-\frac{\chi_K(\ell)}{\ell}\right)
 \longrightarrow\frac1{w_K L(1,\chi_K)}=\frac{\sqrt\Delta}{2\pi}
 \qquad(q=j!\to\infty)
\]
by the prime number theorem in progressions and the class number formula~\cite{Davenport,Neukirch}.
\end{proof}

In the rest of this section \(q\to\infty\) in a local density means \(q=j!\) with \(j\to\infty\). This fixes the order of the primes in products that may converge only conditionally. In the congruence topology of Section~\ref{sec:continuity} this sequence tends to zero.

\subsection{Lang--Trotter with a varying trace}\label{sec:lt}

For fixed nonzero trace, Wan and Xi~\cite[Theorem~1.4]{WanXi} obtained an asymptotic assuming the Hardy--Littlewood conjecture for quadratics. For the constants see also Ray~\cite{Ray}.

Put \(\pi_{E,r}(x)=\#\{p\le x:p\text{ good},\ a_p=r\}\).
For \(r\ne0\) write the Lang--Trotter constant in the CM normalization of Baier and Jones~\cite[\S4]{BJ} as
\begin{equation}\label{eq:ltconstant}
 C_{E,r}=\frac1{2\pi}\lim_{q\to\infty}q\,
    \frac{\#\{z\in B_q:\Tr(z)\equiv r\bmod q\}}{|B_q|}.
\end{equation}
Indeed, Lemma~\ref{lem:mass} shows that the fraction is the trace density among split primes.
By Chebotarev it equals the proportion of elements of \(\operatorname{Gal}(K(E[q])/K)\) having trace \(r\bmod q\) on \(E[q]\), since prime ideals of residue degree two have density zero.
The factor \(1/(2\pi)\) is the density at zero of the continuous part of the CM law of \(a_p/(2\sqrt p)\) among all primes.

\begin{theorem}[Lang--Trotter, CM case]\label{th:LT}
Assume \LGR{}. For \(x\ge2\) and integers \(r\) with \(0<|r|\le2\sqrt x\), put
\[
 F_{E,r}(x)=C_{E,r}\int_{\max(2,r^2/4)}^x
              \frac{dt}{2\sqrt{t-r^2/4}\log t}.
\]
Uniformly in these \(r\),
\begin{equation}\label{eq:ltuniform}
 \pi_{E,r}(x)=F_{E,r}(x)
     +O_{E,\eps}\bigl(x^\eps\sqrt{1+F_{E,r}(x)}\bigr).
\end{equation}
\end{theorem}
For fixed \(r\ne0\) the count is asymptotic to \(C_{E,r}\sqrt x/\log x\) if \(C_{E,r}>0\), and is bounded otherwise.

\begin{proof}
Let \(\Tr(\mathcal O)=g\Z\), \(g\in\{1,2\}\), and choose a basis \(v,w\) of \(\mathcal O\) with \(\Tr(v)=0,\ \Tr(w)=g\).
The covolume gives \(|v|=\sqrt\Delta/g\).
If \(g\nmid r\), the density and the count outside \(M\) vanish, so the asserted estimate follows.
Otherwise the elements of trace \(r\) are \(z_0+nv\), \(n\in\Z\), where we choose \(|\im z_0|\le |v|/2\).
Put
\[
 T_q(r)=\{n\bmod q:z_0+nv\bmod q\mathcal O\in B_q\}.
\]
For \(gM\mid q\) the numerator in~\eqref{eq:ltconstant} is \(g|T_q(r)|\).
Indeed, the \(w\)-coordinate may be shifted by \(jq/g\), \(0\le j<g\). These are the \(g\) possible \(w\)-coordinates. Since \(gM\mid q\) and \(2\mid M\), every prime dividing \(q\) divides \(q/g\), and \(M\mid q/g\). The shifts thus preserve both invertibility and the condition on \(\chi\).

For \(a\in T_M(r)\), \(0\le a<M\), let \(S_a\) be the singular series of
\[
 P_a(u)=N(z_0+(a+Mu)v)
       =r^2/4+\bigl(\im(z_0+(a+Mu)v)\bigr)^2 .
\]
This integral quadratic has height \(O_E(1+r^2)\) and is irreducible since \(r\ne0\).
Its values are units at primes dividing \(M\). At every other prime \(\ell\), the leading coefficient \(M^2\Delta/g^2\) is a unit and \(\ell>2\). Thus each \(P_a\) is admissible.
For \(M\mid q\), the Chinese remainder theorem gives
\[
 \frac{|T_q(r)|}{\ve(q)}
 =\frac1M\sum_{a\in T_M(r)}
   \prod_{\ell\mid q}\frac{1-\rho_{P_a}(\ell)/\ell}{1-1/\ell}.
\]
Indeed, writing \(n=a+Mu\), we need only exclude the roots of \(P_a\) modulo the primes \(\ell\mid q\) with \(\ell\nmid M\).
Passing to the limit in~\eqref{eq:ltconstant} and using~\eqref{eq:mass} yields
\[
 C_{E,r}=\frac1{M|v|}\sum_{a\in T_M(r)} S_a .
\]

For comparison with~\cite[\S4, (17)]{BJ}, take the level \(m_E\) there divisible by \(gM\) and by the conductor of the CM order.
For \(m_E\mid q\), the formulas for \(|B_q|\) and \(|T_q(r)|\) show that increasing the exponents of primes already dividing \(q\) leaves the normalized trace density unchanged.
At a new prime \(\ell\), the Chinese remainder theorem multiplies it by \(\ell\) times the proportion of units of \(\mathcal O/\ell\mathcal O\) with trace \(r\bmod\ell\). The CM order and \(\mathcal O\) agree locally there. This gives precisely the product in~\cite[(17)]{BJ}.

Apply~\eqref{eq:window} on \(P_a(u)\le x\).
With \(L=1+\sqrt{x-r^2/4}\), the interval length is \(O_E(L)\) and the error is \(O_{E,\eta}(x^\eta\sqrt L)\).
The substitution \(t=P_a(u)\) on the two halves of the interval gives
\[
 \int_{2\le P_a(u)\le x}\frac{du}{\log P_a(u)}
 =\frac1{M|v|}\int_{\max(2,r^2/4)}^x\frac{dt}{\sqrt{t-r^2/4}\log t}.
\]
Summing with weights \(S_a\) and dividing by two for conjugation gives \(F_{E,r}(x)\) as the main term. The primes dividing \(M\) contribute \(O_E(1)\) to the count.
If the sum is empty only primes dividing \(M\) can contribute.
Otherwise the lower bound in Theorem~\ref{th:small} gives \(C_{E,r}\gg_{E,\eta}x^{-\eta}\).
For \(L\ge5\) we have \(F_{E,r}(x)\gg_{E,\eta}x^{-\eta}L/\log x\).
Taking \(\eta\) sufficiently small gives~\eqref{eq:ltuniform}, the case of bounded \(L\) being immediate.
\end{proof}

This is the CM case of~\cite[Conjecture~3]{BJ}. The exclusion of \(r=0\) is necessary because the inert primes have trace zero.

\begin{example}\label{ex:gaussian}
For \(E:y^2=x^3-x\) and any odd prime \(p\),
\[
 |a_p|=2\quad\Longleftrightarrow\quad p=m^2+1\quad(m\in\Z).
\]
Indeed, at a split prime \(p\equiv1\bmod4\) the Gaussian generator in~\eqref{eq:cmnorms} has real part \(a_p/2\).
This part is odd, since \(E[2]\) is rational and hence \(4\mid\#E(\F_p)\).
If \(p=m^2+1\), then \(m\) is even. Uniqueness up to units and conjugation in \(\Z[i]\) forces the real part to be \(\pm1\). The converse follows by taking norms. At inert odd primes \(a_p=0\) by the symmetry \(x\mapsto-x\).
Under \LGR{}, comparing~\eqref{eq:landaufour} with the counts for \(r=2,-2\) gives \(C_{E,2}+C_{E,-2}=\SSS_E\).
\end{example}

\subsection{The refined Koblitz conjecture}\label{sec:kob}

Fix an integer \(d\ge1\) and put
\[
 P_{E,d}(x)=\#\{p\le x:p\text{ good},\ \#E(\F_p)/d\in\primes\}.
\]
Enlarge \(M\) so that \(d\prod_{\ell\mid d}\ell\mid M\).
Put \(U_q=(\Z/q\Z)^\times\).
For \(M\mid q\) define
\[
 B_q^*=\{z\in B_q:N(1-z)\in dU_q\},\qquad
 I_q^*=\{a\in U_q:\chi_K(a)=-1,\ a+1\in dU_q\}.
\]
Since \(\nu_\ell(q)>\nu_\ell(d)\) for every prime \(\ell\mid q\), membership in \(dU_q\) means that the valuation at each \(\ell\mid q\) is exactly \(\nu_\ell(d)\).
For \(d=1\) the inert set \(I_q^*\) is empty by parity.

\begin{theorem}[Koblitz, CM case]\label{th:kob}
Assume \LGR{}. With the constant of Zywina~\cite[Definition~2.1]{Zywina},
\begin{equation}\label{eq:kobconst}
 C_{E,d}^{\rm Kob}=\lim_{q\to\infty}
 \left(\frac{|B_q^*|}{2|B_q|}+\frac{|I_q^*|}{\ve(q)}\right)\frac q{\ve(q)},
\end{equation}
we have, for \(x\ge2d\),
\begin{equation}\label{eq:kob}
 P_{E,d}(x)=C_{E,d}^{\rm Kob}\int_{2d}^x\frac{dt}{\log t\log(t/d)}
              +O_{E,d,\eps}(x^{3/4+\eps}).
\end{equation}
For a positive constant this gives \(P_{E,d}(x)\sim C_{E,d}^{\rm Kob}x/(\log x)^2\).
If \(C_{E,d}^{\rm Kob}=0\), then \(P_{E,d}(x)=O_{E,d}(1)\).
\end{theorem}

\begin{proof}
For fixed \(q\), the two fractions in parentheses in~\eqref{eq:kobconst} are the densities among all primes of the split and inert primes with group order in \(dU_q\), respectively.
This follows from Lemma~\ref{lem:mass} and the prime number theorem in arithmetic progressions, since at inert primes outside \(M\) the order is \(p+1\).
For \(p\nmid q\) of good reduction,
\(\#E(\F_p)\equiv\det(1-\operatorname{Frob}_p\mid E[q])\bmod q\).
Thus Chebotarev identifies their sum with Zywina's finite Galois density. For \(M\mid q\) the valuation condition depends only on reduction modulo \(d\prod_{\ell\mid q}\ell\). Hence the factorial sequence gives exactly the prime cutoffs in the second limit of~\cite[Definition~2.1]{Zywina}.

Choose fixed representatives in \(\mathcal O\) and \(\Z\) for the classes \(c\in B_M^*\) and \(a\in I_M^*\), respectively. Let \(S_c,R_a\) be the singular series of the pairs
\[
 \left(N(c+Mu),\frac{N(1-c-Mu)}d\right),\quad u\in\mathcal O,\qquad
 \left(a+Mn,\frac{a+Mn+1}d\right),\quad n\in\Z .
\]
The quotients are integral polynomials since \(d\mid M\), \(d\mid N(1-c)\) and \(d\mid a+1\) for the corresponding representatives. In integral coordinates the two quadratics are irreducible by positive definiteness and have distinct centres. The linear forms are nonproportional.
The Chinese remainder theorem gives
\begin{equation}\label{eq:kobcrt}
 M^{-2}\sum_c S_c=\lim_{q\to\infty}\frac{|B_q^*|}{\ve(q)^2},\qquad
 M^{-1}\sum_a R_a=\lim_{q\to\infty}\frac{q|I_q^*|}{\ve(q)^2}.
\end{equation}
Indeed, at \(\ell\mid M\) both values are units by construction.
At \(\ell\nmid M\) the admissible residues are obtained by excluding the two zero sets. They include \(c+Mu=2\) in the split case and \(a+Mn=1\) in the inert case, modulo \(\ell\).
Each included series is therefore positive. For a prime counted by \(P_{E,d}\) in a discarded class, either \(p\mid M\) or the prime quotient divides \(M\). Both give only finitely many primes, by Hasse's bound.

Write \(I_d(x)\) for the integral in~\eqref{eq:kob}. Apply~\eqref{eq:bh} on \(N(c+Mu)\le x\) in a box of radius \(O_{E,d}(\sqrt x)\).
With \(z=c+Mu,\ t=N(z)\), we have
\(\log(N(1-z)/d)=\log(t/d)+O(t^{-1/2})\) uniformly in the angle for large \(t\).
The change of variables from integral coordinates to \(z\) has Jacobian \(M^2\sqrt\Delta/2\), and the area of \(N(z)\le t\) is \(\pi t\). Thus the integral per class is \(2\pi I_d(x)/(M^2\sqrt\Delta)+O_{E,d}(1+\sqrt x)\). Each split prime under consideration occurs twice in the sum over the classes, once for each conjugate generator.
For inert primes apply~\eqref{eq:window} on \(2\le a+Mn\le x\).
Putting \(t=a+Mn\) gives \(I_d(x)/M+O_{E,d}(1+\log x)\), since the second logarithm changes by \(O(1/t)\) for large \(t\).
In both comparisons the part with bounded \(t\) costs \(O_{E,d}(1)\).

The errors from~\eqref{eq:bh} and~\eqref{eq:window} are \(O_{E,d,\eps}(x^{3/4+\eps})\) and \(O_{E,d,\eps}(x^{1/2+\eps})\), respectively.
By~\eqref{eq:kobcrt} and~\eqref{eq:mass} the coefficient of \(I_d(x)\) is
\[
 \frac{\pi}{M^2\sqrt\Delta}\sum_c S_c+\frac1M\sum_a R_a
 =C_{E,d}^{\rm Kob}.
\]
It vanishes exactly when both sets of classes are empty.
\end{proof}

\section{The Poisson law and pair correlation}\label{sec:other}

\begin{corollary}\label{cor:poisson}
Assume \LGR{}. Fix \(\lambda>0\). For an integer \(Y\) choose \(n\) uniformly among the integers satisfying \(Y<n\le2Y\).
As \(Y\to\infty\),
\[
 \#\{p:n<p\le n+\lambda\log Y\}
 \ \xrightarrow{\ \mathrm{law}\ }\ \operatorname{Poisson}(\lambda).
\]
\end{corollary}
\begin{proof}
Put \(L=\lfloor\lambda\log Y\rfloor\) and denote the count by \(N\).
For fixed \(j\ge1\), the falling factorial \((N)_j\) counts ordered \(j\)-tuples of distinct shifts \(1\le h_i\le L\) for which all \(n+h_i\) are prime.
Summing~\eqref{eq:window} with \(\kappa=1\) over these shifts and using \(\log(t+h_i)=\log Y+O(1)\) uniformly on \(Y<t\le2Y\), we get
\[
 \E[(N)_j]=\frac{1+o(1)}{(\log Y)^j}\sum_{\bh}^*\SSS(T+h_1,\ldots,T+h_j)
            +O_{j,\lambda}(L^jY^{-1/4}).
\]
The starred sum is asymptotic to \(L^j\) by Gallagher's formula~\cite{Gallagher,Kowalski}. Thus \(\E[(N)_j]\to\lambda^j\) for every \(j\). These moments determine the Poisson law.
\end{proof}

Let \(\gamma,\gamma'\) run over ordinates of nontrivial zeros of \(\zeta\), counted with multiplicity. Following Montgomery~\cite{Montgomery}, put
\[
 F(x,T)=\sum_{0<\gamma,\gamma'\le T}
     x^{i(\gamma-\gamma')}\frac{4}{4+(\gamma-\gamma')^2}.
\]

\begin{corollary}\label{cor:pair}
Assume \LGR{}. For each \(0<\delta<1\), uniformly for \(1\le\alpha\le2-\delta\),
\begin{equation}\label{eq:paircor}
 F(T^\alpha,T)=\frac{T}{2\pi}\log T+O_\delta(T).
\end{equation}
\end{corollary}
\begin{proof}
Theorem~\ref{th:twoL} for \(\pi=\one_\Q\) gives RH.
For \(Y\ge2\), uniformly in integers \(1\le h\le Y\) and \(0\le Z\le Y\), applying~\eqref{eq:windowLambda} to \(T,T+h\) and using~\eqref{eq:binaryconstant} gives
\[
 \sum_{n\le Z}\Lambda(n)\Lambda(n+h)
 =\SSS_{1,1}(h)Z+O_\eps(Y^{1/2+\eps}).
\]
In the two mean squares in~\cite[p.~207, (11)]{Chan} the off-diagonal terms occur in conjugate pairs. Taking the smaller index first, we need only positive shifts, with \(Z=Y\) or \(Y-h\).
Apply Chan's Corollary~1.2~\cite{Chan} with \(M=3\), \(0<29\eps<\delta\) and \(x=T^\alpha\). Since \(T\le x\le T^{2-29\eps}\), the error is \(O_\delta(T)\).
\end{proof}

Montgomery's strong pair correlation conjecture asks for the asymptotic uniformly on every fixed interval \(1\le\alpha\le A\). The argument above requires \(A<2\).

\section{Euler--Kronecker constants and relative class numbers}\label{sec:cyclo}

Let \(q\) run through the odd primes, and put
\(K=\Q(\zeta_q)\), \(K^+=\Q(\zeta_q+\zeta_q^{-1})\), where \(\zeta_q\)
is a primitive \(q\)th root of unity. Write
\[
 \zeta_F(s)=\frac{r_F}{s-1}+r_F\gamma_F+O_F(s-1)
 \qquad(F=K,K^+).
\]
Thus \(\gamma_F\) is the Euler--Kronecker constant of \(F\).
The relative class number formula gives the Kummer ratio
\begin{equation}\label{eq:kummer}
 R_q=\frac{r_K}{r_{K^+}}
     =\frac{h(K)/h(K^+)}{2q\bigl(q/(4\pi^2)\bigr)^{(q-1)/4}},
\end{equation}
where \(h(F)\) is the class number of \(F\).
See Kandhil et al.~\cite{KLMSS}. We write \(\gamma\) for Euler's constant.

\subsection{The two Laurent coefficients}

\begin{theorem}\label{th:residue}
Assume \LGR{} for the norm characters of \(\Q\). For \(F=K,K^+\),
as \(q\to\infty\) through all odd primes,
\begin{equation}\label{eq:laurentpair}
          \log(e^\gamma r_F\log q)+\frac{\gamma_F}{\log q}=1+o(1).
\end{equation}
In particular,
\begin{equation}\label{eq:logkummer}
          \log R_q=\frac{\gamma_{K^+}-\gamma_K}{\log q}+o(1).
\end{equation}
\end{theorem}
\begin{proof}
Let \(\Lambda_F(n)\) be the Dirichlet coefficients of
\(-\zeta_F'/\zeta_F\). For \((n,q)=1\), the splitting law gives
\[
 \Lambda_K(n)=(q-1)\Lambda(n)\one_{n\equiv1\bmod q},\qquad
 \Lambda_{K^+}(n)=\tfrac{q-1}{2}\Lambda(n)\one_{n\equiv\pm1\bmod q}.
\]
At powers of \(q\) both coefficients equal \(\Lambda(n)\).
Fix \(0<\delta<1/2\) and put \(Z=q^{1+\delta}\).
By~\eqref{eq:ap}, applied also with modulus one,
\[
 \sum_{n\le t}(\Lambda_F(n)-\Lambda(n))
          \ll_\eps \sqrt{qt}\,t^\eps\qquad(t\ge Z).
\]
With either weight \(1/(n\log n)\) or \(1/n\), partial summation bounds
the tail beyond \(Z\) by \(O_\eps(q^{1/2}Z^{-1/2+\eps})=o_\delta(1)\)
if \(\eps<\delta/(2+2\delta)\). We may therefore let \(s\downarrow1\)
in the logarithm and logarithmic derivative of \(\zeta_F(s)/\zeta(s)\).
Mertens' formulae give
\begin{align*}
 \log r_F&=S_F-\log\log Z-\gamma+o_\delta(1),
 & S_F&=\sum_{2\le n\le Z}\frac{\Lambda_F(n)}{n\log n},\\
 \gamma_F&=\log Z-\sum_{n\le Z}\frac{\Lambda_F(n)}n+O(1).
\end{align*}

We compare the two weights before removing the cutoff. The ramified
prime contributes \(o(1)\) to either normalized sum. For the other
terms we have
\[
 \left|\frac1{\log q}\sum_{n\le Z}\frac{\Lambda_F(n)}n-S_F\right|
 \ll \frac1{\log q}
       \sum_{\substack{p^m=kq\pm1\le Z\\ k,m\ge1}}\frac{\log(2k)}{mk}
       +o(1).
\]
For \(m=1\) the Brun--Titchmarsh inequality gives
\(O(U/\log(2U))\) primes in each range \(U\le k<2U\).
The contribution is \(O(\delta+1/\log q)\). For \(m\ge2\) we have
\(p<q\), so there are at most \(2m\) choices of \(p\) for each \(m\).
There are \(O((\log q)^2)\) terms in all, and each \(k\) occurs at most
twice by unique factorization. Their contribution is
\(O((\log\log q)^2/\log q)\). Thus
\begin{align}
 \log(e^\gamma r_F\log q)&=S_F-\log(1+\delta)+o_\delta(1),\label{eq:cycr}\\
 \gamma_F/\log q&=1+\delta-S_F+O(\delta)+o_\delta(1).\label{eq:cycg}
\end{align}
The constant in \(O(\delta)\) is absolute. Add, let \(q\to\infty\),
then let \(\delta\downarrow0\). Subtracting the two instances
of~\eqref{eq:laurentpair} gives~\eqref{eq:logkummer}.
\end{proof}

\subsection{The joint limit set}

Write \(\operatorname{Acc}\) for the set of finite subsequential limits
as \(q\to\infty\) through primes. The two residue classes \(1,-1\bmod q\)
account for the two sides of the following region.

\begin{theorem}[The joint limit set]\label{th:cyclopair}
\resultbookmark[3]{Theorem \thetheorem. The joint limit set}{lgr.cyclopair}%
Assume \LGR{} for the norm characters of \(\Q\). Then
\begin{equation}\label{eq:jointlimits}
 \operatorname{Acc}\left(\frac{\gamma_{K^+}}{\log q},\log R_q\right)
      =\{(u,v)\in\mathbb R^2:u+|v|\le1\}.
\end{equation}
In particular,
\[
 \operatorname{Acc}\left(\frac{\gamma_K}{\log q}\right)=(-\infty,1],
 \qquad \operatorname{Acc}(R_q)=[0,\infty).
\]
\end{theorem}

The first one-dimensional assertion is Conjecture~1 of Ford, Luca
and Moree~\cite{FLM}. See also their Theorem~6(ii) on conditional
density. Granville~\cite[Theorems~2 and~4]{Granville} obtained the second under the
Hardy--Littlewood and Elliott--Halberstam conjectures. In particular,
\LGR{} is incompatible with Kummer's prediction \(R_q\to1\).
For the difference of the two Euler--Kronecker constants see
\cite{KLMSS}. The error in~\eqref{eq:logkummer} is additive, including
when \(\log R_q\) tends to zero.

\begin{proof}
Keep the cutoff \(Z=q^{1+\delta}\) and put
\[
 S_\pm=(q-1)\sum_{\substack{p^m\le Z\\p^m\equiv\pm1\bmod q}}
                      \frac1{mp^m}.
\]
By~\eqref{eq:cycr} and~\eqref{eq:cycg},
\begin{align}
 \frac{\gamma_{K^+}}{\log q}
     &=1-\frac{S_++S_-}{2}+O(\delta)+o_\delta(1),\label{eq:pluscyc}\\
 \log R_q&=\frac{S_+-S_-}{2}+o_\delta(1).\label{eq:minuscyc}
\end{align}
Since both sums are nonnegative, every limit point satisfies
\(u+|v|\le1\). Also \(\gamma_K/\log q\le1+o(1)\) by~\eqref{eq:cycg}
and the same order of limits.

\smallskip\noindent\emph{Prescribing the two sums.}\quad
For \(k\in\Z\setminus\{0\}\) put \(L_k(T)=|k|T+\operatorname{sgn}k\).
For a finite set \(S\) of such integers, the tuple
\(\mathcal L_S=(T,(L_k)_{k\in S})\) is admissible precisely when
\(S\) misses a nonzero class modulo each prime \(\ell\). Indeed on
\(\F_\ell^\times\) a zero of \(L_k\) satisfies \(k=-T^{-1}\).

We claim that we can approximate any two prescribed nonnegative reals
by \(\sum_{a\in A}1/a\) and \(\sum_{b\in B}1/b\), respectively,
with \(A,B\) finite sets of positive integers and
\(\mathcal L_{A\cup(-B)}\) admissible.
Use the sequence of Erd\H{o}s~\cite{Erdos} as in
\cite[Lemma~6]{FLM}. Start with \(p_1=3\) and at each step take the
least larger prime which is not \(1\) modulo any earlier prime.
We have \(\sum_j1/p_j=\infty\). Thus the set \(C=\{2(p_j+1):j\ge1\}\)
has divergent reciprocal sum. Modulo an odd prime \(\ell\) it misses
\(2\) if \(\ell\) is absent from the sequence, and \(4\) otherwise.
Indeed, when \(\ell=p_i\), no \(p_j\) is \(1\bmod p_i\), by size for
\(j\le i\) and by construction for \(j>i\).

Choose \(A\) from a sufficiently far tail of \(C\) to approximate the
first target, and put \(M=\prod_{\ell\le |A|+2}\ell\), a product over primes.
We shall choose \(B\) from \(MC\). At primes dividing \(M\) the negative
terms add only the zero class. At all other primes \(-MC\) misses
\(-2M\) or \(-4M\). A conflict can occur only at a prime dividing
\((a+2M)(a+4M)\) for some \(a\in A\). Restrict \(MC\) to a single
residue class modulo the product of these exceptional primes
\(\ell\nmid M\), choosing a class with divergent reciprocal sum.
Now at each such \(\ell\) at most \(|A|+1<\ell-1\) classes are occupied.
Choose \(B\) from a tail of this class to approximate the second target.
An empty set suffices for a zero target.

\smallskip\noindent\emph{Controlling the other terms.}\quad
Fix these sets and write \(S=A\cup(-B)\), \(S_0=S\cup\{0\}\).
Let \(\mathcal D_S(X)\) be the primes \(X<q\le2X\) for which
\(L_k(q)\) is prime for every \(k\in S\). By~\eqref{eq:window},
\[
          \#\mathcal D_S(X)\asymp_S X/(\log X)^{|S|+1}.
\]
For \(k\notin S_0\) we have
\[
 \frac{\SSS(\mathcal L_{S\cup\{k\}})}{\SSS(\mathcal L_S)}
     \le W(k):=\prod_{a\in S_0}\frac{|k-a|}{\ve(|k-a|)} .
\]
Indeed a local factor of the ratio can exceed one only if
\(k\equiv a\bmod\ell\) for some \(a\in S_0\), in which case the
factor is \(\ell/(\ell-1)\). For each fixed positive integer \(j\),
\(\sum_{n\le V}(n/\ve(n))^j\ll_j V\), by expanding over squarefree
divisors and using
\(\prod_p(1+((1-1/p)^{-j}-1)/p)<\infty\).
H\"older's inequality therefore gives
\(\sum_{|k|\le V,\,k\notin S_0}W(k)\ll_S V\) for \(V\ge1\).

Apply~\eqref{eq:window} with \(\kappa=1\) to the enlarged tuple.
For \(k\notin S_0\), \(0<|k|\le3X^\delta\), its count is
\[
 \ll_{S,\eps} W(k)\frac{X}{(\log X)^{|S|+2}}+X^{1/2+\eps}.
\]
All heights here are \(O_S(X^{1/2})\). On dividing by
\(\#\mathcal D_S(X)\), weighting by \(1/|k|\) and summing, we obtain
\[
 \frac1{\#\mathcal D_S(X)}
 \sum_{q\in\mathcal D_S(X)}
 \sum_{\substack{0<|k|\le3X^\delta\\k\notin S_0}}
      \frac{\one_{\primes}(L_k(q))}{|k|}
 \ll_S \delta+o(1).
\]
This bounds the mean contribution of all unprescribed primes to
\(S_++S_-\), since \((q-1)/L_k(q)\le1/|k|\).
Higher powers affect only \(O(X^{(1+\delta)/2}\log X)\) moduli.
Indeed, for \(p^m\le(2X)^{1+\delta}\), \(m\ge2\), each of
\(p^m\pm1\) has at most one prime divisor exceeding \(X\) for large \(X\).

For fixed \(\delta\), the prescribed terms contribute
\(\sum_{a\in A}1/a+o(1)\) and \(\sum_{b\in B}1/b+o(1)\) to the two
sums. By nonnegativity, outside the exceptional moduli we can choose
\(q\in\mathcal D_S(X)\) with total extra contribution
\(O_S(\delta)+o(1)\). Given \(u+|v|\le1\), take the targets
\(1-u+v\) and \(1-u-v\). First choose \(A,B\) to the desired accuracy,
then take \(\delta\) sufficiently small in terms of these sets, and
finally take \(X\) sufficiently large. Equations~\eqref{eq:pluscyc}
and~\eqref{eq:minuscyc} give~\eqref{eq:jointlimits} by taking successively
smaller tolerances on disjoint intervals with \(X\to\infty\).

By~\eqref{eq:logkummer} a joint limit \((u,v)\) gives the limit \(u-v\)
for \(\gamma_K/\log q\). Taking \(v=0\) gives every \(u\le1\).
Every real \(v\) occurs, so \(R_q\) has every positive number as a
limit point, and hence also zero.
\end{proof}

\section{Prime values at nonintegral powers}\label{sec:ps}

The Piatetski--Shapiro problem asks how often \(\lfloor n^c\rfloor\)
is prime for fixed nonintegral \(c>1\). For prime arguments
and related questions see Harman and Rivat~\cite{HarmanRivat}
and Harman~\cite{Harman}. We allow simultaneous polynomial conditions
on the argument and on the integer part of the power.

\begin{theorem}[Simultaneous prime values at nonintegral powers]\label{th:ps}
\resultbookmark[2]{Theorem \thetheorem. Simultaneous prime values at nonintegral powers}{lgr.ps}%
Assume \LGR{} for the norm characters of \(\Q\). Fix
\(c>1\), \(c\notin\Z\), and two admissible tuples
\(\boldsymbol A=(A_1,\ldots,A_r)\) and \(\boldsymbol B=(B_1,\ldots,B_s)\)
of nonconstant polynomials in \(\Z[T]\) with positive leading coefficients.
Within each tuple the polynomials are irreducible and pairwise coprime
over \(\Q\). Allow \(r=0\) and suppose \(s\ge1\). Then
\begin{equation}\label{eq:ps}
 \#\left\{n\le X:
 \begin{array}{ll}
 A_i(n)\in\primes & (1\le i\le r),\\
 B_j(\lfloor n^c\rfloor)\in\primes & (1\le j\le s)
 \end{array}\right\}
 \sim
 \frac{\SSS(\boldsymbol A)\SSS(\boldsymbol B)}
      {c^s\prod_i\deg A_i\prod_j\deg B_j}
 \frac{X}{(\log X)^{r+s}} .
\end{equation}
The empty tuple has singular series one.
\end{theorem}

For \(\boldsymbol B=(T)\) the main term is \(X/(c\log X)\) when
\(\boldsymbol A\) is empty and \(X/(c(\log X)^2)\) when
\(\boldsymbol A=(T)\), i.e. when \(n\) must also be prime.
For \(\boldsymbol B=(T,T+2)\) and \(r=0\), it gives
\(2C_2X/(c^2(\log X)^2)\) for twin primes whose smaller member is
\(\lfloor n^c\rfloor\), with \(C_2\) as in~\eqref{eq:binaryconstant}.

Write \(A=\prod_i A_i\), \(B=\prod_j B_j\), \(\ell=r+s\) and
\(\Lambda_{\primes}(m)=\log m\) for \(m\in\primes\), with \(\Lambda_{\primes}(m)=0\)
otherwise. We prove the stronger weighted estimate
\begin{equation}\label{eq:psweighted}
 \frac1X\sum_{X<n\le2X}
 \prod_i\Lambda_{\primes}(A_i(n))\prod_j\Lambda_{\primes}(B_j(\lfloor n^c\rfloor))
 =\SSS(\boldsymbol A)\SSS(\boldsymbol B)+O(X^{-\kappa}).
\end{equation}
Here and below \(\kappa>0\) may decrease from line to line. All savings
are for fixed \(c,\boldsymbol A,\boldsymbol B\).

We use short arithmetic progressions on which the integer parts agree
exactly with a polynomial. For polynomial patterns of fixed length see
Frantzikinakis and Wierdl~\cite[Proposition~5.1]{FW} and Saito and
Yoshida~\cite{SY}. Here we need progressions of growing length that
cover the integers with nearly constant multiplicity. We then average
the Euler products of the resulting polynomials.

\subsection{Taylor coefficients in residue classes}

Put \(d=\lfloor c\rfloor\), \(\theta=c-d\),
\(\alpha_j(x)=\binom cj x^{c-j}\) for \(0\le j\le d\), and
\(e(x)=\exp(2\pi i x)\). Take \(X\) a large integer and
\(I=(X,2X]\cap\Z\).

\begin{lemma}\label{lem:psphase}
There exist \(\tau,\gamma>0\), depending only on \(c\), such that
\begin{equation}\label{eq:psphase}
 \frac1X\sum_{n\in I}e\left(\xi n+\sum_{j=0}^d\beta_j\alpha_j(n)\right)
          \ll_c X^{-\gamma}
\end{equation}
uniformly in \(\xi\in\mathbb R\) and nonzero real vectors
\((\beta_0,\ldots,\beta_d)\) whose nonzero entries have absolute values
between \(X^{-\tau}\) and \(X^\tau\).
\end{lemma}
\begin{proof}
Take \(0<\tau<\min(\theta,1-\theta)/(20(d+2))\).
Let \(j_0\) be the least index with \(\beta_{j_0}\ne0\), and put
\(k=d+2-j_0\). On \([X,3X]\) the \(k\)th derivative of the phase
has constant sign and size \(\asymp_c|\beta_{j_0}|X^{\theta-2}\).
Indeed the later terms are smaller by a factor \(O_c(X^{-1+2\tau})\).
Let \(g\) be the phase after \(k-2\) differences with positive
shifts \(h_i\le X^\tau\). By repeated integration,
\[
 |g''(x)|\asymp_c \Delta,\qquad
 \Delta=|\beta_{j_0}|X^{\theta-2}\prod_i h_i,\qquad
                  X^{-2+\tau}\le\Delta\le X^{-\tau}.
\]
The second derivative estimate bounds the normalized differenced
sum by \(O_c(\sqrt\Delta+X^{-1}/\sqrt\Delta)\).
Successive applications of van der Corput's inequality with shift
bound \(\lfloor X^\tau\rfloor\) give~\eqref{eq:psphase}.
\end{proof}

Decrease \(\gamma\) if necessary so that \(\gamma\le\tau\). Choose
\[
 0<h<\frac{\gamma}{100(d+3)^2},\qquad
 a=\frac{h}{100(d+2)},\qquad b=\frac{a}{100(d+2)^2}.
\]
Put \(D=X^h\), \(Q=X^a\), \(L=\lfloor X^b\rfloor\),
\(\mathcal Q=(Q,2Q]\cap\primes\) and \(R=\#\mathcal Q\).
Write \(\|y\|\) for the distance to the nearest integer and
\(\langle y\rangle=\lfloor y+1/2\rfloor\). Put
\begin{align*}
 U_q(n)&=\prod_{j=1}^d\one_{\|q^j\alpha_j(n)\|\le L^{-j-1}},
 &\nu&=\prod_{j=1}^d 2L^{-j-1}=2^d L^{-d(d+3)/2},\\
 P_{nq}(T)&=\lfloor n^c\rfloor+
       \sum_{j=1}^d\langle q^j\alpha_j(n)\rangle T^j,
 &\E_*g&=\frac1{XR\nu}\sum_{q\in\mathcal Q}\sum_{n\in I} U_q(n)g(n,q).
\end{align*}
When \(U_q(n)=1\) and \(\|n^c\|>(d+2)/L\), we have
\begin{equation}\label{eq:psblock}
          \lfloor(n+qt)^c\rfloor=P_{nq}(t)\qquad(1\le t\le L,\ t\in\Z).
\end{equation}
Indeed, rounding the nonconstant coefficients costs at most \(d/L\),
and Taylor's remainder is \(O_c(X^{\theta-1}(2QL)^{d+1})=o(Q^{-1})\).

\begin{lemma}\label{lem:psbox}
Fix \(q\in\mathcal Q\) and \(1\le m\le D\). Prescribe \(n\) and all
\(d+1\) coefficients of \(P_{nq}\) modulo \(m\). The proportion of \(n\)
in \(I\) satisfying these conditions and \(U_q(n)=1\) is
\begin{equation}\label{eq:psbox}
             \frac{\nu}{m^{d+2}}+O(D^{-9(d+2)}).
\end{equation}
In particular, \(\E_*1=1+O(X^{-\kappa})\), and the pairs for which
\(\|n^c\|\le(d+2)/L\) have total weight \(O(X^{-\kappa})\).
\end{lemma}
\begin{proof}
Use the Erd\H{o}s--Tur\'an--Koksma inequality for
\((q^j\alpha_j(n)/m)_{0\le j\le d}\) modulo one on the prescribed
progression for \(n\). The interval for the constant coefficient has
length \(1/m\), and the other circular intervals have lengths
\(2L^{-j-1}/m\). Expand the progression indicator in additive
characters. Its Fourier coefficients have absolute sum one.
Up to frequency \(V=\lfloor D^{10(d+2)}\rfloor\) in each coordinate,
every nonzero frequency vector gives a phase as in~\eqref{eq:psphase},
since its nonzero coefficients have absolute values between \(1/D\)
and \(V(2Q)^d\). With normalization \(1/X\) the discrepancy error is
\[
 \ll_d V^{-1}+X^{-\gamma}(\log(2V))^{d+1}.
\]
The zero frequency gives the stated main term with error \(O(1/X)\).
For the last assertions take \(m=1\), first with the full interval
for the constant coefficient and then with the two end intervals of
length \((d+2)/L\). Here \(\nu^{-1}\ll Q^{1/200}\).
\end{proof}

\subsection{Multiplicity of the covering}

\begin{lemma}\label{lem:pscover}
For any fixed \(C>0\) and any function \(f\) bounded in absolute value
by \((\log X)^C\) on \([X,3X]\cap\Z\),
\begin{equation}\label{eq:pscover}
 \E_*\frac1L\sum_{t=1}^L f(n+qt)
            =\frac1X\sum_{x\in I}f(x)+O_C(X^{-\kappa}).
\end{equation}
\end{lemma}
\begin{proof}
Fix \(1\le t\le L\) and put \(C_t(x)=\sum_{q\in\mathcal Q}U_q(x-qt)\).
For \(x\in I\) and \(1\le j\le d\), Taylor expansion gives
\[
 q^j\alpha_j(x-qt)=
 J_{q,j}(x)+o(Q^{-1}),\qquad
 J_{q,j}(x)=\sum_{k=j}^d\binom kj(-t)^{k-j}q^k\alpha_k(x),
\]
with the same remainder bound as in~\eqref{eq:psblock}.
For distinct \(q,q'\in\mathcal Q\), apply the discrepancy inequality
to the two vectors of \(J\)'s together, up to frequency
\(\lfloor Q^{1/2}\rfloor\). The coefficient of \(\alpha_k\) in the
combined phase is \(q^ku_k+(q')^kv_k\), where \(u,v\) are obtained from
the two integer frequency vectors by triangular transformations with
diagonal entries one. Their entries are \(O_d(Q^{1/2}L^d)<Q\) in
absolute value. If all coefficients vanish, coprimality gives
\((q')^k\mid u_k\) and \(q^k\mid v_k\), so both frequency vectors vanish.
Every nonzero coefficient has absolute value between \(1\) and
\(X^\tau\). Thus~\eqref{eq:psphase} applies.

Enlarging and shrinking the intervals to absorb the remainders, we
obtain, uniformly in \(t\),
\[
 \frac1X\sum_{x\in I}U_q(x-qt)=\nu+O(Q^{-1/3}),\qquad
 \frac1X\sum_{x\in I}U_q(x-qt)U_{q'}(x-q't)=\nu^2+O(Q^{-1/3})
\]
for \(q\ne q'\). The first estimate follows by the same argument with
one vector. Since \(R\asymp Q/\log Q\), expansion of the square gives
\[
 \frac1X\sum_{x\in I}\left|\frac{C_t(x)}{R\nu}-1\right|^2
       \ll \frac1{R\nu}+\frac{Q^{-1/3}}{\nu^2}\ll Q^{-1/4}.
\]
Change variables to \(x=n+qt\). Replacing the shifted intervals by
\(I\) costs \(O(QL(\log X)^C/(X\nu))\). Cauchy--Schwarz and averaging
over \(t\) give~\eqref{eq:pscover}.
\end{proof}

\subsection{Averaging the Euler products}

Put
\[
 P=P_{nq},\qquad F(T)=A(n+qT)B(P(T)),\qquad
 E=\deg A+d\deg B.
\]
Uniformly in \(n\in I\) and \(q\in\mathcal Q\), \(F\) has degree \(E\)
and height \(X^{O(1)}\) for large \(X\). It is also squarefree over
\(\Q\). Indeed, coefficientwise and uniformly,
\[
 n^{-c}P(nY/q)\longrightarrow J(Y)=\sum_{j=0}^d\binom cjY^j,\qquad
 (1+Y)J'(Y)-cJ(Y)=(d-c)\binom cdY^d .
\]
Since \(J(0)=1\), this identity shows that \(J\) has simple roots and
\(J(-1)\ne0\). For each root \(\beta\) of \(B\) the same limit holds
with \(P-\beta\) in place of \(P\). Thus each \(P-\beta\) has simple
roots for large \(X\), and distinct \(\beta\)'s give disjoint root sets.
The roots of \(A(n+qT)\) in the \(Y\)-coordinate tend to \(-1\).

For a nonzero integer polynomial \(G\), let \(C(G)\) denote the product
of the distinct prime divisors of its content. Thus \(p\mid C(F)\)
if and only if the image of \(F\) in \(\F_p[T]\) is zero.

\begin{lemma}\label{lem:pscontent}
For some \(\eta>0\) we have \(\E_* C(F)^\eta\ll1\).
\end{lemma}
\begin{proof}
Both \(A\) and \(B\) are primitive by admissibility.
Write \(C_A=C(A(n+qT))\) and \(C_B=C(B(P))\). Then
\(C(F)\le C_A C_B\). The substitution in \(A\) is invertible modulo
every prime other than \(q\), and \(q\mid C_A\) only if \(q\mid A(n)\).
Counting roots modulo \(q\) bounds the weight of \(C_A>1\) by
\(O(1/(Q\nu))\).

For squarefree \(m\le\sqrt D\), Lemma~\ref{lem:psbox} gives
\begin{equation}\label{eq:pscontent}
 \E_*\one_{m\mid C_B}
 =\frac{\rho_B(m)}{m^{d+1}}
      +O\left(\frac{m^{d+2}D^{-9(d+2)}}{\nu}\right).
\end{equation}
Indeed \(B(P)\) vanishes as a polynomial modulo \(p\) precisely when
\(P\) reduces to a constant root of \(B\) modulo \(p\).
If \(C_B>\sqrt D\), either it has a divisor in
\([D^{1/4},D^{1/2}]\) or it has a prime factor \(p>D^{1/4}\).
The first case has weight \(O(X^{-\kappa})\) by~\eqref{eq:pscontent},
since \(\rho_B(m)\le(\deg B)^{\omega(m)}\ll_\eps m^\eps\)
for squarefree \(m\).

In the second case fix \(n\). There are \(O(1)\) possible \(p\), since
each divides the nonzero integer \(B(\lfloor n^c\rfloor)\) of size
\(X^{O(1)}\). Put \(a_q=\langle q^d\alpha_d(n)\rangle\). If the same
\(p\) occurs for two distinct primes \(q,q'\), then
\[
       p\mid (q')^d a_q-q^d a_{q'},\qquad
       |(q')^d a_q-q^d a_{q'}|=O(Q^d)=o(p),
\]
since \(ad<h/4\). Hence the difference is zero and \(q^d\mid a_q\). It follows that
\(\|\alpha_d(n)\|\ll Q^{-d}\). By~\eqref{eq:psphase} and the
one-dimensional discrepancy inequality with cutoff \(\lfloor Q^d\rfloor\),
the proportion of these \(n\) is \(O(Q^{-d})\).
For every other \(n\), each \(p\) accounts for at most one \(q\).
The total weight in the second case is
\(O((Q^{-d}+R^{-1})/\nu)=O(X^{-\kappa})\).

Thus \(C_A>1\) or \(C_B>\sqrt D\) has weight \(O(X^{-\kappa_0})\)
for some fixed \(\kappa_0>0\). Since \(C(F)\le H(F)\le X^{C_0}\)
for a fixed \(C_0>0\), choose \(0<\eta<\min(1/2,\kappa_0/C_0)\).
On the remaining pairs,
\[
       C(F)^\eta\le\sum_{\substack{m\mid C_B\\m\le\sqrt D}}m^\eta .
\]
Average the right side using~\eqref{eq:pscontent}. The main terms
are summable and the total error is \(o(1)\).
\end{proof}

\begin{lemma}\label{lem:pslocal}
Assume \LGR{} for the norm characters of \(\Q\). Then
\[
      \E_*[z^\ell]\HH_F(z)
          =\SSS(\boldsymbol A)\SSS(\boldsymbol B)+O(X^{-\kappa}).
\]
\end{lemma}
\begin{proof}
Define \(\rho_*\) multiplicatively on squarefree integers by
\[
 1-\rho_*(p)/p=(1-\rho_A(p)/p)(1-\rho_B(p)/p),\qquad
 \HH_*(z)=\prod_p(1-\rho_*(p)p^{-1-z})\quad(\re z>0).
\]
We first compare \(\E_*\HH_F(z)\) with \(\HH_*(z)\) in a half-plane
of absolute convergence. For fixed \(T\bmod m\) the two values
\(n+qT,P(T)\) are independent and uniform modulo \(m\) under the
uniform measure on the \(d+2\) residues in Lemma~\ref{lem:psbox}.
Indeed \(n\) and the constant coefficient of \(P\) each enter with
coefficient one, even when \(q\mid m\). By the Chinese remainder
theorem the mean number of roots of \(F\bmod m\) under this measure
is \(\rho_*(m)\) for squarefree \(m\). Consequently, for \(m\le D\)
squarefree,
\[
 \E_*\rho_F(m)=\rho_*(m)
       +O\left(\frac{m^{d+3}D^{-9(d+2)}}{\nu}\right).
\]
Since \(\E_*1\ll1\) by Lemma~\ref{lem:psbox} and
\(0\le\rho_F(m),\rho_*(m)\le m\) for every squarefree \(m\),
both quantities are \(O(m)\). Truncate the two Dirichlet series
at \(D\), with coefficients \(\mu(m)\rho_F(m)\) and
\(\mu(m)\rho_*(m)\) at \(m^{-1-z}\). The two tails and the sum of the
preceding errors give
\begin{equation}\label{eq:psinner}
        \E_*\HH_F(z)-\HH_*(z)\ll D^{-1}\qquad(\re z\ge2).
\end{equation}

To reach the origin, take \(0<\delta<\min(\eta,1/(4E))\), where
\(\eta\) is as in Lemma~\ref{lem:pscontent}. On \(|z-3|\le3+\delta\)
we have
\[
                  |\HH_F(z)|\ll_\eps X^\eps C(F)^\delta .
\]
In fact, omit the factors at primes dividing \(C(F)\).
Each field factor has degree at most \(E\), so
Corollaries~\ref{thm:two} and~\ref{cor:uniform}, with \(a=C(F)\)
and zero-free exponent \(1/(2E)\) in~\eqref{eq:mobroot}, give
\(O_\eps(X^\eps)\) for the remaining series by partial summation.
Here we use \(C(F)H(F)\le X^{O(1)}\) and take the exponent of
\(aYH\) in~\eqref{eq:mobroot} sufficiently small.
The omitted factors contribute at most
\(2^{\omega(C(F))}C(F)^\delta\), which proves the bound after
adjusting \(\eps\). Thus \(\E_*\HH_F(z)\ll_\eps X^\eps\)
throughout the disk.

On decreasing \(\delta\) if necessary, the product for
\(\HH_*/(\HH_A\HH_B)\) is holomorphic there. Indeed, by admissibility
and boundedness of \(\rho_A(p),\rho_B(p)\), we can arrange that
both counts are \(<p^{1-\delta}\) for every \(p\).
The local quotients are
\(1+O(p^{-2-\re z}+p^{-2-2\re z})\) and equal one at \(z=0\).
By Corollary~\ref{thm:two} the fixed factors \(\HH_A,\HH_B\)
are holomorphic on the disk, with \(\HH_1=1\) for the empty tuple.
This continues \(\HH_*\) to the disk, where it is bounded.

Apply Hadamard's three-circles theorem to the difference
in~\eqref{eq:psinner}, with centre \(3\) and radii
\(1,3+\delta/2,3+\delta\). On \(|z|\le\delta/2\) it is
\[
 \ll_\eps X^{-h\beta+\eps(1-\beta)},\qquad
 \beta=\frac{\log((3+\delta)/(3+\delta/2))}{\log(3+\delta)}>0.
\]
Choose \(\eps<h\beta/2\) and apply Cauchy's formula at zero.
Since the product of local quotients equals one there,~\eqref{eq:order}
and~\eqref{eq:leading} give
\([z^\ell]\HH_*=\SSS(\boldsymbol A)\SSS(\boldsymbol B)\).
\end{proof}

\begin{proof}[Proof of Theorem~\ref{th:ps}]
Apply Lemma~\ref{lem:pscover} to the summand of~\eqref{eq:psweighted}.
On the left of~\eqref{eq:pscover}, replacing
\(\lfloor(n+qt)^c\rfloor\) by \(P_{nq}(t)\) costs
\(O(X^{-\kappa})\) by~\eqref{eq:psblock} and Lemma~\ref{lem:psbox},
since all weights are bounded by a fixed power of \(\log X\).
The polynomials \(A_i(n+qT),B_j(P_{nq}(T))\) are pairwise coprime
and squarefree, and all their values for \(1\le t\le L\) exceed one
for large \(X\). Their heights and values are \(X^{O(1)}\).
Use Theorem~\ref{thm:primes} in its form allowing reducible
polynomials and Lemma~\ref{lem:powers} to remove higher prime powers.
For each pair \(n,q\) the resulting average over \(t\) is
\[
             [z^\ell]\HH_F(z)+O_\eps(L^{-1/2}X^\eps).
\]
Take \(\eps<b/2\) and average using Lemma~\ref{lem:pslocal}.
This proves~\eqref{eq:psweighted}.

On \(I\) the logarithms are \((\deg A_i)\log X+O(1)\) and
\(c(\deg B_j)\log X+O(1)\), respectively. Removing the weights
and summing over dyadic intervals gives~\eqref{eq:ps}.
\end{proof}

\section{Chowla and Sarnak}\label{sec:chowla}
\subsection{Signs from the Gaussian field}\label{sec:gausssigns}

We return to \(\pi_i=\one_{\Q(i)}\) and \(\chi=\chi_{-4}\). Throughout this section we assume~\eqref{eq:zeroideal} for every fixed twist \((\pi_i)_t\), \(t\in\mathbb R\), and every real \(w>1/2\). For nonzero \(m\) put
\[
 b(m)=\one_{2\nmid m}\prod_{p\mid m,\ p>2}(-\chi(p)),\qquad b(0)=0.
\]
Since \(W_{\pi_i,0}(2)=0\), we have \(W_{\pi_i,0}(m)=b(m)\prod_{p\mid m,\ p>2}(1-p^{-1/2})\) for \(m\ne0\). We first remove the last product.

\begin{lemma}\label{lem:polysign}
Under the stated hypothesis, for \(1\le\deg P\le D\) and any arithmetic progression \(n\equiv c\bmod v\), \(v\ge1\),
\begin{equation}\label{eq:polysign}
 \left|\sum_{\substack{1\le n\le X\\ n\equiv c\bmod v}}b(P(n))\right|
 \ll_{D,\eps}(1+\sqrt{X/v})\,(XvH(P))^\eps.
\end{equation}
\end{lemma}
\begin{proof}
First we show that for all nonconstant \(P\) of degree at most \(D\),
\begin{equation}\label{eq:gaussbase}
 \sum_{n\le X}W_{\pi_i,0}(P(n))\ll_{D,\eps}\sqrt X\,(XH(P))^\eps .
\end{equation}
For \(\pi_i\) the coefficient in~\eqref{eq:automean} is
\[
 c_{\pi_i,s}(p)=(1+\chi(p))p^{-s}-\chi(p)p^{-1/2-2s}.
\]
By Corollary~\ref{cor:autotransfer} it suffices to show that the continued value \(\HH_{\pi_i}(P;0)\) is zero. This step uses no square limit at the endpoint.
Approach zero along the positive real axis. For all sufficiently large \(p\), \(c_{\pi_i,s}(p)\) is positive there and each factor of~\eqref{eq:automean} lies in \((0,1]\). At primes splitting completely in the compositum of \(\Q(i)\) and the splitting field of \(P\), outside a finite set, \(\rho_P(p)\ge1\) and \(c_{\pi_i,s}(p)\ge p^{-s}\). The reciprocal sum of these primes diverges by Chebotarev~\cite{LO}. The finitely many omitted factors stay bounded, so the product tends to zero. The constant coefficient in~\eqref{eq:transfer} gives~\eqref{eq:gaussbase}. This argument for the value of the mean is pointwise in \(P\), while the error in~\eqref{eq:gaussbase} is uniform.

Write \(W=W_{\pi_i,0}\). For \(m\ne0\),
\[
 b(m)=W(m)\sum_{d\mid m}\kappa(d),\qquad
 \kappa(d)=\mu^2(d)\prod_{p\mid d}(\sqrt p-1)^{-1}\ll_\eta d^{-1/2+\eta}.
\]
Both sides vanish for even \(m\). In summing over \(m=P(n)\ne0\), \(n\le X\), the divisors \(d>X\) cost \(\ll\sqrt X(XH(P))^\eps\) by the divisor bound and \(|W|\le1\).
For squarefree \(d\le X\) there are at most \(D^{\omega(d)}(d,c_0)\) relevant classes, where \(c_0\) is the content of \(P\). In each class restore the zeros, since \(W(0)=0\), and apply~\eqref{eq:gaussbase} after a linear substitution of step \(d\). The length is at most \(1+X/d\) and the height is \(O_D(d^D H(P))\). Thus the total from \(d\le X\) is
\[
 \ll_{D,\eps}\sqrt X(XH(P))^{\eps/2}\sum_{d\le X}\frac{(d,c_0)}d
 \ll_{D,\eps}\sqrt X(XH(P))^\eps ,
\]
since the sum is at most \(\tau(c_0)(1+\log X)\). This proves the full interval bound. For~\eqref{eq:polysign} choose \(-v<c\le0\) and use \(P(vT+c)\) at length \(\lfloor(X-c)/v\rfloor\), with height \(O_D(v^D H(P))\). Lengths at most one are immediate.
\end{proof}

\subsection{Shift correlations and Sarnak's conjecture}\label{sec:correlations}
On positive integers define a multiplicative function \(a\) by
\[
 a(2^k)=(-1)^k,\qquad a(m)=\chi(m)b(m)\quad(m\ \text{odd}).
\]
Thus \(|a|=1\) and \(a(p)=-1\) at every prime. Only the values at higher prime powers distinguish it from the Liouville function \(\lambda(m)=(-1)^{\Omega(m)}\), where \(\Omega\) counts prime factors with multiplicity. The following estimate includes the correlations conjectured by Chowla~\cite{Chowla}.

\begin{theorem}\label{th:chow}
Assume \LGR{} for all fixed twists of \(\one_{\Q(i)}\). Fix \(l\ge1\). Let \(h_1,\ldots,h_l\) be distinct integers in \([0,X]\) and take \(f_i\in\{\mu,\lambda,\mu^2\}\) with at least one \(f_i\ne\mu^2\). Then uniformly
\begin{equation}\label{eq:shiftvanish}
 \sum_{n\le X}\prod_{i=1}^l f_i(n+h_i)\ll_{l,\eps} X^{2/3+\eps}.
\end{equation}
\end{theorem}
\begin{proof}
Put \(I=\{i:f_i\ne\mu^2\}\) and \(F(T)=\prod_{i\in I}(T+h_i)\). First, for \(1\le q\le X\) and any \(c\bmod q\),
\begin{equation}\label{eq:signcorr}
 \sum_{\substack{n\le X\\n\equiv c\bmod q}}a(F(n))
 \ll_{l,\eps}(X/q)^{1/2}X^\eps .
\end{equation}
Partition by \(k_i=\nu_2(n+h_i)\) and the odd parts modulo \(4\), \(i\in I\). There are \(O_l((1+\log X)^l)\) choices, each giving at most one progression \(n=vt+c'\), where \(v=\lcm(q,2^{2+\max k_i})\le8qX\) and \(-v<c'\le0\). On this progression \(a(F(n))\) is a constant sign times
\[
 b\left(\prod_{i\in I}\frac{vt+c'+h_i}{2^{k_i}}\right).
\]
The argument is an integral polynomial in \(t\) of height \(X^{O_l(1)}\). Apply Lemma~\ref{lem:polysign} at length at most \(1+X/q\).

We now correct the local factors one prime power at a time. For each \(p\) put \(e_i(k)=\min(k,\nu_p(n+h_i))\) and
\[
 V_{p,k}(n)=\frac{\prod_i f_i(p^{e_i(k)})}{a(p^{\sum_{i\in I}e_i(k)})},
 \qquad D_{p^k}=V_{p,k}-V_{p,k-1}\quad(k\ge1).
\]
Since \(V_{p,0}=1\), telescoping gives
\[
 \prod_i f_i(n+h_i)=a(F(n))\sum_{d\ge1}D_d(n),\qquad
 D_d=\prod_{p^k\parallel d}D_{p^k}.
\]
Each \(D_{p^k}\) is bounded by \(2\) and supported on at most \(l\) classes modulo \(p^k\), namely \(n\equiv-h_i\bmod p^k\), on each of which it is constant. Moreover \(D_p=0\) unless \(p\mid Q:=\prod_{i<j}|h_i-h_j|\). Indeed, outside \(Q\) at most one shift is divisible by \(p\), and \(f_i(p)=a(p)^{\one_{i\in I}}\).

Thus the only relevant \(d\) belong to \(\mathcal D=\{d:p\parallel d\Rightarrow p\mid Q\}\). Each is of the form \(r u^2v^3\) with \(r\mid Q\), so
\(\#(\mathcal D\cap[1,Z])\ll \tau(Q)\sqrt Z\ll X^{o(1)}\sqrt Z\)
by summing \(v^{-3/2}\). The sum of the absolute values of \(D_d\) over a period is at most \((2l)^{\omega(d)}\). By~\eqref{eq:signcorr} the part with \(d\le X^{2/3}\) costs
\[
 \ll X^{1/2+o(1)}\sum_{\substack{d\in\mathcal D\\d\le X^{2/3}}}d^{-1/2}
 \ll X^{1/2+o(1)}.
\]
For each \(n\), \(D_d(n)\ne0\) requires \(d\mid L_n:=\lcm_i(n+h_i)\), whence \(\sum_d|D_d(n)|\le\tau(L_n)^2=X^{o(1)}\).
If such a \(d\) exceeds \(X^{2/3}\), multiply its exact prime powers in decreasing order until their product \(d'\) first exceeds \(X^{2/3}\). Then \(d'\in\mathcal D\) and \(d'\le2X^{4/3}\), since a single power divides some \(n+h_i\le2X\), and otherwise the last multiplier is at most \(X^{2/3}\). Assigning each power to one shift leaves at most \(l^{\omega(d')}\) classes modulo \(d'\). The remaining cost is therefore
\[
 \ll X^{o(1)}\sum_{\substack{d'\in\mathcal D\\X^{2/3}<d'\le 2X^{4/3}}}
 (X/d'+1)\ll X^{2/3+o(1)}.
\]
\end{proof}

Only the vanishing of the correlations at fixed distinct shifts is needed for the next consequence. For the pointwise conjecture and its relation to Chowla's conjecture, see~\cite[Conjecture~4 and Theorem~5]{Sarnak} and~\cite{EKLR}.

\begin{corollary}[Uniform Sarnak]\label{thm:sarnak}
Assume \LGR{} for the norm twists of \(\one_{\Q(i)}\). Let \(T\) be a continuous self-map of a compact metric space \(K\) with zero topological entropy.
For every \(\varphi\in C(K,\C)\) and \(u\in\{\mu,\lambda\}\),
\begin{equation}\label{eq:sarnak}
 \lim_{X\to\infty}\sup_{x\in K}
 \left|\frac1X\sum_{n\le X}u(n)\varphi(T^n x)\right|=0.
\end{equation}
\end{corollary}
\begin{proof}
It suffices to take \(\varphi\) real with \(\|\varphi\|_\infty\le1\).
For fixed \(\delta>0\), the vectors \((\varphi(T^jx))_{1\le j\le H}\), \(x\in K\), admit a \(\delta\)-net \(\mathcal C_H\subset[-1,1]^H\) in the supremum norm with \(\log|\mathcal C_H|=o_\delta(H)\).
Indeed, by uniform continuity we may use the image of a net of fixed small radius for the metric \(\max_{0\le j\le H}d(T^jx,T^jy)\) and apply the definition of zero entropy.

Put \(S_{\boldsymbol c}(n)=\sum_{j=1}^H c_ju(n+j)\) and \(M(n)=\max_{\boldsymbol c\in\mathcal C_H}|S_{\boldsymbol c}(n)|\).
Averaging over the first \(H\) translates and approximating the orbit segment at \(T^nx\) bounds the supremum in~\eqref{eq:sarnak} by
\(\delta+O(H/X)+(XH)^{-1}\sum_{n\le X}M(n)\).
For \(t>0\) multiply the inequalities \(e^{tv}\le\cosh t+v\sinh t\) with \(v=\pm c_ju(n+j)\) and a common sign. In the expansion all nonconstant terms have mean tending to zero by Theorem~\ref{th:chow}. Thus for fixed \(H,t\), Jensen's inequality gives
\[
 \exp\left(\frac tX\sum_{n\le X}M(n)\right)
 \le\sum_{\boldsymbol c\in\mathcal C_H}\sum_{\pm}\frac1X
                  \sum_{n\le X}e^{\pm t S_{\boldsymbol c}(n)}
 \le 2|\mathcal C_H|e^{Ht^2/2}+o(1),
\]
since \(\cosh t\le e^{t^2/2}\).
The limsup in~\eqref{eq:sarnak} is at most \(\delta+\log(2|\mathcal C_H|)/(tH)+t/2\).
Let \(H\to\infty\), then \(t,\delta\downarrow0\).
\end{proof}

\subsection{Polynomial values and large prime squares}\label{sec:polychowla}

For a fixed squarefree polynomial the passage from \(a\) to \(\lambda\) or \(\mu\) requires control of large prime squares. We state this additional hypothesis explicitly.

\begin{corollary}\label{cor:polychowla}
Assume \LGR{} for the norm twists of \(\one_{\Q(i)}\). Let \(P\in\Z[T]\) be primitive, nonconstant and squarefree over \(\Q\). Suppose that
\begin{equation}\label{eq:largesquare}
 \#\{n\le X:p^2\mid P(n)\ \text{for some prime }p>\sqrt X\}=o_P(X).
\end{equation}
Then for \(u=\lambda\) or \(\mu\),
\begin{equation}\label{eq:polychowla}
 \sum_{n\le X}'u(|P(n)|)=o_P(X).
\end{equation}
If every irreducible factor of \(P\) has degree at most three, the hypothesis on the norm twists alone suffices.
\end{corollary}
\begin{proof}
We omit the finitely many integers with \(P(n)=0\) throughout the proof. On the positive integers the pointwise quotient \(v=u/a\) is multiplicative, \(|v|\le1\) and \(v(p)=1\).
For fixed \(z,J\), the function
\[
 n\longmapsto \prod_{p\le z}v\bigl(p^{\min(\nu_p(P(n)),J)}\bigr)
\]
is periodic, with \(\nu_p(0)=\infty\).
Its product with \(a(|P(n)|)\) has mean zero. Indeed, discard \(2^k\mid P(n)\) temporarily and restrict to a fixed sign of \(P(n)\) and a residue class modulo \(2^{k+2}\) with \(\nu_2(P(n))=j<k\). On this class \(a(|P(n)|)\) is a constant sign times \(b(P(n)/2^j)\), since the odd part is fixed modulo \(4\) up to sign. After substitution of the progression the quotient is an integral polynomial. Split further by the period and apply Lemma~\ref{lem:polysign}. The sign of \(P(n)\) stabilizes for large \(n\). The discarded upper density is \(\rho_P(2^k)/2^k\to0\).
For fixed \(z\), removing the cap \(J\) costs an upper density at most
\(\sum_{p\le z}\rho_P(p^J)/p^J\), tending to zero as \(J\to\infty\) by continuity from above of Haar measure, since \(P\) has only finitely many zeros in each \(\Z_p\).

The remaining factors can differ from \(1\) only when \(p^2\mid P(n)\) for some \(p>z\).
For \(z\) sufficiently large, Hensel's lemma bounds the number of such \(n\) with \(z<p\le\sqrt X\) by
\[
 \ll_P\sum_{z<p\le\sqrt X}(X/p^2+1)\ll_P X/z+\sqrt X .
\]
Use~\eqref{eq:largesquare} for the remaining primes and let \(z\to\infty\).
For all sufficiently large \(p\), the pairwise resultants exclude a common root of two distinct irreducible factors modulo \(p\). Thus \(p^2\mid P(n)\) forces \(p^2\) to divide a single factor at \(n\). For irreducible factors of degree at most three, Hooley's squarefree sieve~\cite{HooleyPower} gives~\eqref{eq:largesquare}. See also~\cite[Theorem~2.4 and Conjecture~2.2]{Desjardins}, with the numbering of the preprint and \(h=1\).
\end{proof}

Under the same assumption on the twists, this gives, for example, \(\sum_{n\le X}\lambda(n^2+1)=o(X)\).

\appendix
\addtocontents{toc}{\protect\tocbackmatter}
\makeatletter
\def\@seccntformat#1{\csname cn@prefix@#1\endcsname\csname the#1\endcsname\quad}
\def\cn@prefix@section{Appendix~}
% Keep both appendices and the two unnumbered sections outside Part II.
\def\toclevel@section{0}
\makeatother
\section{Mean-square estimates over coefficients and translations}\label{sec:meansquare}
We extend the mean-square estimate of~\cite[Theorem~B.1]{ZZW} to arbitrary bounded prime
weights and improve its dependence on the coefficient height \(H=X^B\) for \(B>1\).
We also average over translations of a single polynomial. Both estimates are unconditional.

For \(H\ge1\) let \(\mathcal F_d(H)\) be the set of primitive integral polynomials of degree \(d\) with coefficient height at most \(H\), endowed with the uniform measure. Let \(\alpha\) be a multiplicative function satisfying \(|\alpha(p)|\le D\), \(D\ge1\), with \(\alpha(1)=1\). For \(\sigma>0\) use the convention of~\eqref{eq:up}. Set \(v_{0,s}(0)=0\) and put
\[
 v_{q,s}(m)=\prod_{p\mid\gcd(q,m)}(1-\alpha(p)p^{-s})
       \qquad ((q,m)\ne(0,0)).
\]
For any \(P\in\mathcal P\) write
\[
 \mathcal E_X(P;s)=(A_X v_{0,s})(P)-\prod_p(A_pv_{p,s})(P),\qquad
 (A_pv_{p,s})(P)=1-\alpha(p)\rho_P(p)p^{-1-s}.
\]
Taking \(\alpha(p)=1\) recovers \(\Phi_s\). For \(\alpha(p)=\rho_Q(p)\), with \(Q\) primitive of degree at most \(D\), the finite mean is
\(Z_X(P,Q;s)=X^{-1}\sum_{n\le X}'\prod_{p\mid P(n)}(1-\rho_Q(p)p^{-s})\)
in the notation of~\cite{ZZW}. The prime omits zeros of \(P\).

\begin{theorem}\label{th:meansquare}
\resultbookmark{Averages over polynomial coefficients}{lgr.coefficients}%
Let \(d\ge2,\ H=X^B,\ B\ge1,\ 0<\sigma_0\le1/2\). Put
\[
 \lambda=\min\{B(d+1),B+d+1\},\qquad
 \theta=\min\left\{\tfrac12+\sigma_0,\ \tfrac{\lambda\sigma_0}{2},\
                    \sigma_0+\frac{B(d+1)-2}{2d}\right\}.
\]
Uniformly in \(\alpha\) as above,
\begin{equation}\label{eq:meansquare}
 \sup_{\re s\ge\sigma_0}
 \left(\mean{P}{\mathcal F_d(H)}|\mathcal E_X(P;s)|^2\right)^{1/2}
 \ll_{d,D,B,\sigma_0,\eps}X^{-\theta+\eps}.
\end{equation}
\end{theorem}

In particular \(\theta>1/2\) precisely when \(\sigma_0>1/\lambda\). Indeed if \(B(d+1)<d+2\), then \(\lambda<d+2\le2d\) and the third term imposes only \(\sigma_0>(d+2-B(d+1))/(2d)\le1/(2d)\).

For root counts, the second term in~\cite[Theorem~B.1]{ZZW} used \(B+d\) in place of
\(\lambda=B+d+\min\{d(B-1),1\}\). For \(d=B=2\), the sufficient condition for
\(\theta>1/2\) thus improves from \(\sigma_0>1/4\) to \(\sigma_0>1/5\).

Fix \(\alpha\). Under any law with \(P_X\) uniform on \(\mathcal F_d(X^B)\) at each \(X\), almost surely
\[
 \sum_{X\ge2}\sup_{s\in\mathcal K}|\mathcal E_X(P_X;s)|^2<\infty
 \quad\text{for every compact }\mathcal K\subset\{\re s>1/\lambda\}.
\]
Indeed choose \(1/\lambda<\sigma_0<\min(1/2,\inf_{\mathcal K}\re s)\). The submean inequality bounds each supremum by a constant times the integral of \(|\mathcal E_X|^2\) over a fixed compact neighbourhood in \(\re s\ge\sigma_0\). The functions are holomorphic there by absolute convergence. Take expectations, use~\eqref{eq:meansquare} and sum. A countable compact exhaustion gives the simultaneous assertion. No independence is needed. In~\eqref{eq:defmean} summability is required for every family of polynomial growth.

With the majorant used below, only pairs of frequencies at distance at most \(1/(10H)\) contribute to the second moment. For distinct frequencies the following lemma turns this proximity into two divisibility conditions on a polynomial of small height.
Write \(e(t)=\exp(2\pi it)\). Denote by \(\|\boldsymbol x\|\) the maximum of the distances of the coordinates to the nearest integer, and put \(\boldsymbol v(t)=(1,t,\ldots,t^d)\).

\begin{lemma}\label{lem:close}
Let \(Q,H\ge1\), and let \(q_i,v_i\) be integers with \(Q\le q_i<2Q\) for \(i=1,2\). On
\(\Z/q_1\Z\times\Z/q_2\Z\) define
\[
 \Psi(a_1,a_2)=\frac{a_1}{q_1}\boldsymbol v(v_1)-
               \frac{a_2}{q_2}\boldsymbol v(v_2)\pmod{\Z^{d+1}} .
\]
For a sufficiently large constant \(C_d\) put \(K=C_d(Q^2/H)^{1/d}\). If \(K\le H\), then
\begin{align*}
 &\#\{\boldsymbol a:0<\|\Psi(\boldsymbol a)\|\le1/(10H)\}\\
 &\quad\ll_d\#\{0\ne P\in\Z[T]:\deg P\le d,\ H(P)\le K,\
                                   q_i\mid P(v_i)\ (i=1,2)\}.
\end{align*}
\end{lemma}
\begin{proof}
Let \(S=\{\boldsymbol a:\|\Psi(\boldsymbol a)\|\le1/(10H)\}\) and
\(\delta=\max_S\|\Psi\|\). If \(\delta=0\) there is nothing to prove. Otherwise
\(1/(4Q^2)<1/(q_1q_2)\le\delta\), so \(K\ge1\).
Choose \(\boldsymbol a_*\) attaining the maximum.
The translates \(S+3j\boldsymbol a_*\), \(0\le j\le H/(6K)\), are disjoint.
Indeed, their images lie in \(\|\Psi\|\le(1+H/(2K))\delta\le1/(5K)\).
In a coordinate attaining the maximum the intervals have radius \(\delta\) and centres spaced by \(3\delta\). Their lifts about zero all lie in \([-1/(5K),1/(5K)]\), so reduction modulo one preserves disjointness.

Let \(\mathcal C\) be the box of integral polynomials of degree at most \(d\) with coefficients in \([0,K]\).
For \(\boldsymbol a\) in these translates,
\[
 \left|\sum_{P\in\mathcal C}e\left(\frac{a_1P(v_1)}{q_1}-\frac{a_2P(v_2)}{q_2}\right)\right|\gg_d\#\mathcal C ,
\]
since the sum factors into \(d+1\) geometric sums, whose terms in each factor lie on an arc of length at most \(2\pi/5\).
Squaring and summing over all \(\boldsymbol a\) gives by orthogonality
\[
 \frac HK\#S\,(\#\mathcal C)^2
 \ll_d q_1q_2\#\{P,R\in\mathcal C:q_i\mid(P-R)(v_i)\ (i=1,2)\}
 \le q_1q_2\#\mathcal C\,(1+\mathcal N),
\]
where \(\mathcal N\) counts the nonzero polynomials in the statement.
Since \(K^d=C_d^d Q^2/H\), we get \(\#S\ll_d C_d^{-d}(1+\mathcal N)\).
As \(0\in S\), taking \(C_d\) large absorbs the zero polynomial.
\end{proof}

\begin{proof}[Proof of Theorem~\ref{th:meansquare}]
Take \(X\) integral. Write \(\|\cdot\|_2\) for the root mean square on \(\mathcal F_d(H)\).
M\"obius inversion gives \(\#\mathcal F_d(H)\asymp_d H^{d+1}\).
We shall use the same root count twice. For an integer \(v\ge1\) and \(L\ge1\),
\[
 \#\{0\ne P\in\Z[T]:\deg P\le d,\ H(P)\le L,\ P(v)=0\}\ll_d(L/v)^d .
\]
Indeed \(v\le L\), since after removal of a power of \(T\) the root divides the nonzero constant term. The equation fixes each of the first \(d\) coefficients modulo \(v\) once the preceding ones have been chosen, and determines the last coefficient exactly.

Work on \(I=[N,2N)\cap[1,X]\cap\Z\), \(N=1,2,4,\ldots\).
Put \(Y=c_d\min(H^{(d+1)/2},H^{1/2}N^{(d+1)/2})\), with \(c_d>0\) so small that \(K\le H\) whenever \(Q\le Y\).
For \(\sigma\ge\sigma_0\) expand
\[
 W_Y(m)=\sum_{\substack{l\le Y\\l\mid m}}\frac{\mu(l)\alpha(l)}{l^s}
 =\sum_{q\le Y}b_q\sum_{a\bmod q}^{*}e(am/q),\qquad
 b_q=\sum_{\substack{l\le Y\\q\mid l}}\frac{\mu(l)\alpha(l)}{l^{1+s}} .
\]
We have grouped the additive characters modulo \(l\) by their reduced denominators, and the star restricts \(a\) to units. We have \(|b_q|\le q^{-1-\sigma_0}X^{o(1)}\).
For \(X\) large enough that \(Y\ge1\), the tail of the expanded local product is bounded by \(\sum_{l>Y}|\mu(l)|(dD)^{\omega(l)}l^{-1-\sigma_0}\ll Y^{-\sigma_0}X^{o(1)}\). At each nonzero \(P(n)\) the same bound follows from \(|P(n)|\ll_d HN^d\) and the divisor bound. At zeros put \(Z_P=\#\{n\in I:P(n)=0\}\). By the root count with \(L=H\),
\[
 \E Z_P^2\le d\E Z_P\ll_d\sum_{n\in I}\frac1{Hn^d}\ll_d\frac1{HN^{d-1}} .
\]
Thus the zeros together cost
\[
 |W_Y(0)|\,\|Z_P\|_2
 \ll\frac{Y^{1-\sigma_0}X^{o(1)}}{\sqrt{HN^{d-1}}}
 \ll NY^{-\sigma_0}X^{o(1)} .
\]
This last bound therefore covers all truncation errors on \(I\). The truncated local mean is
\[
 \sum_{l\le Y}\frac{\mu(l)\alpha(l)\rho_P(l)}{l^{1+s}}
 =\sum_{q\le Y} b_q\sum_{a\bmod q}^{*}\frac1q\sum_{v\bmod q} e(aP(v)/q),
\]
by averaging the two expansions of \(W_Y(P(n))\) over a common period.
Subtracting the complete-period mean of each character of reduced denominator \(q\) replaces the number of visits to \(v\bmod q\) by
\(w_q(v)=\#\{n\in I:n\equiv v\bmod q\}-|I|/q\).
The term \(q=1\) cancels. Up to this error, the contribution of \(I\) to \(X\mathcal E_X\) is therefore the sum over \(Q=2,4,\ldots\), \(Q\le Y\), of
\[
 U_Q=\sum_{\substack{Q\le q<2Q\\ q\le Y}}b_q
 \sum_{v\bmod q}w_q(v)\sum_{a\bmod q}^{*}e(aP(v)/q).
\]
Put \(J=\min(N,Q)\). We claim
\begin{equation}\label{eq:block}
 \|U_Q\|_2\ll Q^{-\sigma_0}X^{o(1)}
   \left(\sqrt J+J\sqrt{K/H}+\frac{Q}{\sqrt{HN^{d-1}}}\right).
\end{equation}
Choose \(V(t)=C(\sin(\pi t/10)/(\pi t/10))^2\) with \(V\ge1\) on \([-1,1]\).
Up to a constant factor we may majorize the mean square by summing \(|U_Q|^2\) over all integral coefficient vectors \((a_0,\ldots,a_d)\) of \(P(T)=\sum_{j=0}^d a_jT^j\) with weight \(H^{-d-1}\prod_{j=0}^d V(a_j/H)\).
The advantage is that \(\widehat V\) is supported on \([-1/10,1/10]\). By Poisson summation,
\[
 H^{-1}\sum_{m\in\Z}V(m/H)e(m\alpha)\ll\one_{\|\alpha\|\le1/(10H)}.
\]
Hence in the expanded square only terms with \(\|\Psi(\boldsymbol a)\|\le1/(10H)\) need be counted. Each is bounded in modulus by a constant times \(|b_{q_1}b_{q_2}w_{q_1}(v_1)w_{q_2}(v_2)|\).

If \(\Psi=0\), comparison of the first two coordinates, the fractions being reduced, gives \(q_1=q_2=q,\ a_1=a_2,\ v_1\equiv v_2\bmod q\).
Also \(\sum_v |w_q(v)|^2=r(1-r/q)\), where \(r\) is the remainder on division of \(|I|\) by \(q\). Thus these terms contribute at most
\[
 \sum_{q\asymp Q}|b_q|^2\ve(q)\sum_{v\bmod q}|w_q(v)|^2
 \ll Q^{-2\sigma_0}JX^{o(1)} .
\]

For \(0<\|\Psi\|\le1/(10H)\) drop the coprimality restrictions and apply Lemma~\ref{lem:close}. We may suppose \(K\ge1\).
Take the representatives \(N\le v<N+q\), so that
\[
 |w_q(v)|\le\one_{v\in I}+J/Q .
\]
For \(Q\le N\) this follows from \(|w_q(v)|\le1\), and for \(Q>N\) the representatives contain \(I\).
For each nonzero polynomial \(P\) in the lemma put
\[
 L(P)=\sum_{Q\le q<2Q}\ \sum_{\substack{v\bmod q\\q\mid P(v)}}|w_q(v)|.
\]
The representatives with \(P(v)\ne0\) contribute at most
\[
 \sum_{\substack{N\le v<N+2Q\\P(v)\ne0}}
       (\one_{v\in I}+J/Q)\tau(|P(v)|)\ll JX^{o(1)} .
\]
The at most \(d\) roots contribute \(O_d(Q)\), and the number of polynomials having such a root is \(\ll_d\sum_{v\ge N}(K/v)^d\ll_d K^d/N^{d-1}\), by the same root count with \(L=K\).
Hence the contribution from nonzero frequencies is at most
\begin{align*}
 Q^{-2-2\sigma_0}X^{o(1)}\sum_P L(P)^2
 &\ll Q^{-2-2\sigma_0}X^{o(1)}
     \left(J^2K^{d+1}+Q^2K^d/N^{d-1}\right)\\
 &\ll Q^{-2\sigma_0}X^{o(1)}
     \left(J^2K/H+Q^2/(HN^{d-1})\right).
\end{align*}
This proves~\eqref{eq:block}.

The first term in~\eqref{eq:block}, apart from \(X^{o(1)}\), is at most \(X^{1/2-\sigma_0}\).
The second is proportional to \(\min(N,Q)Q^{1/d-\sigma_0}\) as a function of \(Q\), so it is bounded by the larger of its values at \(Q=Y,N\). Since \(K\le H\) at \(Q=Y\), this gives
\[
 Q^{-\sigma_0}J\sqrt{K/H}\ll NY^{-\sigma_0}
    +X^{1+1/d-\sigma_0}H^{-(d+1)/(2d)} .
\]
The last term in~\eqref{eq:block} is \(\ll NY^{-\sigma_0}X^{o(1)}\), since \(Q\le Y\le\sqrt{HN^{d+1}}\). Finally
\[
 NY^{-\sigma_0}\ll
 NH^{-(d+1)\sigma_0/2}+H^{-\sigma_0/2}N^{1-(d+1)\sigma_0/2}
 \ll X^{\max(0,1-\lambda\sigma_0/2)} .
\]
Sum the norms of all blocks and divide by \(X\) to obtain~\eqref{eq:meansquare}.
\end{proof}

% A single family of translates at the zero ideal.
We now average over translations, keeping all the local means fixed.

\begin{proposition}[Averages over translations]\label{prop:translate-average}
\resultbookmark{Averages over translations}{lgr.translate}%
Fix \(A>0\), \(B\ge1\) and \(0<\sigma_0\le1/2\).
Write \(P_b(T)=P(T+b)\). For large \(X\), uniformly in
\(P\in\mathcal P_X(A)\), \(|\alpha(p)|\le D\) and integers \(X\le L\le X^B\),
\begin{equation}\label{eq:translate-average}
 \sup_{\re s\ge\sigma_0}
 \left(\frac1L\sum_{b=1}^L|\mathcal E_X(P_b;s)|^2\right)^{1/2}
 \ll_{A,B,D,\sigma_0,\eps}
 X^\eps\bigl(X^{-1/2-\sigma_0}+(XL)^{-\sigma_0/2}\bigr).
\end{equation}
The polynomial may have nontrivial content and integral zeros.
\end{proposition}

\begin{proof}
Constant polynomials give zero error. Write \(P=hR\) with \(h>0\)
and \(R\) primitive. Factor \(v_{0,s}(h)\) out of both means and
set \(\alpha(p)=0\) for \(p\mid h\) in the remaining products.
Since \(|v_{0,s}(h)|\le(1+D)^{\omega(h)}=X^{o(1)}\), we may assume
\(P\) primitive. Write \(\|\cdot\|_2\) for the root mean square over
\(1\le b\le L\).

Use \(W_Y(m)=\sum_{d\le Y,\,d\mid m}\mu(d)\alpha(d)d^{-s}\) with
\(Y=\sqrt{XL}\). At a nonzero value \(P(n+b)\), truncation costs
\(O(Y^{-\sigma_0}X^{o(1)})\) by the divisor bound, since
\(|P(n+b)|\le X^{O_{A,B}(1)}\). The same estimate holds for the
tail of the local mean by \(\rho_P(d)\le(\deg P)^{\omega(d)}\)
for squarefree \(d\). Let \(Z_b\) count the zeros among
\(P(1+b),\ldots,P(X+b)\). Each integral root occurs for at most
\(X\) shifts and \(Z_b\le\deg P\). Hence replacing \(v_{0,s}(0)=0\)
by \(W_Y(0)\) costs at most
\[
 X^{-1}|W_Y(0)|\,\|Z_b\|_2
 \ll X^{-1}Y^{1-\sigma_0}X^{o(1)}\sqrt{X/L}
 =Y^{-\sigma_0}X^{o(1)} .
\]

Put \(S_X(\xi)=\sum_{n=1}^Xe(n\xi)\). Expand the congruences
\(n+b\equiv v\bmod d\) for the roots \(v\) of \(P\) modulo \(d\).
The constant term cancels the truncated local mean, since
\(\rho_{P_b}(d)=\rho_P(d)\). After reducing fractions, the coefficient
of \(e(ab/q)\), for \(2\le q\le Y\) and \((a,q)=1\), is
\[
 C_{a/q}=\frac{S_X(a/q)}{X}
    \sum_{\substack{d\le Y\\q\mid d}}\frac{\mu(d)\alpha(d)}{d^{1+s}}
    \sum_{\substack{v\bmod d\\d\mid P(v)}}e(-av/q),
 \qquad
 |C_{a/q}|\ll X^{-1+o(1)}q^{-1-\sigma_0}|S_X(a/q)|.
\]
The bound follows by writing \(d=qj\) and summing \(j^{-1-\sigma_0}\).

Let \(F_Q(b)\) collect the terms with \(Q\le q<2Q\), \(q\le Y\).
The reduced fractions have spacing at least \(1/(4Q^2)\) modulo one.
At a nonzero difference \(\xi\) the normalized geometric sum is bounded
by \(\min(1,(2L\|\xi\|)^{-1})\). Summing by distance bounds each absolute
row sum in the expanded square by \(O(1+Q^2\log(2Q)/L)\).
For \(r=X\bmod q\), orthogonality gives
\(\sum_{a=1}^{q-1}|S_X(a/q)|^2=r(q-r)\le q\min(q,X)\).
Thus, using \(2|zz'|\le |z|^2+|z'|^2\) for the cross terms,
\[
 \|F_Q\|_2
 \ll X^{-1+o(1)}Q^{-\sigma_0}\sqrt{\min(Q,X)}
       \left(1+\frac{Q}{\sqrt L}\right).
\]
The first term is largest at \(Q=X\), and the second is at most
\(X^{o(1)}Y^{1-\sigma_0}/\sqrt{XL}\). Sum over dyadic \(Q\) to
obtain~\eqref{eq:translate-average}.
\end{proof}

Fix \(\alpha\), a family \((P_X)\) of polynomial growth and \(B>1\).
Let \(b_X\) be uniform on \(1,\ldots,\lfloor X^B\rfloor\) at each \(X\).
Then almost surely
\[
 \sum_{X\ge2}\sup_{s\in\mathcal K}
 |\mathcal E_X(P_X(T+b_X);s)|^2<\infty
 \quad\text{for every compact }\mathcal K\subset\{\re s>1/(B+1)\}.
\]
Indeed, take \(1/(B+1)<\sigma_0<\min(1/2,\inf_{\mathcal K}\re s)\).
The bound in~\eqref{eq:translate-average} is square summable for small
\(\eps\), so the submean argument after Theorem~\ref{th:meansquare}
applies. No independence is needed. The exceptional set may depend on
\((P_X)\). For \(B=2\) and \(\alpha(p)=1\) this gives \(w>5/6\) for
the norm characters of \(\Q\).

\section{Comparison with LGA and~stability~under~local~perturbations}
\label{sec:lga-comparison}

For a primitive nonconstant \(Q\in\Z[T]\), let \(\mathcal A_Q\) be as in
Section~\ref{sec:algebra}. Consider the two local coefficients
\[
 a_Q(p;s)=\rho_Q(p)p^{-s},\qquad
 b_Q(p;s)=\sqrt p\,\bigl(1-\zeta_{\mathcal A_Q,p}(1/2+s)^{-1}\bigr).
\]
For a system \(u(p;s)\) of local coefficients, put \(V_u(0)=0\) and
\(V_u(m)=\prod_{p\mid m}(1-u(p;s))\) for \(m\ne0\). Write
\[
 E_X(P;u)=(A_XV_u)(P)-\prod_p\left(1-\frac{\rho_P(p)u(p;s)}p\right).
\]
Whenever the product converges, this defines the error for \(u\).
For \(u=a_Q\) the finite mean is \(Z_X(P,Q;s)\) of Appendix~\ref{sec:meansquare}
and the error is that of~\cite[(H)]{ZZW}. For \(u=b_Q\) we use the local
zeta factor of \(\mathcal A_Q\).

The local--global averaging conjecture~\cite[Conjecture~1.1]{ZZW} asserts that
\begin{equation*}\tag{LGA}\label{eq:lga}
 \bigl|Z_X(P,Q;s)-Z_X(Q,P;s)\bigr|
 \ll_{D,B,\mathcal K,\eps} X^{-1/2+\eps}
 \qquad(s\in\mathcal K)
\end{equation*}
for every fixed \(D,B\ge1\), \(\eps>0\) and compact \(\mathcal K\subset\{\re s>0\}\),
uniformly for nonconstant primitive \(P,Q\in\Z[T]\) coprime in \(\Q[T]\),
of degrees at most \(D\) and heights at most \(X^B\).

\begin{proposition}\label{prop:lga-comparison}
\resultbookmark{The two-polynomial conjecture and norm characters}{lgr.comparison}%
The interchange estimate~\eqref{eq:lga} is equivalent to
\begin{equation}\label{eq:etale-square}
 \sum_{X\ge2}|E_X(P_X;b_{Q_X})|^2<\infty
 \qquad\text{for every fixed }s\text{ with }\re s>0
\end{equation}
for every pair of nonconstant polynomial families of polynomial growth
with \(Q_X\) primitive. The polynomial \(P_X\) need not be primitive.

For a fixed primitive irreducible \(Q\) defining \(K=\Q[T]/(Q)\),
\LGR{} for all norm characters of \(K\) is equivalent to
\[
 E_X(P;a_Q)\ll_{Q,D,B,\mathcal K,\eps}X^{-1/2+\eps}
 \qquad (s\in\mathcal K)
\]
for all nonconstant \(P\) of degree at most \(D\) and height at most
\(X^B\), including imprimitive \(P\), and every compact
\(\mathcal K\subset\{\re s>0\}\).
In particular, \eqref{eq:lga} implies \LGR{} for all norm characters of every number field.
\end{proposition}

\begin{proof}
All estimates are uniform for nonconstant polynomials of degree at most
\(D\) and height at most \(X^B\), for every fixed \(D,B\ge1\).
We first take \(Q\) variable. By~\cite[Theorem~1.3]{ZZW}, \eqref{eq:lga} is equivalent
to the locally uniform bound
\begin{equation}\label{eq:pair-bound}
 E_X(P;u)\ll_\eps X^{-1/2+\eps}\qquad(\re s>0)
\end{equation}
for \(u=a_Q\) and primitive \(P,Q\), without a coprimality condition.
We extend this to arbitrary \(P=hP_0\), with \(h>0\) its content.
Write \(e=\deg Q\), let \(l\) be its leading coefficient, and put
\[
 M=\prod_{p\mid h}p^{\ord_p(l)},\qquad
 R=M\prod_{p\mid h}p,\qquad Q_*(T)=\frac{R^e}{M}Q(T+1/R).
\]
At \(p\mid h\) the leading term contributes \((l/M)(RT+1)^e\)
and all lower terms vanish modulo \(p\). Thus \(Q_*\) is integral,
primitive and has no root there. At every other prime it has the same
root count as \(Q\). Its height is polynomially bounded since
\(R\le |l|h\). Consequently
\(E_X(P;a_Q)=V_{a_Q}(h)E_X(P_0;a_{Q_*})\), and the extra factor is
\(X^{o(1)}\). This step uses the freedom to vary \(Q\).

\smallskip\noindent\emph{Changing the local coefficients.}
We show that~\eqref{eq:pair-bound} for either choice, with arbitrary
\(P\), implies it for the other. This argument also works with \(Q\)
fixed. Call the source coefficient \(u\) and the target \(v\).
Both are \(O_D(p^{-\sigma})\), where \(\sigma=\re s>0\), and by
\eqref{eq:frob} their difference is
\(O_D(p^{-1/2-2\sigma})\) outside the primes dividing the leading
coefficient or the discriminant of \(Q^\flat\).
These exceptional primes have product \(X^{O(1)}\) by the usual
factor height bound. Work on the boundary of a rectangle enclosing
\(\mathcal K\) in \(\sigma\ge\delta>0\), avoiding zeros of
\(1-u(p;s)\). This can be done uniformly: only finitely many small
primes matter, with finitely many possible local polynomials at bounded
degree. The maximum modulus principle then gives the bound inside.

Write again \(P=hP_0\). Set \(v'(p;s)=0\) at \(p\mid h\) and
\(v'=v\) elsewhere, so that
\(E_X(P;v)=V_v(h)E_X(P_0;v')\).
Let \(S\) be the product of the exceptional primes and the primes
dividing \(h\), each counted once. Define \(k\) multiplicatively on
squarefree integers by
\[
 k(p)=\frac{u(p;s)-v'(p;s)}{1-u(p;s)},\qquad
 V_{v'}(m)=V_u(m)\sum_{d\mid m}\mu^2(d)k(d)\quad(m\ne0).
\]
For squarefree \(d=br\), \(b\mid S\), \((r,S)=1\), we have
\(|k(d)|\le C^{\omega(d)}r^{-1/2-2\delta}\).
Truncating at \(r\le X\) costs \(O(X^{-1/2+o(1)})\) in either
normalized mean. For the finite mean this follows from the divisor
bound. For the local product, view it as the Haar mean over
\(\widehat{\Z}\). In absolute value the contribution with
\(d\mid P_0\), before multiplication by \(k(d)\), is at most
\[
 \frac{\rho_{P_0}(d)}d C^{\omega(d)}
 \prod_{p\nmid d}(1+O_D(p^{-1-\delta})).
\]
Indeed the local factors are independent and \(P_0\) is primitive.
Since \(\rho_{P_0}(d)\le D^{\omega(d)}\), the resulting tail is
\[
 \ll\sum_{b\mid S}\frac{C_1^{\omega(b)}}b
       \sum_{r>X}\frac{C_1^{\omega(r)}}{r^{3/2+2\delta}}
 \ll X^{-1/2+o(1)} ,
\]
using \(S\le X^{O(1)}\).

For \(r\le X\) impose \(d\mid P_0(n)\) one root class at a time.
Writing \(n=dt+j\), with \(-d<j\le0\), the polynomial
\(P_0(dT+j)\) has height \(X^{O(1)}\) and may
have content. On a class of length \(L\le 1+X/d\), the unnormalized
error is \(O_\eps((1+\sqrt{X/d})X^\eps)\), including the replacement
of \(L\) by \(X/d\) in the main term. Indeed for \(L\ge X^\eps\)
enlarge the height exponent in~\eqref{eq:pair-bound}, and for shorter
classes use the divisor bound and the \(X^{o(1)}\) bound for the local
mean obtained by separating the content. The main terms are exactly the
Haar integrals on the root classes. Thus the total unnormalized error
is at most
\[
 X^{o(1)}\sum_{b\mid S}\sum_{r\le X}
 r^{-1/2}\bigl(1+\sqrt{X/(br)}\bigr)\ll X^{1/2+o(1)} .
\]
This proves the change of coefficients in both directions.

\smallskip\noindent\emph{Square summability.}
For \(u=b_Q\),~\eqref{eq:pair-bound} implies~\eqref{eq:etale-square}.
Indeed on \(\sigma=3\) the divisor expansion gives \(E_X\ll X^{-1}\)
uniformly, since the discrepancy at modulus \(d\) is at most \(d+D\)
and the squarefree coefficients are bounded by \(C_D^{\omega(d)}d^{-3}\).
Interpolate by Lemma~\ref{lem:strip} between any fixed
\(0<\sigma_0<3\) and \(3\) to gain a positive power over \(X^{-1/2}\)
at each interior point. The same elementary estimate works to the right
of \(3\). Conversely, apply the proof of Lemma~\ref{lem:tail} to the
finite families of pairs \((P,Q)\), translating only \(P\) and holding
\(Q\) fixed in~\eqref{eq:cut}. This gives \(o(X^{-1/2})\) uniformly
over the pairs at each fixed \(s\). Lemma~\ref{lem:strip} between
any two positive real parts yields~\eqref{eq:pair-bound} locally
uniformly. The polynomial growth bound on both strips follows from
the divisor bound and absolute convergence after separating the content.

For fixed irreducible \(Q\), \(b_Q=c_{\one_K,s}\).
The change of coefficients and the square summability argument apply
unchanged for this fixed \(Q\), since the estimate for \(a_Q\) in that assertion
already includes imprimitive \(P\). The twist identity~\eqref{eq:twist} now gives the second
assertion. Every number field has such a defining polynomial.
\end{proof}

Condition~\eqref{eq:etale-square} allows products of fields and requires
uniformity as the algebra varies. Conjecture~\ref{conj:lgr} fixes a
single cuspidal representation. The proposition leaves open the relation
between the two conjectures in their full generality.

% Stability for fixed systems of local coefficients.
\begin{proposition}[Stability of the error estimate]\label{prop:local-perturbation}
\resultbookmark{Stability of the error estimate}{lgr.stability}%
For each prime \(p\), let \(u(p;s)\) and \(v(p;s)\) be polynomials
in \(p^{-s}\) of uniformly bounded degree, with zero constant term and
coefficients \(O_\eta(p^\eta)\) for every \(\eta>0\). Fix the two
systems independently of \(X\). If
\begin{equation}\label{eq:perturbation}
 \sup_{s\in\mathcal K}|u(p;s)-v(p;s)|
 \ll_{\mathcal K,\eta}p^{-1/2+\eta}
 \qquad\bigl(\eta>0,\ \mathcal K\subset\{\re s>0\}\ \text{compact}\bigr),
\end{equation}
then~\eqref{eq:pair-bound} for \(u\) is equivalent to the same estimate
for \(v\). Here \(P\) ranges over all nonconstant polynomials of bounded
degree and polynomially bounded height, including imprimitive ones.
For either system the estimate is equivalent to square summability of
the errors for every family of polynomial growth at each fixed \(s\)
with \(\re s>0\). The exponent \(1/2\) in~\eqref{eq:perturbation}
is optimal in this class.
\end{proposition}

\begin{proof}
Assume~\eqref{eq:pair-bound} for \(u\). Both weights are
\(O_\delta(p^{-\delta/2})\) on \(\re s\ge\delta>0\). Thus the products
converge normally for fixed \(P\), and only finitely many primes matter
when choosing the rectangle in Proposition~\ref{prop:lga-comparison}
to avoid zeros of \(1-u(p;s)\) on its boundary.

On this boundary use the same \(P=hP_0\), \(v'\) and \(k\) as in that
proof, now with \(S=\prod_{p\mid h}p\). For squarefree \(d=br\),
\(b\mid S\), \((r,S)=1\), condition~\eqref{eq:perturbation} gives
\(|k(br)|\ll_\eta C^{\omega(b)}r^{-1/2+\eta}\) for every \(\eta>0\),
by absorbing the factors \(C_\eta^{\omega(r)}\) into an arbitrarily
small power of \(r\). For \(r\le X\) the extra \(r^\eta\) costs at
most \(X^\eta\) in the sum over root classes. In the finite tail
\(r>X\) it costs at most \(X^{O(\eta)}\), since \(r\) divides a
nonzero value of \(P_0\) of polynomial size. The local tail is
\[
 \ll_\eta\sum_{b\mid S}\frac{C_1^{\omega(b)}}b
             \sum_{r>X}\frac{C_1^{\omega(r)}}{r^{3/2-\eta}}
 \ll_\eta X^{-1/2+2\eta}\qquad(0<\eta<1/8).
\]
Here \(S\le X^{O(1)}\) and \(C_1\) is fixed. Taking \(\eta\) sufficiently
small and applying the maximum modulus principle gives~\eqref{eq:pair-bound}
for \(v\). The converse follows by symmetry.

For both weights the strip and tail arguments of Proposition~\ref{prop:lga-comparison}
apply. Separating the content gives polynomial growth in \(X\) on closed
strips in \(\re s>0\). On \(\re s\ge3\) the divisor coefficients are
\(O_\eta(d^{-3+\eta})\), giving \(E_X\ll X^{-1}\).

For sharpness take \(u=0\), \(v(p;s)=-p^{-\vartheta-s}\) with
\(0\le\vartheta<1/2\). These weights satisfy~\eqref{eq:perturbation}
with \(1/2\) replaced by \(\vartheta\). The error for \(u\) is
\(O(\deg(P)/X)\). For real \(0<s\le1/2-\vartheta\) put \(a=s+\vartheta\).
The positive divisor expansion at \(P=T\) gives
\[
 -E_X(T;v)=\frac1X\sum_{d\le X}\frac{\mu^2(d)}{d^a}\{X/d\}
             +\sum_{d>X}\frac{\mu^2(d)}{d^{1+a}}
          \gg X^{-a},
\]
by the squarefree integers in \((X,2X]\). Thus square summability fails
for \(a\le1/2\), and~\eqref{eq:pair-bound} fails for \(a<1/2\).
This example concerns general local weights only.
\end{proof}

\smallskip\noindent\emph{The linear term of the inverse Euler factor.}\quad
Write \(c_{\pi,s}(p)=\sum_{j=1}^{d_\pi}b_j(p)p^{-js}\) as after~\eqref{eq:point}.
Suppose that for every \(\eta>0\),
\[
 b_1(p)\ll_{\pi,\eta}p^\eta,\qquad
 b_j(p)\ll_{\pi,\eta}p^{-1/2+\eta}\quad(2\le j\le d_\pi).
\]
Then \(c_{\pi,s}(p)\) and \(b_1(p)p^{-s}\) satisfy~\eqref{eq:perturbation}.
By Proposition~\ref{prop:local-perturbation} and~\eqref{eq:twist},
\LGR{} for all norm twists of \(\pi\) and all \(w>1/2\) is equivalent
to testing square summability for every \(\re s>0\) with only
\(b_1(p)p^{-s}\) in both means. If \(\pi\) is tempered at all unramified
finite places, the bounds follow by expanding~\eqref{eq:group}
in~\eqref{eq:coeff}, which gives \(b_j(p)\ll_\pi p^{(1-j)/2}\)
outside finitely many primes.

\setlength{\abovedisplayskip}{7pt plus 2pt minus 2pt}
\setlength{\belowdisplayskip}{7pt plus 2pt minus 2pt}
\clearpage

\section*{Origin of the conjectures and use of AI}
\addcontentsline{toc}{section}{Origin of the conjectures and use of AI}

The order in which the conjectures arose in our discussions with
OpenAI's ChatGPT was rather different from the order of exposition.
The first five steps led to the conjectures of~\cite{ZZW}.

\begin{enumerate}
	
	\item
	Our starting point was the identity
	\(\Phi'_0(m)=\Lambda(|m|)\) for \(m\ne0\).
	We asked whether differentiation at \(s=0\) commutes with passage
	to the limit \(X\to\infty\) in the arithmetic mean.
	The idea was to start with the first derivative and proceed by induction.
	For functions holomorphic near zero, agreement of all Taylor coefficients
	would give an identity of functions.
	
	\item
	The local--global principle suggested comparing two means.
	In one we evaluate a polynomial \(P\) at integers.
	In the other we count its roots modulo primes.
	
	\item
	We believe that the conjectured relation between these two means
	captures a fundamental feature of the distribution of primes.
	We therefore asked whether it would imply the conjectures of
	Goldbach and Legendre. In both problems the polynomial \(P\)
	must vary with \(X\). This led us to require the estimate to hold
	uniformly over polynomials of bounded degree and polynomially
	bounded height. Allowing multiplicative weights led in turn to
	the generalized local--global averaging conjecture
	of~\cite[Appendix~A]{ZZW}.
	
	\item
	When we looked for a second polynomial to put alongside \(P\),
	we noticed that we already had one. It was \(T\).
	Since \(T(n)=n\) and \(\rho_T(p)=1\) for every prime \(p\),
	the two means in \textup{(ii)}, before passage to the limit,
	are precisely
	\[
	Z_X(P,T;s)
	\qquad\text{and}\qquad
	Z_X(T,P;s)
	\]
	in the notation of~\cite{ZZW}.
	
	\item
	We proposed to interchange the two polynomials.
	Replacing \(T\) by \(Q\), we were led to compare
	\(Z_X(P,Q;s)\) with \(Z_X(Q,P;s)\) for coprime primitive
	polynomials \(P,Q\).
	This gave the local--global averaging conjecture (LGA).
	
	\item
	In the present version we returned to the local--global principle
	itself, which we have always regarded as the most important and
	elegant guiding principle of our research.
	We asked whether the averaging identity supplied by the
	Chinese remainder theorem for every nonzero ideal of \(\Z\)
	extends to the zero ideal.
	Taking the local factors from automorphic \(L\)-functions and
	requiring square summability of the errors led us to~\LGR{}.
	We prove in Section~\ref{sec:power} that no smaller exponent
	suffices throughout the range \(w>1/2\).
	
\end{enumerate}

We used mainly ChatGPT 6.3 Astra High and Extra High.
From the fifth stage onwards we also used ChatGPT 6.3 Astra Max.

ChatGPT assisted us in testing our ideas, searching the literature
and writing C++ and Mathematica programs for high-precision
numerical tests. We carefully selected examples to test the
distinctive predictions of \LGR{} beyond those of the Riemann
hypothesis, the Bateman--Horn conjecture and other classical
conjectures. It also wrote most of the \LaTeX{} source and
assisted with the translation, drafting and typesetting of
the English text.

We are grateful to Tibo at OpenAI for resetting our ChatGPT Plus
usage limits. Most of the new material in this version was written
in late December, and the additional access was particularly
valuable during the lengthy process of checking and revising
the manuscript.

We posed the problems, chose the direction of the research and
supplied the main ideas. We take full responsibility for the
accuracy and content of the manuscript.

\end{document}